\documentclass[12pt,reqno,a4paper]{amsart}
\usepackage[OT1]{fontenc}
\usepackage{graphicx}
\usepackage{color}
\usepackage{amsmath,amssymb,amsthm,amsfonts}
\usepackage{multicol}
\usepackage{mathptmx}
\usepackage{enumerate}
\usepackage[numbers,sort&compress]{natbib}
\numberwithin{equation}{section}
\newcommand{\R}{{\mathbb R}}
\newcommand{\Z}{{\mathbb Z}}

\newcommand{\C}{{\mathbb C}}
\newcommand{\md}{\mbox{d}}
\newcommand{\be}{\begin{equation}}
\newcommand{\ee}{\end{equation}}

\newcommand{\ep}{\varepsilon}

\newcommand{\ben}{\begin{eqnarray*}}
\newcommand{\enn}{\end{eqnarray*}}

\newcommand{\ov}{\overline}

\newcommand{\Om}{\Omega}

\newcommand{\na}{\nabla}

\newtheorem{theorem}{\textbf Theorem}[section]
\newtheorem{lemma}{\textbf Lemma}[section]
\newtheorem{rem}{\textbf Remark}[section]
\newtheorem*{rem*}{\textbf{Remark}}

\newtheorem{prop}{\textbf Proposition}[section]
\newtheorem{mainprop}[theorem]{\textbf{Proposition}}
\newtheorem{defin}{\textbf Definition}[section]

\newcommand{\dd}{\,\mathrm d}
\newcommand{\de}{\partial}
\newcommand{\uu}{\vec{u}}
\newcommand{\vv}{\vec{v}}
\newcommand{\WW}{\mathcal W}
\newcommand{\Tep}{T^\ep_\eta}
\newcommand{\XX}{\mathcal X}
\newcommand{\YY}{\mathcal Y}
\newcommand{\PP}{\mathbb P}
\newcommand{\AAc}{\mathcal A}
\newcommand{\LL}{\mathcal L}
\newcommand{\HH}{\mathcal H}
\newcommand{\cB}{\mathcal B}
\newcommand{\cD}{\mathcal D}
\newcommand{\cE}{\mathcal E}
\newcommand{\cF}{\mathcal F}
\newcommand{\cR}{\mathcal R}
\newcommand{\cV}{\mathcal V}
\newcommand{\cT}{\mathcal T}

\newcommand{\divg}{\operatorname{div}}
\newcommand{\Real}{\operatorname{Re}}

\newcommand{\Ra}{\mathrm{Ra}}
\newcommand{\Sc}{\mathrm{Sc}}
\newcommand{\Da}{\mathrm{Da}}
\newcommand{\abar}{\overline\alpha}

\newcommand{\supp}{\operatorname{supp}}
\newcommand{\ran}{\operatorname{ran}}
\newcommand{\JJ}{\mathcal J}
\newcommand{\cQ}{\mathcal Q}
\newcommand{\cP}{\mathcal P}
\newcommand{\cI}{\mathcal I}
\newcommand{\cG}{\mathcal G}
\newcommand{\cM}{\mathcal M}
\newcommand{\cS}{\mathcal S}
\newcommand{\diag}{\operatorname{diag}}
\newcommand{\Lip}{\operatorname{Lip}}
\allowdisplaybreaks[2]
\begin{document}
\author{Qianqian Hou}
\address{Institute for Advanced Study in Mathematics, Harbin Institute of Technology, Harbin 150001, People's Republic of China}
\email{qianqian.hou@hit.edu.cn}

\title[Stability and instability of an initially mixed suspension]
{Stability and Rayleigh--Taylor instability of an initially
mixed suspension in a chemotaxis-Navier--Stokes system}

\begin{abstract}
We study the onset of bioconvection in an initially mixed
suspension of aerobic bacteria. The suspension occupies a
three-dimensional, horizontally periodic layer supplied with
oxygen at the upper surface. For an initially quiescent fluid
with uniform bacterial density and oxygen concentration, we
prove that bacteria accumulate beneath the surface without
inducing fluid motion. The thickness of the accumulation layer
is asymptotic to a positive multiple of $\sqrt t$ as
$t\downarrow0$. We introduce perturbations at the end of mixing,
before the layer forms.
Let $\alpha$ denote the dimensionless chemotactic sensitivity
and $\Ra$ the bacterial Rayleigh number. If $\alpha(1+\Ra)$
is sufficiently small, solutions arising from small perturbations
that preserve bacterial mass converge exponentially both to the
undisturbed solution and to the unique steady state at rest
with that mass. Given any $\abar>0$, we establish nonlinear
Rayleigh--Taylor instability for a broad class of perturbations
of the initial bacterial density whenever $0<\alpha\le\abar$
and $\alpha\Ra$ is sufficiently large. Moreover, for fixed
parameters and a fixed perturbation direction, the time from
mixing until the net downward transport of bacteria by the fluid
first reaches a fixed sufficiently small positive level is of order
$\log(1/|\ep|)/\sqrt{\Sc\,\alpha\Ra}$ as the initial amplitude
$|\ep|$ tends to zero, where $\Sc$ is the Schmidt number.
\end{abstract}

\subjclass[2020]{35B35, 35B40, 35Q30, 35Q92, 76E06}
\keywords{Chemotaxis-Navier--Stokes equations, bioconvection,
initially mixed suspension, exponential stability, Rayleigh--Taylor instability}
\maketitle
\raggedbottom

\section{Introduction}\label{s:intro}

\subsection{Background and literature review}
Aerobic bacteria such as \emph{Bacillus subtilis} consume dissolved
oxygen and tend to swim towards regions of higher oxygen
concentration. When the water surface is exposed to air, the
continuous supply of oxygen from above favors the accumulation
of bacteria just beneath the surface
\cite{hillesdon-pedley-kessler1995}. Since the cells are denser
than water, a heavier layer of suspension forms above a lighter
one. A natural question is whether this arrangement can persist
with the fluid at rest or whether gravity will give rise to a
Rayleigh--Taylor instability. In experiments on a sessile drop,
Tuval et al.~\cite{tuval2005} observed bacteria accumulating
near the surface and subsequently descending in plumes of
bacteria-rich fluid. The flow along the meniscus distorted these
plumes. For the effects of suspension depth on pattern formation
and of mean bacterial density on the onset time of bioconvection,
see Kessler's experiment illustrated in
\cite[Fig.~1]{metcalfe-pedley1998} and the experiments of
J\'anosi, Kessler and Horv\'ath \cite{janosi1998}, respectively.

The simulations of Yanaoka and coauthors
\cite{yanaoka-inamura-suzuki2009,yanaoka-nishimura2022}
illustrate how the onset of convection depends on the Rayleigh
number. With the other dimensionless parameters fixed, a
pronounced vertical gradient in bacterial density can develop
at small Rayleigh numbers while the fluid remains nearly at rest.
At larger Rayleigh numbers, bacteria-rich fluid sinks and the
surrounding fluid rises. Over the parameter ranges examined by
Yanaoka and Nishimura \cite{yanaoka-nishimura2022}, convection
also intensified as directed swimming increased relative to
random motility or as oxygen consumption increased relative to
oxygen diffusion.

The initial distribution of bacteria also influences the
convective pattern. In the computations of
Chertock et al.~\cite{chertock-fellner2012} and Yanaoka and
Nishimura
\cite{yanaoka-nishimura2022}, the fluid was initially at rest,
the oxygen concentration was uniform, and the bacterial density
had small spatial variations. Plumes developed for different
initial distributions of bacteria, although the spatial
arrangement of the plumes varied with the initial disturbance.
It is therefore natural to ask whether one can fix the spatial
profile of the initial density perturbation and still obtain
convection over a range of values of both the chemotactic
sensitivity and the Rayleigh number.

Hillesdon, Pedley and Kessler \cite{hillesdon-pedley-kessler1995}
studied the evolution of the vertical profiles of bacterial
density and oxygen concentration before the onset of
bioconvection. Hillesdon and Pedley \cite{hillesdon-pedley1996}
analyzed the linear stability of the steady profiles and the
dependence of the critical Rayleigh number on the physical
parameters. Metcalfe and Pedley \cite{metcalfe-pedley1998}
used a weakly nonlinear analysis to study pattern selection
near the onset of convection. The predicted onset depends in
part on how the model describes bacterial motion and oxygen
consumption at low oxygen concentrations. Here we take the
bacterial diffusivity and the chemotactic sensitivity to be
constant and the oxygen consumption rate to be proportional
to the product of the bacterial density and the oxygen
concentration.

The boundary condition for oxygen plays a central role in the
long-time behavior of solutions. A supply of oxygen through the
boundary can sustain a nonconstant steady state even in the
absence of fluid motion. For chemotaxis-consumption systems
without fluid flow, see \cite{braukhoff-lankeit2019} for the
existence of such steady states, \cite{hong-wang2021} for
stability on an interval and \cite{li-li2023} for spectral
analysis and local stability in several space dimensions.
For a class of nutrient-dependent motilities,
Cheng, Lai and Song \cite{cheng-lai-song2026} proved nonlinear
stability for sufficiently large nutrient diffusivity.
For the chemotaxis-Navier--Stokes system, Jin
\cite{jin-mixed2024} studied global solvability under mixed
boundary conditions in a two-dimensional periodic strip.
Zeng \cite{zeng2025} established the existence of a nontrivial
steady state depending on one spatial variable for a related
chemotaxis-fluid system.

The stratification produced by surface accumulation connects
bioconvection with the classical Rayleigh--Taylor problem.
In the nonhomogeneous incompressible Navier--Stokes equations,
the fluid transports the density, and a steady density profile
that increases with height can be nonlinearly unstable
\cite{jiang-jiang2014,jiang2016}. Nie, Buka\v{c} and Trenchea
\cite{nie-bukac-trenchea2026} studied the stability of geotactic
suspensions with a prescribed upward swimming velocity. In the
system considered here, bacteria diffuse and swim in response
to the oxygen gradient. Fluid motion redistributes both bacteria
and oxygen and thereby alters the chemotactic flux. An initially
mixed suspension presents a further difficulty. At the time
when the perturbation is introduced, the background bacterial
density is still uniform. We must therefore follow the evolution
of the perturbation as the accumulation layer forms and determine
whether the developing density gradient can amplify it.

\subsection{The chemotaxis-Navier--Stokes system}
Consider a suspension of depth $H$ with horizontal periods $L_1$
and $L_2$. We denote the horizontal coordinates by
$\tilde x=(\tilde x_1,\tilde x_2)$, the height above the bottom
by $\tilde y$ and dimensional time by $\tau$. In
these variables, $n$, $\tilde{c}$, $\vv$ and $\pi$ denote
the bacterial density, the oxygen concentration, the fluid
velocity and the pressure divided by the reference fluid
density, respectively.
Following \cite{tuval2005,chertock-fellner2012}, we consider
a chemotaxis-fluid system of the form
\begin{equation}\label{e:dim}
 \left\{
 \begin{aligned}
  &n_\tau+\vv\cdot\na n+\chi\divg(n\na\tilde{c})=D_n\Delta n,\\
  &\tilde{c}_\tau+\vv\cdot\na\tilde{c}+\gamma n\tilde{c}
                                      =D_{\tilde{c}}\Delta\tilde{c},\\
  &\vv_\tau+\vv\cdot\na\vv+\na\pi+g_b n e_3=\nu\Delta\vv,\\
  &\divg\vv=0.
 \end{aligned}
 \right.
\end{equation}
The positive constants $D_n$, $D_{\tilde{c}}$ and $\nu$ denote
the bacterial diffusivity, the oxygen diffusivity and the
kinematic viscosity, respectively. The constants $\chi>0$
and $\gamma>0$ are the chemotactic sensitivity and the oxygen
consumption coefficient, respectively.
With $e_3=(0,0,1)$, the downward buoyancy force per unit mass
of fluid is $-g_b n e_3$, where $g_b\ge0$.

We assume that the upper surface is flat and impermeable to the
fluid. We impose no slip at the bottom and zero tangential
stress at the upper surface. The normal bacterial flux vanishes
at both boundaries. The bottom is impermeable to oxygen, and
the oxygen concentration at the upper surface is held at a
constant value $c_s>0$.

Let $\widetilde{\Om}=(0,L_1)\times(0,L_2)\times(0,H)$ be a
period cell. We use the mean initial bacterial density
\[
 m_{\rm ref}=\frac{1}{|\widetilde{\Om}|}
      \int_{\widetilde{\Om}}n(\tilde x,\tilde y,0)
                           \dd\tilde x\dd\tilde y>0
\]
as the unit of bacterial density. Taking $H$ and $H^2/D_n$ as
the units of length and time, respectively, we introduce the
dimensionless variables
\[
 \begin{aligned}
  x&=\frac{\tilde x}{H}, & y&=\frac{\tilde y}{H},
  &t&=\frac{D_n\tau}{H^2}, & A_i&=\frac{L_i}{H}\quad(i=1,2),\\
  m&=\frac{n}{m_{\rm ref}}, & c&=\frac{\tilde{c}}{c_s},
  &\uu&=\frac{H\vv}{D_n}, & p&=\frac{H^2\pi}{\nu D_n}.
 \end{aligned}
\]
The dimensionless parameters are
\begin{equation}\label{e:params}
 \alpha=\frac{\chi c_s}{D_n},\quad
 \Ra=\frac{g_b m_{\rm ref}H^3}{\nu D_n},\quad
 \Sc=\frac{\nu}{D_n},\quad
 \delta=\frac{D_{\tilde{c}}}{D_n},\quad
 \Da=\frac{\gamma m_{\rm ref}H^2}{D_{\tilde{c}}}.
\end{equation}
The parameter $\alpha$ measures the strength of chemotaxis
relative to bacterial diffusion. Here $\Ra$ is the bacterial
Rayleigh number, $\Sc$ is the Schmidt number based on bacterial
diffusion, and $\delta$ is the ratio of oxygen diffusivity to
bacterial diffusivity. The Damk\"ohler number $\Da$ compares
oxygen consumption with oxygen diffusion. On the time scale
of bacterial diffusion, the coefficient of oxygen consumption
is therefore $\delta\Da$.

For $A=(A_1,A_2)$, set
\[
 \mathbb T_A=(\R/A_1\Z)\times(\R/A_2\Z),\qquad
 \Om=\mathbb T_A\times(0,1),\qquad
 \Gamma=\mathbb T_A\times\{1\}.
\]
Writing $\uu=(\uu_h,u_3)$ with $\uu_h=(u_1,u_2)$, we obtain
the dimensionless equations and initial conditions in $\Om$,
\begin{equation}\label{e:pde}
 \left\{
 \begin{aligned}
  &m_t+\uu\cdot\na m+\alpha\divg(m\na c)=\Delta m,\\
  &c_t+\uu\cdot\na c=\delta(\Delta c-\Da\,mc),\\
  &\Sc^{-1}(\uu_t+\uu\cdot\na\uu)+\na p+\Ra\,m e_3=\Delta\uu,\\
  &\divg\uu=0,\\
  &(m,c,\uu)|_{t=0}=(m_0,c_0,\uu_0),
 \end{aligned}
 \right.
\end{equation}
together with the boundary conditions
\begin{equation}\label{e:bc}
 \left\{
 \begin{aligned}
  &m_y-\alpha m c_y=0 &&\text{at } y=0,1,\\
  &c_y=0,\quad \uu=0 &&\text{at } y=0,\\
  &c=1,\quad u_3=0,\quad \de_y\uu_h=0 &&\text{at } y=1.
 \end{aligned}
 \right.
\end{equation}
All functions are periodic in the horizontal variables.
Conservation of bacterial mass and our choice of $m_{\rm ref}$
give
\[
 \frac{1}{|\Om|}\int_\Om m(x,y,t)\dd x\dd y
   =\frac{1}{|\Om|}\int_\Om m_0(x,y)\dd x\dd y=1.
\]
We omit the variables of integration when there is no ambiguity.

\section{Motivation and main results}\label{s:results}

\subsection{Motivation}
Our aim is to explain, within the framework of
\eqref{e:pde}--\eqref{e:bc}, two features of the experiments
and simulations described above. Under what conditions can
bacteria accumulate near the surface while the fluid remains
nearly at rest? When can a small variation in the initial
bacterial density cause bacteria-rich fluid to descend?

As in the experiments of J\'anosi, Kessler and Horv\'ath
\cite{janosi1998}, we measure time from the end of mixing.
In an idealized preparation, the fluid is initially at rest
and mixing and aeration have brought the oxygen concentration
throughout the suspension to its surface value $c_s$. Thus
$c_0=1$ and $\uu_0=0$. We use this preparation in the
instability results. The stability theorem also allows small
perturbations of the initial oxygen concentration and velocity.

We begin with the perfectly mixed state $(m_0,c_0,\uu_0)=(1,1,0)$.
Let $(N,\Theta)$ solve the one-dimensional problem
\begin{equation}\label{vertical}
 \left\{
 \begin{aligned}
  &N_t=(N'-\alpha N\Theta')',\quad
          \Theta_t=\delta(\Theta''-\Da\,N\Theta)
                                      &&\text{for }0<y<1,\\
  &N(y,0)=\Theta(y,0)=1               &&\text{for }0<y<1,\\
  &N'-\alpha N\Theta'=0               &&\text{at }y=0,1,\\
  &\Theta'(0,t)=0,\quad \Theta(1,t)=1.
 \end{aligned}
 \right.
\end{equation}
Here a prime denotes differentiation with respect to $y$.
Since $N$ depends only on $y$ and $t$, we can choose the
pressure so that $\na p=-\Ra\,N e_3$. The pressure force
then balances the downward buoyancy force.
The fluid can therefore remain at rest even as the bacterial
density changes. Proposition~\ref{p:vertical}\,{\rm(i)} shows
that the unique solution of \eqref{e:pde}--\eqref{e:bc}
with these initial data is
\[
 B_\alpha(t)=(N(y,t),\Theta(y,t),0).
\]
We take $B_\alpha$ as our time-dependent background solution.
Although $N(y,0)=1$, we have
$N'(1,t)=\alpha N(1,t)\Theta'(1,t)>0$ for every $t>0$.
Proposition~\ref{p:vertical}\,{\rm(ii)} describes the
accumulation layer that forms just beneath the surface and
determines its thickness for small times.

To study the long-time behavior, we also consider the steady
state at rest $E_\alpha=(M(y),C(y),0)$. The vanishing bacterial
flux gives $M'=\alpha MC'$. Together with the mass constraint
and the steady oxygen equation, this yields
\begin{equation}\label{stationary}
 M(y)=\frac{e^{\alpha C(y)}}{\int_0^1 e^{\alpha C(z)}\dd z},
 \qquad C''=\Da\,MC,\qquad C'(0)=0,\qquad C(1)=1.
\end{equation}
Both $B_\alpha$ and $E_\alpha$ are independent of $\Ra$ and
$\Sc$.

\subsection{Notation and a criterion for the onset of convection}
Unless otherwise stated, $\|\cdot\|_p$ denotes the norm in
$L^p(\Om)$. We write $L^p_0$ for the subspace of functions
with zero integral over $\Om$ and $W^{1,p}_\Gamma$ for the
subspace of $W^{1,p}(\Om)$ with zero trace on $\Gamma$.
Set $H^1_\Gamma=W^{1,2}_\Gamma$ and
\[
 \cV=\{\vv\in H^1(\Om)^3:\divg\vv=0,\quad
        \vv|_{y=0}=0,\quad v_3|_{y=1}=0\},\qquad
 L^2_\sigma=\overline{\cV}^{\,L^2}.
\]
All spaces are periodic in $x$. Let $\PP$ be the orthogonal
projection of $L^2(\Om)^3$ onto $L^2_\sigma$. The positive
Stokes operator $\AAc$ in $L^2_\sigma$ is associated with the
form $\int_\Om\na\uu:\na\ov{\vv}$ on $\cV$, where $\ov{\vv}$
denotes complex conjugation. The tangential stress condition
at $y=1$ is the natural boundary condition for this form.
For differences of solutions with the same bacterial mass,
we use the spaces
\begin{equation}\label{spaces}
 \XX=L^4_0\times W^{1,4}_\Gamma\times D(\AAc^{1/4}),\qquad
 \HH=L^2_0\times L^2\times L^2_\sigma,
\end{equation}
equipped with the sum norm and the product Hilbert norm,
respectively. In the sum norm we use $\|\AAc^{1/4}\vv\|_2$
for the velocity component. For $U=(m,c,\uu)$, write
\[
 Z_b(t)=U(t)-B_\alpha(t),\qquad Z(t)=U(t)-E_\alpha.
\]
By a solution of \eqref{e:pde}--\eqref{e:bc}, we mean a mild
solution. Thus
$Z_b\in C([0,T];\XX)$ satisfies the integral equation
\eqref{e:mild} of Section~\ref{sec:local} on every compact
interval $[0,T]$ of existence. For the physical problem we
assume $m_0,c_0\ge0$. We do not require classical traces of
the initial normal fluxes.

For the stability estimates we use the equivalent norm on $\XX$
given by
\begin{equation}\label{e:mu}
 \|(a,b,\vv)\|_\mu
   =\mu\|a\|_4+\|b\|_{W^{1,4}}+\|\AAc^{1/4}\vv\|_2,
 \qquad \mu=1+\Ra.
\end{equation}
The weight $\mu$ accounts for the factor $\Ra$ multiplying the
density perturbation in the momentum equation.

For a scalar function $v$ we denote its horizontal mean and its
deviation from that mean by
\[
 \bar v(y)=\frac{1}{A_1A_2}\int_{\mathbb T_A} v(x,y)\dd x,
 \qquad v^\perp=v-\bar v.
\]
For $\uu\in\cV$, horizontal integration of $\divg\uu=0$ gives
$\de_y\bar u_3=0$. The boundary condition at the bottom
then implies $\bar u_3=0$. Since $\cV$ is dense in
$L^2_\sigma$ and horizontal averaging is continuous from
$L^2(\Om)$ to $L^2(0,1)$, this identity extends to every
$\uu\in L^2_\sigma$. The net downward advective transport of
bacteria at time $t$ and the kinetic energy of the fluid are
related by
\begin{equation}\label{work}
 \WW(t):=-\int_\Om m u_3=-\int_\Om m^\perp u_3,\qquad
 \frac{1}{2\Sc}\frac{\md}{\md t}\|\uu\|_2^2
           +\|\na\uu\|_2^2=\Ra\,\WW(t).
\end{equation}
The energy identity holds for almost every $t$ and in integrated
form for every $t$ by Lemma~\ref{l:unique}. Thus $\Ra\,\WW(t)$
is the rate at which buoyancy does work on the fluid.
When $\WW(t)>0$, the descending fluid carries more bacteria
than the rising fluid, as measured over the whole domain.

In the instability results we perturb only the initial bacterial
density and take
\begin{equation}\label{data}
 (m_0,c_0,\uu_0)=(1+\ep f(x,y),1,0),\qquad
 f\in\cD:=L^\infty_0(\Om;\R).
\end{equation}
For each fixed direction $f$, the initial density is nonnegative
for all sufficiently small $|\ep|$.

\begin{defin}\label{rt}
Fix $\alpha>0$, $\Ra\ge0$ and $f\in\cD$. We say that $B_\alpha$
is \emph{nonlinearly Rayleigh--Taylor unstable in the direction
$f$} if there exists $\eta_0>0$ such that for every
$0<\eta<\eta_0$ there are constants $\ep_\eta,c_\eta>0$ with
the following property. For every $0<|\ep|<\ep_\eta$, the
solution of \eqref{e:pde}--\eqref{e:bc} with initial data
\eqref{data} exists up to and including the finite first
passage time
\[
 \Tep=\inf\{t>0:\WW(t)\ge\eta\}
\]
and satisfies
\begin{equation}\label{exit}
 \WW(\Tep)=\eta,\qquad
 \min\{\|m^\perp(\Tep)\|_2,\|u_3(\Tep)\|_2\}\ge c_\eta
\end{equation}
and
\begin{equation}\label{am1}
 \|Z_b(\Tep)\|_{\XX}\ge\eta.
\end{equation}
\end{defin}

Since $\uu_0=0$ in \eqref{data}, we have $\WW(0)=0$.
Hence, by continuity, $\Tep$, whenever finite, is the first
time at which the net downward transport of bacteria reaches
the prescribed level $\eta$. The inequality in \eqref{exit}
ensures that, at this time, both the horizontal variation in
bacterial density and the vertical fluid velocity are bounded
away from zero in $L^2(\Om)$, uniformly in $\ep$. In
\eqref{am1}, we compare the perturbed and undisturbed solutions
at the same time $\Tep$. We refer to the conclusion of
Definition~\ref{rt} as \emph{escape}.

\subsection{Main results}
Throughout this subsection, $A_1,A_2,\Da,\delta$ and $\Sc$
are fixed positive numbers. We first describe the evolution
of the perfectly mixed suspension and identify the steady
state at rest.

\begin{prop}\label{p:vertical}
Let $\alpha>0$ and $\Ra\ge0$.
\begin{enumerate}[\rm (i)]
\item For $(m_0,c_0,\uu_0)=(1,1,0)$, the unique global solution
of \eqref{e:pde}--\eqref{e:bc} is
\[
 (m,c,\uu)(x,y,t)=B_\alpha(t)=(N(y,t),\Theta(y,t),0),
\]
where $(N,\Theta)$ solves \eqref{vertical}.

\item A bacterial accumulation layer begins to form beneath
the upper surface as soon as mixing ends. For all sufficiently
small $t>0$, its thickness
\[
 h(t)=\inf\{r\in(0,1]:N(1-r,t)\le1\}
\]
satisfies $0<h(t)<1$, and
\[
 N(y,t)>1\quad\text{for }1-h(t)<y\le1,\qquad
 N(1-h(t),t)=1.
\]
As $t\downarrow0$, we have
\[
 \begin{aligned}
  &h(t)=z_\delta\sqrt t+O(t^{3/2}),\\
  &N(1,t)-1=\frac{\alpha\delta\Da}{1+\sqrt\delta}\,t+O(t^2),\\
  &N'(1,t)=2\alpha\Da\sqrt{\frac{\delta t}{\pi}}+O(t^{3/2}),
 \end{aligned}
\]
where $z_\delta>0$ is the unique zero of the function
$\Psi_\delta$ in \eqref{e:accprofile} and depends only on
$\delta$. For each fixed $z>z_\delta$, we have
$N(1-z\sqrt t,t)<1$ for all sufficiently small $t>0$.

For every $t>0$, we have $N'(1,t)=\alpha N(1,t)\Theta'(1,t)>0$.
Moreover, for each $\abar>0$ there exist $l\in(0,1)$ and
$\beta>0$ such that
\[
 N'(y,t)\ge\alpha\beta\qquad
 (1-l\le y\le1,\quad t\ge1,\quad 0<\alpha\le\abar).
\]

\item The system \eqref{e:pde}--\eqref{e:bc} has exactly one
steady state with mean bacterial density one and zero fluid
velocity. It is $E_\alpha=(M(y),C(y),0)$, where $(M,C)$
is the unique positive solution of
\eqref{stationary} and satisfies
\[
 C'(y)>0,\qquad M'(y)=\alpha M(y)C'(y)>0
                              \qquad(0<y\le1).
\]

\item If $(N(t),\Theta(t))$ converges in
$L^4(0,1)\times W^{1,4}(0,1)$ as $t\to\infty$, then its
limit is $(M,C)$.
\end{enumerate}
\end{prop}

\begin{rem}
Part~{\rm(ii)} gives a quantitative description of surface
accumulation. Shortly after mixing, the bacterial density
exceeds its initial value in a layer of thickness $h(t)$
and falls below it in a region just beneath that layer.
Thus a heavier layer forms above a lighter one while the
fluid remains at rest.
\end{rem}

We next give a sufficient condition for the exponential
stability of the time-dependent solution $B_\alpha$.

\begin{theorem}\label{stable}
There exist constants $P_-,r,K_0,\omega>0$ depending only on
$A_1,A_2,\Da,\delta$ and $\Sc$ with the following property.
Let $\alpha>0$ and $\Ra\ge0$ satisfy
\begin{equation}\label{small}
 \alpha(1+\Ra)<P_-.
\end{equation}
Assume that $m_0,c_0\ge0$, that $m_0$ has mean one, and that
\[
 Z_b(0)=(m_0-1,c_0-1,\uu_0)\in\XX
       =L^4_0\times W^{1,4}_\Gamma\times D(\AAc^{1/4}).
\]
If $\|Z_b(0)\|_\mu<r$, then the problem
\eqref{e:pde}--\eqref{e:bc} has a unique global solution.
For every $t\ge0$, this solution satisfies
\begin{align}
 &\|Z_b(t)\|_\mu\le K_0 e^{-\omega t}\|Z_b(0)\|_\mu,
                                           \label{tracking}\\
 &\|Z(t)\|_\mu\le K_0 e^{-\omega t},       \label{tosteady}\\
 &|\WW(t)|\le K_0\mu^{-1}e^{-2\omega t}\|Z_b(0)\|_\mu^2.
                                           \label{nowork}
\end{align}
\end{theorem}

\begin{rem}\label{r:stable}
Theorem~\ref{stable} offers a possible explanation for the
absence of a visible convective pattern in the shallow part
of Kessler's experiment \cite[Fig.~1]{metcalfe-pedley1998}
and for the surface accumulation with little fluid motion
observed at small Rayleigh numbers in
\cite{yanaoka-inamura-suzuki2009,yanaoka-nishimura2022}.
Indeed, by \eqref{tracking} the horizontal variation in
bacterial density and the fluid velocity both decay
exponentially to zero. At the same time, \eqref{tosteady}
shows that the density approaches the nonuniform profile
$M$, with $M'(y)>0$ for $0<y\le1$. For the data \eqref{data},
the condition $\|Z_b(0)\|_\mu<r$ reads $(1+\Ra)|\ep|\|f\|_4<r$.
For fixed parameters and $f$, \eqref{nowork} then gives
$\sup_{t\ge0}|\WW(t)|=O(\ep^2)$ as $|\ep|\to0$.
\end{rem}

For the instability results, fix an arbitrary $\abar>0$ and
let $0<\alpha\le\abar$. We impose no smallness condition on
$\abar$ or $\Da$. We first allow perturbations with finitely
many horizontal Fourier modes and arbitrary bounded vertical
profiles. The horizontal frequency lattice and the smallest
nonzero horizontal wave number are
\begin{equation}\label{e:lattice}
 \Lambda=\Big\{2\pi\left(\frac{j_1}{A_1},\frac{j_2}{A_2}\right)
                  :(j_1,j_2)\in\Z^2\Big\},\qquad
 \kappa_{\min}=\min_{\xi\in\Lambda\setminus\{0\}}|\xi|
              =\frac{2\pi}{\max\{A_1,A_2\}}.
\end{equation}
For a cutoff $K>0$, let
\begin{equation}\label{e:finiteprofiles}
 \cD_K=\Bigg\{f\in L^\infty_0(\Om;\R):
     f(x,y)=\sum_{\substack{\xi\in\Lambda\\|\xi|\le K}}
                    f_\xi(y)e^{i\xi\cdot x}\Bigg\},
\end{equation}
where
\[
 f_\xi(y)=\widehat f(\xi,y)
   =\frac{1}{A_1A_2}\int_{\mathbb T_A}f(x,y)e^{-i\xi\cdot x}\dd x.
\]
The coefficients $f_\xi\in L^\infty(0,1;\C)$ in this finite
sum are arbitrary subject to $f_{-\xi}=\overline{f_\xi}$ and
$\int_0^1 f_0(y)\dd y=0$. In particular, the horizontal mean
$f_0=\bar f$ need not vanish at every depth.

We equip $\cD_K$ with the $L^\infty$ norm. Each map
$f\mapsto f_\xi$ is continuous from $L^\infty(\Om)$ to
$L^\infty(0,1)$, so $\cD_K$ is a closed subspace of $\cD$.
A subset of $\cD_K$ is called \emph{residual} if it contains
a countable intersection of open dense subsets of $\cD_K$.
By the Baire category theorem, every residual subset is dense
in $\cD_K$.

\begin{theorem}\label{disk}
Let $K\ge2\kappa_{\min}$. There exist constants $P_K,c_1,c_2>0$
depending only on $A_1,A_2,\Da,\delta,\Sc,\abar$ and $K$, and
a residual set $\mathcal G_K\subset\cD_K$ with the following
property. For every $f\in\mathcal G_K$, the background solution
$B_\alpha$ is nonlinearly Rayleigh--Taylor unstable in the
direction $f$ in the sense of Definition~\ref{rt} simultaneously
for all pairs $(\alpha,\Ra)$ satisfying
\begin{equation}\label{e:diskrange}
 0<\alpha\le\abar,\qquad \alpha\Ra>P_K.
\end{equation}
In particular, the same residual set $\mathcal G_K$ applies
to all parameter pairs satisfying \eqref{e:diskrange}.

More precisely, fix $f\in\mathcal G_K$ and a pair $(\alpha,\Ra)$
satisfying \eqref{e:diskrange}. There exists
$\eta_0=\eta_0(\alpha,\Ra,f)>0$ such that for every
$0<\eta<\eta_0$ one can choose
\[
 \ep_\eta=\ep_\eta(\alpha,\Ra,f)>0,\qquad
 c_\eta=c_\eta(\alpha,\Ra,f)>0
\]
with the following property. For every $0<|\ep|<\ep_\eta$,
the solution of \eqref{e:pde}--\eqref{e:bc} with initial
data \eqref{data} exists up to and including the finite first
passage time $\Tep$ of Definition~\ref{rt} and satisfies
\eqref{exit} and \eqref{am1} at that time. Moreover,
\begin{equation}\label{time}
 c_1\frac{\log(1/|\ep|)}{\sqrt{\Sc\,\alpha\Ra}}
      \le\Tep\le
 c_2\frac{\log(1/|\ep|)}{\sqrt{\Sc\,\alpha\Ra}},
      \qquad 0<|\ep|<\ep_\eta.
\end{equation}
The constants $c_1,c_2$ are independent of $\alpha,\Ra,f$
and $\eta$.

For each compact subset $\mathcal K$ of the region
\eqref{e:diskrange}, there is an open dense subset of $\cD_K$
on which the same conclusions hold simultaneously for all
$(\alpha,\Ra)\in\mathcal K$. Both assertions also hold in
$\cD_K\cap C^\infty(\overline\Om)$ with its usual $C^\infty$
topology. In either space they remain valid in the subspace
defined by $\bar f=0$, with the relative topology.
\end{theorem}

\begin{rem}\label{r:disk}
Tuval et al.~\cite{tuval2005} observed downward protrusions
of the bacteria-rich layer near the surface. In a different
chamber geometry, Liu et al.~\cite{liu-hou-kearns-wu2025}
reconstructed the vertical velocity from measurements of the
horizontal flow and found that the fluid descended inside
the bacterial plumes. Theorem~\ref{disk} captures a common
feature of these observations. By \eqref{work} and \eqref{exit},
\[
 \WW(\Tep)=-\int_\Om m^\perp(x,y,\Tep)u_3(x,y,\Tep)
                       \dd x\dd y=\eta>0.
\]
Thus the descending fluid carries more bacteria than the
rising fluid at the first passage time $\Tep$. This integral
criterion determines the net direction of transport but leaves
the shape and arrangement of individual plumes undetermined.
\end{rem}

Theorem~\ref{disk} establishes instability for a residual set
of directions in $\cD_K$. This alone does not guarantee instability
for a perturbation consisting of a single horizontal cosine.
The next proposition shows that such a cosine suffices, even
when its amplitude varies arbitrarily little with depth. This
gives a simple example of a small horizontal variation in
bacterial density that may remain after mixing.

\begin{mainprop}\label{unstable}
There exists a constant $P_+>0$ depending only on
$A_1,A_2,\Da,\delta,\Sc$ and $\abar$ with the following
property. For every integer $j\ge0$ and every $\rho>0$, one
can choose a strictly positive function $g\in C^\infty[0,1]$
satisfying
\[
 g'(0)=g'(1)=0,\qquad \|g-1\|_{C^j[0,1]}<\rho,
\]
such that, under the initial perturbations \eqref{data} with
\begin{equation}\label{cosine}
 f(x,y)=g(y)\cos(2\pi x_1/A_1),
\end{equation}
the background solution $B_\alpha$ of \eqref{e:pde}--\eqref{e:bc}
is nonlinearly Rayleigh--Taylor unstable in the direction $f$
in the sense of Definition~\ref{rt} for every pair
$(\alpha,\Ra)$ satisfying
\begin{equation}\label{large}
 0<\alpha\le\abar,\qquad \alpha\Ra>P_+.
\end{equation}
Moreover, for each such pair and each
$0<\eta<\eta_0(\alpha,\Ra,f)$, one can choose $\ep_\eta$ in
Definition~\ref{rt} so that $\Tep$ satisfies \eqref{time}
with constants $c_1,c_2>0$ depending only on
$A_1,A_2,\Da,\delta,\Sc$ and $\abar$.
\end{mainprop}

\begin{rem}\label{r:cosine}
J\'anosi, Kessler and Horv\'ath \cite[p.~4796]{janosi1998}
noted that inhomogeneities remaining after mixing could
contribute to the scatter in the measured waiting times for
the onset of bioconvection. Their experiments left open how
the amplitude of the initial disturbance affects the waiting
time. For the onset criterion in Definition~\ref{rt}, estimate
\eqref{time} gives a quantitative prediction. With the
parameters, the direction $f$ and the level $\eta$ fixed,
the waiting time $\Tep$ is of order $\log(1/|\ep|)$ as
$|\ep|\to0$.
\end{rem}

\subsection{Main contributions and ideas of the proofs}
The linear and weakly nonlinear analyses in
\cite{hillesdon-pedley1996,metcalfe-pedley1998} start from a
steady accumulation layer. As Hillesdon and Pedley
\cite[pp.~257--258]{hillesdon-pedley1996} pointed out,
bioconvection may begin before the vertical concentration
profiles become steady. We therefore introduce the perturbation
at the end of mixing and study its evolution as the layer
forms. For each sufficiently small fixed $\alpha>0$,
Theorems~\ref{stable} and \ref{disk} yield two distinct regimes
for the same perturbation direction $f\in\mathcal G_K$ in
\eqref{data}. For sufficiently small $\Ra$, the perturbation
decays exponentially. For sufficiently large $\Ra$, it triggers
nonlinear Rayleigh--Taylor instability. In each case we take
the initial amplitude sufficiently small for the given parameter
pair.
These results provide a theoretical explanation for the
transition from surface accumulation with little fluid motion
to the descent of bacteria-rich fluid in the simulations of
Yanaoka and coauthors
\cite{yanaoka-inamura-suzuki2009,yanaoka-nishimura2022}.
The positive net downward transport at $\Tep$ is consistent
with the descent of bacteria-rich fluid observed by Tuval
et al.~\cite{tuval2005}. Our estimate of the waiting time
gives a quantitative prediction for the influence of residual
inhomogeneities on the onset of bioconvection, as suggested by
J\'anosi et al.~\cite[p.~4796]{janosi1998}. Indeed, for fixed
parameters, direction $f$ and level $\eta$, \eqref{time}
predicts that the time from mixing until $\WW$ first reaches
$\eta$ is of order $\log(1/|\ep|)/\sqrt{\Sc\,\alpha\Ra}$ as
$|\ep|\to0$.

The main difficulty is that the vertical density gradient
that drives the instability is initially absent. We must
control the perturbation while chemotaxis creates this
gradient. For stability, we use the weight $1+\Ra$ on the
density perturbation to control the buoyancy term uniformly
in $\Ra$. We then show that both the perturbed and unperturbed
solutions enter a neighborhood of $E_\alpha$ in which the
solution map is a contraction over a fixed time interval.
For instability, we must follow the perturbation over intervals
whose lengths tend to infinity as its initial amplitude tends
to zero. A persistent positive density gradient near the
surface allows us to estimate the growth of horizontal modes
on successive short intervals without assuming that the
background solution converges to a steady state. We use the
first and second variations of the solution map with respect
to the initial density to select perturbation directions that
give instability throughout the prescribed parameter range.
The kinetic energy identity then relates the growth of the
perturbation to the net downward transport of bacteria.

In Sections~\ref{sec:layer} and \ref{sec:local} we study the
vertical solution and the local solution map and prove
Proposition~\ref{p:vertical}. In Section~\ref{sec:stable} we
prove Theorem~\ref{stable}. We use the linear estimates of
Sections~\ref{sec:linear} and \ref{s:weights} to derive a
sufficient condition for escape in Section~\ref{sec:nonlin}.
Sections~\ref{sec:test} and \ref{sec:rank} concern the second
variation at the time of mixing. In Section~\ref{sec:selection}
we complete the proofs of Theorem~\ref{disk} and
Proposition~\ref{unstable}.

\section{The vertical distribution after mixing}\label{sec:layer}

We begin with the two one-dimensional problems
\eqref{stationary} and \eqref{vertical}. In particular we shall
show that the increase of the bacterial density near the surface
can be estimated without any information on the limit of
\eqref{vertical}. Throughout the paper positive constants denoted
by $C$ or $c$ may be different at different occurrences.
Dependence on $A_1,A_2,\Da,\delta,\Sc$ and a fixed upper bound
$\abar$ for $\alpha$ is allowed unless otherwise specified.

\subsection{The steady state}
\begin{lemma}\label{l:steady}
Problem \eqref{stationary} has a unique positive solution.
For $\alpha\ge0$ it satisfies
\[
 e^{-\alpha}\le M\le e^\alpha,\qquad 0<C\le1,\qquad
 C'(y)>0\quad(0<y\le1).
\]
At $\alpha=0$ we have $M=1$ and
$C=C^0:=\cosh(\sqrt{\Da}\,y)/\cosh\sqrt{\Da}$.
\end{lemma}
\begin{proof}
For a prescribed $a>0$ put $M=a e^{\alpha(C-1)}$. Consider
\[
 C''=\Da\,aCe^{\alpha(C-1)},\qquad C'(0)=0,\qquad C(1)=1 .
\]
Extend the right hand side constantly outside $0\le C\le1$
and denote the resulting nondecreasing Lipschitz function
by $G_a$. For initial value $C(0)=s$ the solution satisfies
\[
 C(y)=s+\int_0^y(y-z)G_a(C(z))\dd z .
\]
It follows by subtraction that $C(1)$ is strictly increasing
in $s$. Indeed a positive initial difference cannot have a
first zero, since up to that zero the integral of the difference
is nonnegative. The terminal value is continuous in $s,a$,
vanishes at $s=0$ and exceeds one at $s=1$. The unique initial
value giving $C(1)=1$ belongs to $(0,1)$ and depends continuously
on $a$. The solution is increasing and remains in $(0,1]$.

We claim that the bacterial mass is strictly increasing in $a$.
For $\alpha=0$ this is immediate. Let $\alpha>0$, $a_2>a_1$
and use subscripts $1,2$ for the corresponding solutions. Put
$v=\log(M_2/M_1)=\log(a_2/a_1)+\alpha(C_2-C_1)$.
Then $v(1)>0$ and $v'(0)=0$. At a nonpositive minimum
we would have $M_2\le M_1$, $C_2<C_1$ and
$v''=\alpha\Da(M_2C_2-M_1C_1)<0$. This is impossible also
at $y=0$ in view of $v'(0)=0$. Hence $M_2>M_1$.
Since $ae^{-\alpha}\le M\le a$, there is exactly one $a$
giving mass one. Normalization gives \eqref{stationary}
and the stated bounds. The formula for $C^0$ follows by
solving the linear equation.
\end{proof}

\subsection{Uniform estimates for the evolving layer}
It will be important to divide the change in density by
$\alpha$ before taking any limit. Thus we solve
\begin{equation}\label{Fsystem}
 \left\{\begin{aligned}
 F_t&=(F'-N\Theta')',\qquad N=1+\alpha F,\\
 \Theta_t&=\delta(\Theta''-\Da\,N\Theta),\\
 F'-N\Theta'&=0 \quad\mbox{at }y=0,1,\qquad
                  \Theta'(0,t)=0,\quad\Theta(1,t)=1,\\
 F(y,0)&=0,\qquad\Theta(y,0)=1 .
 \end{aligned}\right.
\end{equation}
For $\alpha=0$ this defines $F$ by a linear equation after
$\Theta$ has been found. We have $\int_0^1 F(y,t)\dd y=0$.

\begin{lemma}\label{layer}
For $0\le\alpha\le\abar$ the solution of \eqref{Fsystem} exists
for all $t\ge0$, $N>0$, $0<\Theta\le1$ and $\int_0^1N\dd y=1$.
For each $0<\vartheta<1/2$ there is a constant $C_\vartheta$
independent of $\alpha$ and $t$ such that
\begin{equation}\label{e:basebounds}
 \|F(t)\|_{C^{1,\vartheta}}+
 \|N(t)\|_{C^{1,\vartheta}}+
 \|\Theta(t)\|_{C^{1,\vartheta}}+\|\Theta''(t)\|_\infty
                                    \le C_\vartheta\qquad(t>0).
\end{equation}
The three profiles are uniformly H\"older continuous in time
with values in $C^1[0,1]$ on $[0,\infty)$. Moreover, there are
$\beta,l>0$ independent of $\alpha$ such that
\begin{equation}\label{strip}
           F'(y,t)\ge\beta\qquad (1-l\le y\le1,\quad t\ge1).
\end{equation}
\end{lemma}

\begin{proof}
\smallskip
\noindent\emph{Step 1. Integral equations and a uniform bound for $N$.}
Let $E_N,E_D,E_\Gamma$ denote the heat semigroups on $(0,1)$
with two Neumann conditions, two Dirichlet conditions and the
Neumann condition at zero with the Dirichlet condition at one,
respectively. For a scalar flux $H$ define
$\langle\divg_0 H,\phi\rangle=-\int_0^1H\ov{\phi'}\dd y$
for $\phi\in H^1(0,1)$. Write
\[
 H=N\Theta',\qquad G=N\Theta,\qquad w=\Theta-1 .
\]
For $t>s\ge0$ we have
\begin{equation}\label{e:1dheat}
\begin{aligned}
 F(t)&=E_N(t-s)F(s)-\int_s^t E_N(t-r)\divg_0H(r)\dd r,\\
 w(t)&=E_\Gamma(\delta(t-s))w(s)
      -\delta\Da\int_s^t E_\Gamma(\delta(t-r))G(r)\dd r .
\end{aligned}
\end{equation}
For any of these semigroups and $0<v\le1$,
\[
 \|\de_y^j E(v)\phi\|_q
 \le C v^{-j/2-(1/p-1/q)/2}\|\phi\|_p,\qquad
                  1\le p\le q\le\infty,\quad j=0,1,2,3 .
\]
Indeed the respective even or odd reflections give a heat
convolution on a circle of length two or four. The estimates
follow from the Gaussian by scaling and Young's inequality.
A derivative in the source variable gives the same bound. In
particular $E_N(v)\divg_0$ has the cost of one derivative.

The products $H,G$ are locally Lipschitz from
$C[0,1]\times W^{1,4}(0,1)$ for $(F,w)$ into $L^4(0,1)$.
The integral operators in these two norms are bounded by
$C\int_0^{t-s}(v^{-5/8}+v^{-1/2})\dd v$ times the supremum
of the source norms. A contraction on a ball about the free
solution gives local existence and uniqueness. Testing the
first equation by one gives conservation of the mean. On
any compact interval of existence the oxygen formula gives
a bounded $\Theta'$ from bounded $N,\Theta$. Testing the
equation for $N$ with $-N_-$, where $N_-=\max(-N,0)$, gives
\[
 \frac12\frac{\md}{\md t}\|N_-\|_2^2+\frac12\|N_-'\|_2^2
 \le \tfrac12\alpha^2\|\Theta'\|_\infty^2\|N_-\|_2^2 .
\]
The scalar energy tests follow by heat projection and time
averaging. Thus $N\ge0$. Comparison gives $0<\Theta\le1$,
using $\exp(-\delta\Da t\sup N)$ as a lower solution on the
compact interval.

Let $Z_*=\sup_{0\le t\le T}\|N(t)\|_\infty$ with $T$ in the
interval of existence. Use \eqref{e:1dheat} on the last unit
of time, shortened at zero. Since $\|G\|_1\le1$, the bound
$Cv^{-7/8}$ for the derivative from $L^1$ to $L^4$ gives
$\|\Theta'\|_4\le C$. The initial term vanishes if $s=0$,
and otherwise is estimated after unit time from $\|w(s)\|_\infty\le1$.
Consequently
\[
 \|H\|_2\le\|N\|_4\|\Theta'\|_4
             \le C\|N\|_1^{1/4} Z_*^{3/4}=C Z_*^{3/4}.
\]
In the formula for $N$ use its unit mass for the initial term
at lag one and $N(0)=1$ when the interval is shorter. The
flux costs $Cv^{-3/4}$ from $L^2$ to $L^\infty$. We obtain
$Z_*\le C+C Z_*^{3/4}$, hence a bound independent of $T$
and $\alpha$. The oxygen formula now gives
\[
 \|\Theta'(t)\|_\infty\le C\min\{\sqrt t,1\},\qquad
 \|\Theta(t)-1\|_\infty\le C\min\{t,1\}.
\]
For $F$, the constant Neumann mode is absent from the
integral in \eqref{e:1dheat}. The differentiated Neumann
series at lag $v\ge1$ is bounded by $Ce^{-\pi^2 v}$.
It follows that
\[
 \|F(t)\|_\infty\le C\sup_{r\le t}\|H(r)\|_\infty
 \left(\int_0^1 v^{-1/2}\dd v+\int_1^\infty e^{-\pi^2 v}\dd v\right).
\]
The local construction therefore continues for all times,
including at $\alpha=0$.

\smallskip
\noindent\emph{Step 2. Derivatives up to the boundary.}
The integrands for $F,\Theta'$ with bounded $H,G$ cost at most
$Cv^{-3/4}$ in $C^{1/2}$ for $v\le1$, by interpolation of the
bounds with zero and one further derivative. We again start
at $\max\{0,t-1\}$. Thus $F,N,\Theta'$ are bounded in $C^{1/2}$.
Over an increment $u\le1$, the new integrals for $F,\Theta'$
have uniform norm at most $C\sqrt u$. The changes of the
initial terms are at most $Cu^{1/4}$ by the Gaussian moment
of order $1/2$. For $\Theta'$ the reflection is odd at zero
and even at one. The value at zero is zero, so the reflected
function retains the same H\"older bound. Applying the argument
also to $w$ gives
\begin{equation}\label{e:HG}
 \|H(t+u)-H(t)\|_\infty+\|G(t+u)-G(t)\|_\infty\le C u^{1/4}.
\end{equation}

The derivative of the density flux requires some care since
$H(1,t)$ need not vanish. The sine and cosine expansions give
$\de_y E_N(v)\divg_0H=\de_{yy}E_D(v)H$.
Taking $u=\min\{1,t\}$ and subtracting the value $H(t)$
in the integral, we find
\begin{equation}\label{e:freezeH}
\begin{aligned}
 F'(t)={}&\de_y E_N(u)F(t-u)+(I-E_D(u))H(t)\\
 &-\int_0^u\de_{yy}E_D(v)\{H(t-v)-H(t)\}\dd v .
\end{aligned}
\end{equation}
One can first perform the integration for $v$ bounded away
from zero and pass to the limit in $L^2$. The last integral
converges also in $C^\vartheta$ by \eqref{e:HG}, since
$\int_0^1v^{-1-\vartheta/2+1/4}\dd v<\infty$.
For $u=t<1$ the first term is zero and
$\|E_D(t)H(t)\|_{C^\vartheta}\le
 C t^{-\vartheta/2}\|H(t)\|_\infty\le Ct^{(1-\vartheta)/2}$.
It follows that $F'$ is bounded in $C^\vartheta$, with the
boundary values $F'=H$ at both ends. In the oxygen formula
the same subtraction gives
\begin{align*}
 \Theta''(t)={}&\de_{yy}E_\Gamma(\delta u)w(t-u)
            +\Da(I-E_\Gamma(\delta u))G(t)\\
 &-\delta\Da\int_0^u\de_{yy}E_\Gamma(\delta v)
                          \{G(t-v)-G(t)\}\dd v .
\end{align*}
The cost in the last integral is now $Cv^{-3/4}$ in the
uniform norm. This proves \eqref{e:basebounds}. Interpolation
of time differences between $C^0$ and $C^{1,\vartheta}$
gives a uniform positive H\"older exponent in $C^1$, also
at $t=0$. These estimates do not require a second order
compatibility condition at the corner $(1,0)$.

\smallskip
\noindent\emph{Step 3. A positive lower bound in a strip.}
For use of the maximum principle we record the regularity at
positive times. On every interval separated from $t=0$ the
formula for $\Theta''$ gives spatial H\"older bounds of every
order below $1/2$ by the same integrable cost as in
\eqref{e:freezeH}. Interpolating spatially gives time H\"older
continuity of $\Theta''$ in the uniform norm on shorter intervals.
The equation for $N$ is a scalar heat equation with the bounded
drift $-\alpha\Theta'$ and zeroth order coefficient
$-\alpha\Theta''$ in the interior. Interior heat regularity,
or the same subtraction after localization, gives the classical
equations there. All first spatial derivatives have continuous boundary
values by Step 2.

The strong maximum principle gives $N>0$ in the interior for
positive times, since $N$ has mass one. A zero at an endpoint
would imply $N'=0$ by the flux condition, in contradiction
to the boundary point lemma. A bounded zeroth order coefficient
can be made nonpositive by an exponential change of the unknown.
Writing $z=1-\Theta$, we have
\[
       z_t-\delta z''+\delta\Da\,Nz=\delta\Da\,N>0,\qquad z(1,t)=0 .
\]
Hence $z>0$ in the interior and $\Theta'(1,t)>0$.

Suppose that $N(1,t)\Theta'(1,t)$ has infimum zero for
$0\le\alpha\le\abar$, $t\ge1$. Take a sequence $\alpha_j,t_j$
along which the product tends to zero, with $\alpha_j\to\alpha_*$
after extraction. Apply Steps 1 and 2 to the profiles at times
$t_j+s$, $-1/2\le s\le1/2$. Compactness in
$C([-1/2,1/2];C^1[0,1])$ gives a limit. Passage in
\eqref{e:1dheat} shows that this limit solves the same equations
with parameter $\alpha_*$ on this interval. It still has unit
bacterial mass, nonnegative density and $0\le\Theta\le1$.
The preceding maximum principle argument at $s=0$ contradicts
the vanishing of the product. Thus $F'(1,t)=N(1,t)\Theta'(1,t)$
has a uniform positive lower bound. The spatial H\"older estimate
for $F'$ proves \eqref{strip}.
\end{proof}

\subsection{Formation of the accumulation layer}\label{sec:initiallayer}
The zero flux condition and the positivity of $\Theta'(1,t)$
give $N'(1,t)>0$. To compare $N$ with its initial value,
we determine the density profile at distances of order
$\sqrt t$ below the surface.

For $z\ge0$ and $j=0,1,2,3$ put
\[
 I_j(z)=\int_0^\infty s^j e^{-(s+z)^2/4}\dd s,\qquad
 \phi(z)=\frac{I_2(z)}{2\sqrt\pi}.
\]
Define
\begin{equation}\label{e:accprofile}
 \Psi_\delta(z)=
 \begin{cases}
 \displaystyle
 \frac{\phi(z/\sqrt\delta)-\sqrt\delta\,\phi(z)}{1-\delta},
       &\delta\ne1,\\[6pt]
 \displaystyle\frac{\phi(z)+z\phi'(z)}{2},&\delta=1.
 \end{cases}
\end{equation}
The second expression is the limit of the first as $\delta\to1$.

\begin{lemma}\label{l:initiallayer}
Let $F$ and $\Theta$ be as in Lemma~\ref{layer}. As $t\downarrow0$,
uniformly for $0\le r\le1$ and $0\le\alpha\le\abar$, we have
\begin{equation}\label{e:earlyprofile}
 \begin{aligned}
 F(1-r,t)&=\delta\Da\,t\,\Psi_\delta(r/\sqrt t)+O(t^2),\\
 \Theta'(1,t)&=2\Da\sqrt{\delta t/\pi}+O(t^{3/2}).
 \end{aligned}
\end{equation}
The function $\Psi_\delta$ in \eqref{e:accprofile} has exactly
one zero $z_\delta>0$.
This zero is simple, with $\Psi_\delta>0$ on $[0,z_\delta)$
and $\Psi_\delta<0$ on $(z_\delta,\infty)$.
\end{lemma}

\begin{proof}
We use the distance $r=1-y$ to the upper surface, writing
$\widetilde F(r,t)=F(1-r,t)$ and similarly for $N$ and
$\Theta$. A prime on a function of $y$ still denotes the
upward derivative. Step~1 of the proof of Lemma~\ref{layer}
gives $\|\Theta'(t)\|_\infty\le C\sqrt t$ and
$\|\Theta(t)-1\|_\infty\le Ct$ for $0<t\le1$. Hence
\eqref{e:1dheat} and the estimate for the flux give
\[
 \|F(t)\|_\infty
 \le C\int_0^t(t-s)^{-1/2}\sqrt s\dd s\le Ct,\qquad
 \|N(t)\Theta(t)-1\|_\infty\le Ct .
\]

\smallskip
\noindent\emph{The leading terms.}
For $\lambda>0$ set $b_\lambda(r,t)=t\phi(r/\sqrt{\lambda t})$
on the half-line $r\ge0$. Differentiation and integration
by parts give
\[
 I_j'(z)=-\tfrac12\big(I_{j+1}(z)+zI_j(z)\big)
        =-j I_{j-1}(z)\quad(j=1,2).
\]
In particular, $\phi'=-I_1/\sqrt\pi$ and
$\phi''=I_0/\sqrt\pi=(I_2+zI_1)/(2\sqrt\pi)$. Hence
\[
 \phi''=\phi-\tfrac12 z\phi',\qquad
 \phi(0)=1,\qquad \phi'(0)=-2/\sqrt\pi .
\]
It follows that $\de_t b_\lambda=\lambda\de_{rr}b_\lambda$,
with zero initial value and with
\[
 b_\lambda(0,t)=t,\qquad
 \de_r b_\lambda(0,t)=-2\sqrt{t/(\pi\lambda)}.
\]
Consider
\[
 \theta_*=\delta\Da(b_\delta-t),\qquad
 F_*=\delta\Da\,\frac{b_\delta-\sqrt\delta\,b_1}{1-\delta}
   =\delta\Da\,t\,\Psi_\delta(r/\sqrt t),
\]
where the quotient is taken by continuity at $\delta=1$.
Since $(\de_t-\de_{rr})b_\delta=(\delta-1)\de_{rr}b_\delta$,
these functions solve
\[
 (\theta_*)_t=\delta(\theta_*)_{rr}-\delta\Da,\qquad
 (F_*)_t=(F_*-\theta_*)_{rr},\qquad
 \theta_*(0,t)=0,\quad (F_*-\theta_*)_r(0,t)=0
\]
and both vanish initially. These are the equations obtained
by replacing $N\Theta$ by one in the oxygen equation and $N$
by one in the flux for $F$.

\smallskip
\noindent\emph{The errors on the interval.}
Choose $\zeta\in C^\infty[0,1]$ equal to one on $[0,1/3]$
and zero on $[2/3,1]$. Replace each $b_\lambda$ in $F_*,\theta_*$
by $\zeta b_\lambda$, leaving the term $-\delta\Da\,t$
unchanged. Denote the resulting functions by $F_\zeta,\theta_\zeta$.
They satisfy the bottom conditions at $r=1$ and retain the
surface conditions. The errors
\[
 R_\theta=(\theta_\zeta)_t-\delta(\theta_\zeta)_{rr}+\delta\Da,\qquad
 R_F=(F_\zeta)_t-(F_\zeta-\theta_\zeta)_{rr}
\]
are $O(e^{-c/t})$ in the uniform norm for some $c>0$. Indeed,
all terms contain a derivative of $\zeta$, and for $r\ge1/3$
the Gaussian in $I_j$ gives this bound for $b_\lambda$ and
its first two spatial derivatives. The bound holds also for
their $\lambda$ derivatives near $\lambda=1$, which covers
the limiting quotient.

Put $w=\widetilde\Theta-1-\theta_\zeta$ and $v=\widetilde F-F_\zeta$.
Both have zero initial value. The function $w$ satisfies the
homogeneous mixed boundary conditions and
\[
 w_t-\delta w_{rr}
    =-\delta\Da(\widetilde N\widetilde\Theta-1)-R_\theta .
\]
Thus the heat estimates in Lemma~\ref{layer} give
\[
 \|w_r(t)\|_\infty
 \le C\int_0^t(t-s)^{-1/2}s\dd s\le Ct^{3/2}.
\]
In particular $\Theta'(1,t)=-(\theta_\zeta)_r(0,t)-w_r(0,t)$
gives the second formula in \eqref{e:earlyprofile}. For the
density we have
\[
 v_t=(v_r-J)_r-R_F,\qquad
 J=(\widetilde N-1)\widetilde\Theta_r+w_r,\qquad
 v_r-J=0\quad\mbox{at }r=0,1 .
\]
Since $\|J(t)\|_\infty\le Ct^{3/2}$, the Neumann formula
with the weak divergence in \eqref{e:1dheat} gives
\[
 \|v(t)\|_\infty\le
 C\int_0^t\big((t-s)^{-1/2}s^{3/2}+e^{-c/s}\big)\dd s
 \le Ct^2 .
\]
Here the weak divergence accounts for the boundary values
of $J$. As $\|F_\zeta(t)-F_*(t)\|_\infty=O(e^{-c/t})$, this proves
the first formula in \eqref{e:earlyprofile}.

\smallskip
\noindent\emph{The change of sign.}
Set $q=-\phi'/\phi=2I_1/I_2$. Differentiating this quotient
and applying Cauchy--Schwarz to $s^{1/2}$ and $s^{3/2}$ with
weight $e^{-(s+z)^2/4}$, we obtain
\[
 q'(z)=\frac{I_1(z)I_3(z)-I_2(z)^2}{I_2(z)^2}>0 .
\]
Write $a=\sqrt\delta$. If $a\ne1$, a zero of $\Psi_\delta$
is characterized by $\phi(z/a)/\phi(z)=a$. The ratio starts
at one and its logarithmic derivative is
\[
 q(z)-a^{-1}q(z/a).
\]
For $a<1$ this is at most $(1-a^{-1})q(0)<0$, so the ratio
decreases to zero. For $a>1$ it is at least
$(1-a^{-1})q(0)>0$, so the ratio increases to infinity.
In either case it crosses $a$ exactly once, with nonzero
derivative. For $a=1$ we have
$2\Psi_1(z)=\phi(z)(1-zq(z))$, and $zq(z)$ increases from
zero to infinity with strictly positive derivative.
Since $\Psi_\delta(0)=1/(1+\sqrt\delta)$, the signs follow.
\end{proof}

\section{The local solution map and the energy identity}\label{sec:local}

In this section we give the local theory used for both stability
and instability. We include the details of uniqueness since the
initial velocity in \eqref{spaces} is only in $D(\AAc^{1/4})$.
The physical solutions are real. In constructing and
differentiating the local solution map, we allow signed
initial concentrations. We use the complexified spaces for
analytic expansions and Fourier series, with inner products
linear in the first argument.

\subsection{The perturbation equations}
Write $Z_b=(n,z,\uu)=(m-N,c-\Theta,\uu)$ in this section.
Let $D_N=-\Delta$ with homogeneous Neumann conditions on the
space of functions of mean zero and $D_\Gamma=-\Delta$ with
homogeneous Neumann condition at the bottom and Dirichlet
condition at the top. We use the positive realizations by
the gradient forms. For the bacterial flux we put
\[
 \langle\divg_0 H,\phi\rangle=-\int_\Om H\cdot\na\ov\phi,
 \qquad \phi\in H^1(\Om).
\]
The same convention applies to a tensor flux with test
function in $\cV$. For fluxes of lower integrability the
pairing is taken first on smooth functions. In this way the
full normal flux condition is included in the equation.

Subtracting \eqref{vertical} from \eqref{e:pde} and projecting
the velocity equation gives
\begin{equation}\label{e:physical}
\begin{aligned}
 n_t+D_Nn={}&-\divg_0(\alpha n\na\Theta+\alpha N\na z)-N'u_3
                    -\divg_0(n\uu+\alpha n\na z),\\
 z_t+\delta D_\Gamma z={}&-\delta\Da(\Theta n+Nz)-\Theta'u_3
                      -\uu\cdot\na z-\delta\Da\,nz,\\
 \uu_t+\Sc\AAc\uu={}&-\Sc\,\Ra\PP(ne_3)-\PP\divg_0(\uu\otimes\uu).
\end{aligned}
\end{equation}
Here $\PP(Ne_3)=0$ and $\divg_0(N\uu)=N'u_3$.
Let $\LL_1(t)Z_b$ and $\cB_1(Z_b,Z_b)$ denote the linear
and quadratic terms on the right hand side, respectively,
using symmetric polarization for $\cB_1$. Set
$\cE(t)=\diag(e^{-tD_N},e^{-t\delta D_\Gamma},e^{-t\Sc\AAc})$.
The integral equation on $t\ge s$ is
\begin{equation}\label{e:mild}
 Z_b(t)=\cE(t-s)Z_b(s)
  +\int_s^t\cE(t-r)\{\LL_1(r)Z_b(r)+\cB_1(Z_b(r),Z_b(r))\}\dd r .
\end{equation}
For a continuous $\XX$ solution we may first read this equation
on each eigenfunction of the three diagonal operators.
The gradient forms have compact resolvent by the compact
embedding of their form spaces into $L^2$. The estimates below
justify the strong integral equation for the constructed solutions.

\subsection{Solutions on a fixed finite time interval}
\begin{lemma}\label{l:local}
Fix the parameters and $T_0>0$. For every $s\ge0$ the
solution map $\cF_{t,s}:Z_b(s)\mapsto Z_b(t)$ is defined
on a ball about zero in $\XX$, $s\le t\le s+T_0$, with radius
independent of $s$. It is analytic in the initial value.
Writing $\cT_b(t,s)=D\cF_{t,s}(0)$, we have
\begin{equation}\label{e:localmap}
 \cF_{t,s}(Z)=\cT_b(t,s)Z+\sum_{j\ge2}B^{b}_{j,t,s}[Z,\ldots,Z],
 \qquad \|B^b_{j,t,s}\|\le C_{T_0}^{\,j+1}.
\end{equation}
The bounds hold in $C([s,s+T_0];\XX)$ as well. An input at
horizontal frequencies $\xi_1,\ldots,\xi_j$ gives output only
at $\xi_1+\cdots+\xi_j$ in the $j$-linear map.
\end{lemma}
\begin{proof}
\smallskip
\noindent\emph{Step 1. The diagonal operators.}
The bottom boundary condition implies Poincar\'e's inequality
on $\cV$. Since $D(\AAc^{1/2})=\cV$, interpolation and the
three-dimensional Sobolev inequalities yield
\begin{equation}\label{e:embed}
 D(\AAc^{1/4})\hookrightarrow H^{1/2}\hookrightarrow L^3,\qquad
 D(\AAc^{3/8})\hookrightarrow H^{3/4}\hookrightarrow L^4.
\end{equation}
The spectral theorem gives
$\|\AAc^\gamma e^{-v\Sc\AAc}\|_{2\to2}\le C_\gamma v^{-\gamma}$
for $\gamma\ge0$. From the form definition,
$\|\AAc^{-1/2}\PP\divg_0 B\|_2\le\|B\|_2$. Hence
\begin{equation}\label{e:stokespath}
 \|\AAc^\gamma e^{-v\Sc\AAc}\PP(\divg_0 B+G)\|_2
 \le C_\gamma(v^{-1/2-\gamma}\|B\|_2+v^{-\gamma}\|G\|_2).
\end{equation}
For $0<v\le1$ the heat kernels on the reflected slab and
their first derivatives have $L^{4/3}$ norms bounded by
$Cv^{-3/8}$ and $Cv^{-7/8}$, respectively. This follows
from the corresponding Gaussian norms by periodization, as
in the proof of Lemma~\ref{layer}. Thus
\begin{equation}\label{e:heatpath}
 \|e^{-vD_N}\divg_0 H\|_4+
 \|e^{-v\delta D_\Gamma}G\|_{W^{1,4}}
             \le Cv^{-7/8}(\|H\|_2+\|G\|_2).
\end{equation}
The scalar semigroups are bounded and strongly continuous
in $L^4_0$ and $W^{1,4}_\Gamma$, respectively. For the latter
space the odd extension at the top belongs to $W^{1,4}$ by
the zero trace, and the bottom extension is even.

\smallskip
\noindent\emph{Step 2. The time weights.}
We use the fractional power method of Fujita and Kato
\cite{fujita-kato1964} (cf.\ also \cite{monniaux2006}).
Measure time from $s$ for the moment and set, for $0<T\le1$,
\[
 E_T=\sup_{0\le t\le T}\|Z_b(s+t)\|_\XX,\qquad
 V_T=\sup_{0<t\le T}t^{1/8}\|\AAc^{3/8}\uu(s+t)\|_2 .
\]
Use the norm $E_T+V_T$ on continuous $\XX$ paths for which
$t^{1/8}\AAc^{3/8}\uu(s+t)$ is continuous into $L^2_\sigma$
and tends to zero as $t\downarrow0$. This space is complete
by closedness of the fractional powers. The free solution
has norm bounded by $C\|Z_b(s)\|_\XX$. For the weighted trace
use dominated convergence in the spectral expansion of
$(t\AAc)^{1/8}e^{-t\Sc\AAc}\AAc^{1/4}\uu(s)$.

By \eqref{e:basebounds}, \eqref{e:stokespath} and
\eqref{e:heatpath}, the linear integral in \eqref{e:mild}
has norm at most $C T^{1/8}E_T$, with $C$ locally bounded
in the parameters. At time $r$ after $s$, the $L^2$ bounds
for the quadratic fluxes or sources without velocity, with
one velocity and with two velocities are, respectively,
\[
 CE_r^2,\qquad Cr^{-1/8}E_r V_r,\qquad Cr^{-1/4}V_r^2 .
\]
For example $\|n\na z\|_2\le\|n\|_4\|\na z\|_4$ and
$\|\uu\otimes\uu\|_2\le C\|\AAc^{3/8}\uu\|_2^2$.
The integrals in which the powers of time cancel are
\[
 \int_0^t(t-r)^{-7/8}r^{-1/8}\dd r,\quad
 \int_0^t(t-r)^{-3/4}r^{-1/4}\dd r,\quad
 t^{1/8}\int_0^t(t-r)^{-7/8}r^{-1/4}\dd r .
\]
Substitution of $r=t\sigma$ gives finite constants in all
three cases. The quadratic integral has norm on $[0,t]$
bounded by $C(t^{1/8}E_t^2+E_t V_t+V_t^2)$, which tends to
zero with $t$. Continuity away from zero follows by splitting
off the last short integral and using strong continuity on
the remaining interval.

\smallskip
\noindent\emph{Step 3. The solution map.}
The same estimates with two different inputs give Lipschitz
constant $C(T^{1/8}+\rho)$ for the integral on a ball of
radius $\rho$ in the path space. Choose $T,\rho$ small so
that this constant is below $1/2$. The ball is invariant for
$\|Z_b(s)\|_\XX\le\rho/(2C)$ after increasing $C$ to include
the free estimate. The iterates converge also for complex data
and are analytic in those data. The limit is analytic on a
smaller ball by uniform convergence. The derivative at zero
is the solution of the linear integral equation. The bounds
are independent of the initial time by Lemma~\ref{layer}.
A finite number of compositions, decreasing the initial
radius at each composition if necessary, covers $[s,s+T_0]$.
The Cauchy inequalities give a geometric bound for the
homogeneous polynomials of the Taylor expansion. For the
symmetric multilinear coefficients the additional factor
$j^j/j!\le e^j$ from polarization is absorbed in $C_{T_0}$.
This proves \eqref{e:localmap}. Finally the coefficients
of \eqref{e:physical} are independent of $x$. Differentiating
the commutation of the solution map with each horizontal
translation gives the assertion about frequencies.
\end{proof}

\subsection{Uniqueness and the energy identity}
We next remove the time weight from the uniqueness class.
We shall use the following estimates for the mixed Stokes
operator.
\begin{lemma}\label{l:stokes}
For $\vv\in D(\AAc)$ and tensors $B\in L^{3/2}(\Om)$,
\begin{equation}\label{e:stokesH2}
 \|\vv\|_{H^2}\le C\|\AAc\vv\|_2,\qquad
       \|\AAc^{-3/4}\PP\divg_0 B\|_2\le C\|B\|_{3/2}.
\end{equation}
\end{lemma}
\begin{proof}
Let $G=\AAc\vv$. On a horizontal wave vector $\xi$ of
length $\kappa>0$ write $v_\parallel$ and $v_T$ for the
horizontal components parallel and perpendicular to $\xi$,
respectively. We omit the hats. Testing the form equation
on this mode and using Cauchy's inequality yields
\[
 \|\vv'\|_2^2+\kappa^2\|\vv\|_2^2\le\|G\|_2\|\vv\|_2,\qquad
 \kappa^2\|\vv\|_2+\kappa\|\vv'\|_2\le2\|G\|_2 .
\]
Since $v_3''=-i\kappa v_\parallel'$, this controls $v_3''$.
The distribution $H=G+(\de_y^2-\kappa^2)\vv$ annihilates
compactly supported solenoidal tests. Taking successively
a transverse test and a longitudinal test with components
$(i\phi'/\kappa,\phi)$ gives $H_T=0$, $H_\parallel=i\kappa\pi$
and $H_3=\pi'$ for a distribution $\pi$. Incompressibility
gives $\pi''=\kappa^2\pi$. We have $\|\pi'\|_2\le C\|G\|_2$.
The two orthogonal functions $\cosh(\kappa(y-1/2))$ and
$\sinh(\kappa(y-1/2))$ have squared norms
$(\sinh(\kappa)/\kappa\pm1)/2$. Since their ratio is bounded
for $\kappa\ge\kappa_{\min}>0$, expansion in these two functions gives
$\kappa\|\pi\|_2\le C\|\pi'\|_2$. Hence $\|\vv_h''\|_2\le C\|G\|_2$.
At frequency zero the vertical component vanishes and
$-\vv_h''=G_h$. Summing by Parseval and using the bottom
Poincar\'e inequality proves the first bound. Interpolation
gives $D(\AAc^{3/4})\hookrightarrow H^{3/2}\hookrightarrow W^{1,3}$.
The second bound follows by duality against
$\na\AAc^{-3/4}\phi$ for $\phi\in L^2_\sigma$.
\end{proof}

\begin{lemma}\label{l:unique}
Every continuous $\XX$ solution $Z_b=(n,z,\uu)$ of
\eqref{e:mild} on $[0,T]$ satisfies
\[
 n\in L^2(0,T;H^1),\qquad z\in L^2(0,T;H^2),\qquad
 \uu\in L^2(0,T;\cV)\cap L^4(0,T;L^4).
\]
Two such real solutions with the same initial value agree.
For real solutions the bacterial mass is conserved and
\eqref{work} holds in integrated form at every time.
If $m_0,c_0\ge0$, then $m,c\ge0$. If in addition $c_0\le1$,
then $c\le1$ throughout the interval.
\end{lemma}
\begin{proof}
\smallskip
\noindent\emph{Step 1. Regularity of a continuous mild solution.}
On $[0,T]$ put $Y_\gamma=L^2(0,T;D(\AAc^\gamma))$ with its
homogeneous power norm. For the Stokes convolution
$\cI G(t)=\int_0^t e^{-(t-r)\Sc\AAc}G(r)\dd r$ one has
\[
          \|\cI G\|_{Y_\gamma}
              \le \Sc^{-1}\|\AAc^{\gamma-1}G\|_{L^2_tL^2_x}.
\]
Indeed the kernels $\lambda e^{-t\Sc\lambda}$ have $L^1(0,\infty)$
norm $1/\Sc$ for each eigenvalue $\lambda$. Apply Young's
inequality in time and sum the squared estimates. This also
defines the convolution by limits of finite projections.

Since $\uu\in C([0,T];L^3)$, for any $\epsilon>0$ we may write
$\uu=U_b+U_s$, where $U_b$ is bounded in space and time and
$\|U_s\|_{L^\infty_tL^3_x}<\epsilon$. To see this, cover the
compact range of $\uu$ by finitely many $L^3$ balls of radius
$\epsilon/2$ centered at bounded functions. Take the truncation
level larger than twice all their uniform norms. Above this
level $|\uu|$ is at most twice the distance pointwise to any
of the centers. Using a center for the ball containing $\uu(t)$
proves the assertion.

By \eqref{e:embed}, \eqref{e:stokesH2} and the form estimate,
\begin{align*}
 \|\AAc^{-3/4}\PP\divg_0(\vv\otimes U_s)\|_2
       &\le C\|\AAc^{1/4}\vv\|_2\|U_s\|_3,\\
 \|\AAc^{-1/2}\PP\divg_0(\vv\otimes U_s)\|_2
       &\le C\|\AAc^{1/2}\vv\|_2\|U_s\|_3 .
\end{align*}
Thus the linear map $\vv\mapsto-\cI\PP\divg_0(\vv\otimes U_s)$
is a contraction on both $Y_{1/4}$ and $Y_{1/2}$ for small
$\epsilon$. All other terms of the velocity formula belong
to $Y_{1/2}$, because $n,\uu\otimes U_b\in L^2_tL^2_x$ and
\[
 \int_0^T\|\AAc^{1/2}e^{-t\Sc\AAc}\uu(0)\|_2^2\dd t
                     \le (2\Sc)^{-1}\|\uu(0)\|_2^2 .
\]
The affine equation with these other terms fixed has a solution
in $Y_{1/2}$. Uniqueness in $Y_{1/4}$ identifies it with
$\uu$. Interpolating $L^2_tL^6_x$ with $L^\infty_tL^3_x$ now
gives $\uu\in L^4_tL^4_x$.

All fluxes and sources on the right of \eqref{e:physical} are
therefore in $L^2_tL^2_x$. Testing the finite heat projections
by the projected unknowns and passing to the limit gives
$n,z\in L^2_tH^1_x$. The time derivatives of the three
components belong to $L^2$ in the respective form duals.
Writing $G_z=z_t+\delta D_\Gamma z$, testing further by
$D_\Gamma z$ gives
\[
 \|\na z(t)\|_2^2+\delta\int_0^t\|D_\Gamma z\|_2^2\dd r
 \le \|\na z(0)\|_2^2+\delta^{-1}\int_0^t\|G_z\|_2^2\dd r .
\]
Thus $z_t\in L^2_tL^2_x$ and $z\in L^2_tH^2_x$, using the
mixed sine and cosine expansion.

\smallskip
\noindent\emph{Step 2. Uniqueness.}
Let $(a,b,\vv)$ be the difference of two solutions indexed
by $1,2$ and put
\[
 E=\|a\|_2^2+\|\na b\|_2^2+\|\vv\|_2^2,\qquad
 D=\|\na a\|_2^2+\|D_\Gamma b\|_2^2+\|\na\vv\|_2^2 .
\]
Subtract \eqref{e:pde} for the two solutions and multiply
the resulting momentum equation by $\Sc$. Test the three
evolution equations by $a,D_\Gamma b,\vv$, respectively.
The transports of $a,\vv$ by $\uu_1$ vanish in these tests.
The remaining flux in the density equation is
$m_2\vv+\alpha(a\na c_1+m_2\na b)$. The oxygen reaction is
$-\delta\Da(ac_1+m_2b)$. Integrate the velocity term containing
$\vv\cdot\na\uu_2$ by parts. By the bounds of the two solutions
in the continuous norms and $W^{1,4}\hookrightarrow L^\infty$,
for some $c_0>0$ we get
\begin{align*}
 \tfrac12 E'+c_0D\le{}&
 C(\|a\|_4+\|\na b\|_4+\|\vv\|_4)\sqrt D+C(E+\sqrt{ED})\\
 &+\|\uu_1\cdot\na b\|_2\|D_\Gamma b\|_2
                    +\|\uu_2\otimes\vv\|_2\|\na\vv\|_2 .
\end{align*}
The sum of the three $L^4$ norms is bounded by
$CE^{1/8}(E+D)^{3/8}$ by interpolation. For the last two
terms split both velocities as in Step 1 and use
$\|\na b\|_6+\|\vv\|_6\le C\sqrt D$. Their sum is bounded
by $C\epsilon D+C_\epsilon\sqrt{ED}$. Choosing $\epsilon$
small and applying Young's inequality gives $E'\le CE$.
Gronwall's inequality proves the assertion.

\smallskip
\noindent\emph{Step 3. Scalar bounds and kinetic energy.}
Testing the first equation by one gives conservation of mass.
In the test by $-m_-$ the fluid transport integrates to zero.
The remaining flux is bounded by
\[
 \alpha\|\na c\|_4\|m_-\|_4\|\na m_-\|_2
 \le \tfrac12\|\na m_-\|_2^2+
             C(1+\alpha^8\|\na c\|_4^8)\|m_-\|_2^2 .
\]
This follows by interpolation between $L^2$ and $H^1$ and
Young's inequality. We obtain $m\ge0$ by Gronwall's inequality.
The tests by $-c_-$ and $(c-1)_+$ are admissible at the top and
give the asserted bounds on oxygen. The tests are justified by
time averaging, first using smooth approximations to the
truncations. Finally $\uu\otimes\uu\in L^2_tL^2_x$ permits the
velocity energy test. The convection term integrates to zero
by incompressibility and the normal boundary condition. This
proves \eqref{work} almost everywhere and in integrated form.
\end{proof}

\subsection{The perfectly mixed solution and the steady state at rest}\label{sec:rest}
\begin{proof}[Proof of Proposition~\ref{p:vertical}]
\emph{(i)} By Lemma~\ref{layer}, $N=1+\alpha F$ and $\Theta$
solve \eqref{vertical} globally. Extend both functions to
$\Om$ by making them independent of $x$. With
\[
             p(y,t)=-\Ra\int_0^y N(z,t)\dd z
\]
we have $\na p=-\Ra\,N e_3$. Thus the momentum equation and
all the velocity boundary conditions hold for $\uu=0$, and
the two scalar equations reduce to \eqref{vertical}. The heat
formulas \eqref{e:1dheat} give the required continuity at
$t=0$. In the variables of \eqref{e:mild} this solution is
$Z_b=0$. Any other solution with the same initial data
satisfies \eqref{e:mild} with $Z_b(0)=0$. Lemma~\ref{l:unique}
gives equality on every common interval of existence, proving
the first assertion.

\smallskip\noindent
\emph{(ii)} Since $N=1+\alpha F$ and
$\Psi_\delta(0)=1/(1+\sqrt\delta)$, the first formula in
\eqref{e:earlyprofile} at $r=0$ gives the expansion of $N(1,t)$.
In particular $N(1,t)>1$ for all sufficiently small $t>0$.
The zero flux condition gives
\[
 N'(1,t)=\alpha N(1,t)\Theta'(1,t).
\]
The second formula in \eqref{e:earlyprofile} now proves
the asserted expansion of the surface gradient.

For such small $t$, the unit mass and continuity of $N$
imply that $N(y,t)<1$ somewhere in $(0,1)$. Consequently
$0<h(t)<1$, $N(1-h(t),t)=1$, and $N(y,t)>1$ throughout
$1-h(t)<y\le1$. By \eqref{e:earlyprofile}, uniformly for
$0\le z\le t^{-1/2}$,
\[
 \frac{N(1-z\sqrt t,t)-1}{\alpha\delta\Da\,t}
                    =\Psi_\delta(z)+O(t).
\]
Fix $0<\epsilon<z_\delta$. The right hand side is positive
on $[0,z_\delta-\epsilon]$ and negative at $z_\delta+\epsilon$
for all sufficiently small $t$, by Lemma~\ref{l:initiallayer}.
Thus $h(t)/\sqrt t\to z_\delta$. Substituting
$z=h(t)/\sqrt t$ gives $\Psi_\delta(h(t)/\sqrt t)=O(t)$.
Since $\Psi_\delta'(z_\delta)\ne0$, the mean value theorem
yields $h(t)/\sqrt t=z_\delta+O(t)$. For each fixed
$z>z_\delta$, the strict inequality $\Psi_\delta(z)<0$
gives the asserted depletion below the accumulation layer.

Finally, Step~3 in the proof of Lemma~\ref{layer} gives
$N(1,t)>0$ and $\Theta'(1,t)>0$ at every positive time.
The flux identity therefore gives $N'(1,t)>0$ for all
$t>0$. The uniform estimate in the strip follows from
$N'=\alpha F'$ and \eqref{strip}.

\smallskip\noindent
\emph{(iii)} By Lemma~\ref{l:steady} there is a unique positive
pair $(M,C)$ satisfying \eqref{stationary}. The same pressure
formula with $M$ in place of $N$ shows that $(M,C,0)$ is a
steady state. Also
\[
 C'(y)=\Da\int_0^y M(z)C(z)\dd z>0,\qquad
 M'(y)=\alpha M(y)C'(y)>0\qquad(0<y\le1).
\]

Conversely, let $(m,c,\uu)$ be a steady state of mean bacterial
density one. If $m^\perp=0$ or $u_3=0$, then $\WW=0$ by
\eqref{work}. The same identity gives $\|\na\uu\|_2^2=0$.
The bottom boundary condition yields $\uu=0$.

It remains to show that a steady state at rest is necessarily
vertical. Put $w=m e^{-\alpha c}$. The steady density equation
is $\divg(e^{\alpha c}\na w)=0$, with $e^{\alpha c}\na w$
having zero normal component. Testing by $w$ gives
\[
                \int_\Om e^{\alpha c}|\na w|^2=0 .
\]
This test is legitimate since the estimates in the proof of
Lemma~\ref{l:unique} give $m\in H^1(\Om)$ and $c\in H^2(\Om)$
for a steady solution. In particular $c$ is bounded and
$m\na c\in L^2(\Om)$ by the Sobolev embeddings in dimension
three. As $\Om$ is connected and the mass is positive, there
is a constant $a>0$ such that
\[
          m=a e^{\alpha(c-1)},\qquad
          \Delta c=\Da\,a c e^{\alpha(c-1)} .
\]
For any horizontal translation $h\in\mathbb T_A$ write
$c_h(x,y)=c(x+h,y)$ and $G(s)=s e^{\alpha(s-1)}$.
The same $a$ occurs in the equation for $c_h$. The difference
$c_h-c$ vanishes at the top and has zero normal derivative at
the bottom. Subtraction and testing by this difference yield
\[
 \int_\Om|\na(c_h-c)|^2+
 \Da\,a\int_\Om\big(G(c_h)-G(c)\big)(c_h-c)=0 .
\]
Since $c\ge0$ and $G$ is increasing on $[0,\infty)$, both
integrals vanish. The top trace now gives $c_h=c$ for every
$h$. Hence $c$ and $m$ depend only on $y$. The oxygen is
strictly positive, since a zero in $[0,1)$ would have zero
derivative and uniqueness for the scalar ordinary differential
equation would contradict $c(1)=1$. The mass condition gives
the normalization in \eqref{stationary}. Lemma~\ref{l:steady}
therefore gives $(m,c)=(M,C)$.

\smallskip\noindent
\emph{(iv)} Let $(N_\infty,\Theta_\infty)$ be the limit in
the stated spaces. By \eqref{e:basebounds} the orbit is
precompact in $C^1[0,1]\times C^1[0,1]$. Every convergent
subsequence at times tending to infinity has the same limit,
so convergence holds in this stronger topology. Test the
two equations in \eqref{vertical} by $\phi,\psi\in H^1(0,1)$,
respectively, with $\psi(1)=0$, and integrate over $[t,t+1]$.
The differences between the values at $t+1$ and $t$ tend to
zero. Passing to the limit gives
\[
 \int_0^1(N_\infty'-\alpha N_\infty\Theta_\infty')\phi'\dd y=0,
 \qquad
 \int_0^1(\Theta_\infty'\psi'
             +\Da\,N_\infty\Theta_\infty\psi)\dd y=0 .
\]
The mass and the top trace pass to the limit as well. These
are the stationary equations at rest in weak form, with the
normal flux conditions included. Part \emph{(iii)} identifies
the limit.
\end{proof}

\section{Proof of Theorem~\ref{stable}}\label{sec:stable}

We shall compare two solutions starting near the uniform
distribution and then compare each of them with the steady
state. In both comparisons we need bounds which remain valid
when $\Ra$ is large and $\alpha$ is small.

\subsection{A change of the density variable}
Put
\[
 n=\mu(m-1),\qquad \kappa=\mu^{-1},\qquad \sigma=\mu\alpha,
                  \qquad \mu=1+\Ra .
\]
The norm of a difference of $(n,c,\uu)$ in $\XX$ is exactly
the norm \eqref{e:mu} of the original difference. Absorbing
the constant force into the pressure, we obtain
\begin{equation}\label{stablepde}
\left\{\begin{aligned}
 n_t+\uu\cdot\na n&=\Delta n-\sigma\divg((1+\kappa n)\na c),\\
 c_t+\uu\cdot\na c&=\delta(\Delta c-\Da(1+\kappa n)c),\\
 \Sc^{-1}(\uu_t+\uu\cdot\na\uu)+\na\widetilde p
        &=\Delta\uu-(1-\kappa)ne_3,\qquad\divg\uu=0 .
\end{aligned}\right.
\end{equation}
Here $\int_\Om n=0$ and $n_y-\sigma(1+\kappa n)c_y=0$ at both
ends. The conditions on $c,\uu$ are unchanged. The system
extends to $0\le\kappa\le1$ and $\sigma=0$. At $\sigma=0$ the mixed
solution is $(0,c^0(t),0)$ for every $\kappa$, where
\[
 c^0(t)=C^0+e^{-\delta t(D_\Gamma+\Da)}(1-C^0),\qquad
 C^0(y)=\frac{\cosh(\sqrt{\Da}\,y)}{\cosh\sqrt{\Da}}.
\]
It converges exponentially to $E^0=(0,C^0,0)$ in the norm
of differences in $\XX$. This follows by reflection and
the positive first mixed eigenvalue.

\begin{lemma}\label{l:stableshift}
On each fixed interval $[0,T]$ the solution map of
\eqref{stablepde} is defined near each of the two initial
states $(0,1,0)$ and $E^0$ for all sufficiently small $\sigma\ge0$,
uniformly in $0\le\kappa\le1$. It is continuously differentiable
in the initial state with derivative continuous in operator
norm jointly in the initial state, $\sigma$ and $\kappa$. The bounds
hold also for the maps into the continuous path space.
\end{lemma}
\begin{proof}
Subtract either reference solution $(0,c^{\rm ref},0)$
at $\sigma=0$, where $c^{\rm ref}=c^0(t)$ or $C^0$. Both the
reference oxygen and its first derivative are bounded, by
the formula above and reflection of the derivative. The only
inhomogeneous term is the flux $-\sigma\na c^{\rm ref}$ in the
first equation. By \eqref{e:heatpath} its contribution on
a step of length $\tau\le1$ has path norm at most
$C\sigma\tau^{1/8}$. The linear integral is bounded by $C\tau^{1/8}$
times the path norm of the difference. In particular
$\|\uu\cdot\na c^{\rm ref}\|_2\le C\|\uu\|_2$.
The quadratic integral on a ball of radius $\rho$ has
Lipschitz constant at most $C\rho$ by Lemma~\ref{l:local}.
These constants are uniform for $0\le \sigma,\kappa\le1$.

Choose $\tau,\rho$ so that the contraction constant is less
than $1/2$. For small $\sigma$ and initial difference the ball
is invariant. The contraction is polynomial in the path and
in the two parameters. If $\Phi$ denotes its right hand side,
the derivative of its fixed point with respect to the initial
value is $(I-D_{\rm path}\Phi)^{-1}D_{\rm data}\Phi$.
The inverse is a uniformly convergent geometric series.
This proves continuity on one step. On that step the path
difference from the reference is bounded by a constant times
the sum of the initial difference and $\sigma$. Finitely many
iterations, with these two quantities sufficiently small,
give the assertion on $[0,T]$.
\end{proof}

\subsection{Contraction near the limiting steady state}
At $E^0$ with $\sigma=0$ the linearized equations in the order
$(n,\vv,w)$, $w=c-C^0$, are
\begin{equation}\label{e:tri}
\begin{aligned}
 n_t+D_Nn&=0,\\
 \vv_t+\Sc\AAc\vv&=-\Sc(1-\kappa)\PP(ne_3),\\
 w_t+\delta(D_\Gamma+\Da)w&=-\delta\Da\kappa C^0 n-v_3(C^0)' .
\end{aligned}
\end{equation}
The three diagonal semigroups decay exponentially in their
respective spaces, by the zero integral of $n$, the bottom
Dirichlet condition for the velocity and the mixed boundary
conditions for $w$. More explicitly, the maps from $L^2$
sources into the velocity and oxygen norms have bounds
\[
 C(1+t^{-1/4})e^{-\lambda t},\qquad
 C(1+t^{-7/8})e^{-\lambda t}
\]
for some $\lambda>0$. For $t\le1$ use
\eqref{e:stokespath}--\eqref{e:heatpath}, and for $t>1$
apply the same estimates on the last half unit of time
after $L^2$ decay. The analogous large time estimate for
the density follows from Neumann smoothing on the mean-zero
space. Take $\lambda$ smaller than all three decay rates.
The sources in \eqref{e:tri} have $L^2$ norms bounded by
the preceding components uniformly in $\kappa$.
For $0\le\gamma<1$ and $0<\lambda'<\lambda$ we have
\[
 \int_0^t(1+(t-s)^{-\gamma})e^{-\lambda(t-s)}
                      e^{-\lambda' s}\dd s
 \le e^{-\lambda't}\int_0^\infty(1+r^{-\gamma})
                       e^{-(\lambda-\lambda')r}\dd r .
\]
Applying this twice gives a bound $C e^{-\lambda't}$ in $\XX$
for the linearized solution operator, independent of $\kappa$.

\begin{proof}[Proof of Theorem~\ref{stable}]
Choose $T$ so that the last bound is less than $1/4$.
Denote the time-$T$ map of \eqref{stablepde} by $\Phi_{\sigma,\kappa}$.
By Lemma~\ref{l:stableshift} and compactness of $[0,1]$ for
$\kappa$, there are $\rho,\sigma_0>0$ such that
\[
 \sup_{\|Y-E^0\|_\XX\le\rho}
       \|D\Phi_{\sigma,\kappa}(Y)\|\le\tfrac12,\qquad
 \|\Phi_{\sigma,\kappa}(E^0)-E^0\|_\XX\le\rho/4
\]
whenever $0\le \sigma\le \sigma_0$. Here the ball is in the affine
space with the given traces and mean. In particular the map
takes the closed ball into itself. On the intervening time
interval $[0,T]$ the maps are uniformly Lipschitz on this
ball, decreasing the radius if necessary and then decreasing
$\sigma_0$.

For physical parameters the fixed point in this ball is the
steady state $\widetilde E=(\mu(M-1),C,0)$. Indeed
$\mu\|M-1\|_\infty\le\mu(e^\alpha-1)\le e\sigma$ for $\sigma\le1$.
Also
\[
 (C-C^0)''-\Da(C-C^0)=\Da(M-1)C,\qquad
                    (C-C^0)'(0)=(C-C^0)(1)=0 .
\]
Testing by $C-C^0$ and then using the equation bounds
$\|C-C^0\|_{H^2(0,1)}$ by $C_{\Da}\|M-1\|_2$, so the $W^{1,4}$
norm is $O(\sigma)$. Thus $\widetilde E$ lies in the ball when
$\sigma_0$ is small.

Next choose $T_0$ so that $(0,c^0(T_0),0)$ is within $\rho/4$
of $E^0$. By Lemma~\ref{l:stableshift} on $[0,T_0]$ we can
fix $P_-\le \sigma_0$ and $r>0$ so that if $\sigma<P_-$ and
$\|Z_b(0)\|_\mu<r$, both the mixed solution and the perturbed
one enter the ball at $T_0$. Their distance at that time is
bounded by $C\|Z_b(0)\|_\mu$.

Iteration gives global existence. On writing
$t=T_0+jT+\tau$, $0\le\tau<T$, the two differences in
\eqref{tracking} and \eqref{tosteady} are bounded respectively
by $C2^{-j}\|Z_b(0)\|_\mu$ and $C2^{-j}\rho$. Taking
$\omega=(\log 2)/T$ and enlarging the constant on $[0,T_0]$
proves both estimates. Finally
\[
 |\WW(t)|=\left|\int_\Om (m-N)u_3\right|
 \le C\|m-N\|_4\|\AAc^{1/4}\uu\|_2
 \le C\mu^{-1}\|Z_b(t)\|_\mu^2
\]
gives \eqref{nowork}. Uniqueness follows from Lemma~\ref{l:unique}.
\end{proof}

\section{The linearized problem along the vertical solution}\label{sec:linear}

In the rest of the paper we assume $0<\alpha\le\abar$ and
$\Ra>0$. We seek estimates for large $\alpha\Ra$ which do not
deteriorate as $\alpha$ tends to zero. The positive lower
bound in \eqref{strip} will be used for times $t\ge1$.
The solution on $[0,1]$ will enter the proof through its
first two variations at time zero.

\subsection{The equations in the scaled variables}
To balance the terms $-N'u_3$ and
$-\Sc\,\Ra\PP((m-N)e_3)$ in \eqref{e:physical}, we set
\begin{equation}\label{scaling}
 L=\sqrt{\Sc\,\alpha\Ra},\qquad
 X=(a,b,\vv)=\left(\frac{m-N}{\alpha},c-\Theta,-\frac{\uu}{L}\right).
\end{equation}
Recall that $N'=\alpha F'$. The linearized system is
\begin{equation}\label{lin}
\left\{\begin{aligned}
 a_t+D_Na&=-\divg_0(\alpha a\na\Theta+N\na b)+L F'v_3,\\
 b_t+\delta D_\Gamma b&=-\delta\Da(\alpha\Theta a+Nb)+L\Theta'v_3,\\
 \vv_t+\Sc\AAc\vv&=L\PP(ae_3).
\end{aligned}\right.
\end{equation}
The three quadratic terms to be added on the right are
\begin{equation}\label{quad}
 \divg_0(La\vv-\alpha a\na b),\qquad
 L\vv\cdot\na b-\delta\Da\alpha ab,\qquad
 L\PP\divg_0(\vv\otimes\vv).
\end{equation}
In particular the two couplings between the density and the
velocity have the same factor $L$. Denote by $\cT(t,s)$
the evolution for \eqref{lin}, and by $\cT^0(t,s)$ the
one obtained by deleting all three terms containing $L$.

We shall use times $t_i=1+i\Delta$, $i\ge0$, and write
$T_i=\cT(t_{i+1},t_i)$, $X_i=X(t_i)$. For each fixed
$\Delta>0$, Lemma~\ref{l:local} applied to
\eqref{lin}--\eqref{quad} gives
\begin{equation}\label{analytic}
 X_{i+1}=T_iX_i+\sum_{j\ge2} B_{j,i}[X_i,\ldots,X_i],
                 \qquad \|B_{j,i}\|\le C_{L,\Delta}^{\,j+1}.
\end{equation}
The constants and the radius can be chosen independently of
$i$, and the same expansion holds on the intervening paths.
Indeed the coefficients in the scaled equations are bounded
by $C(1+L)$, without a negative power of $\alpha$. We use
an analogous expansion from time zero to time one. The
notation $X_0$ always means $X(1)$.

\subsection{Estimates on all horizontal frequencies}
\begin{lemma}\label{l:high}
Let $L\ge1$. On any collection of frequencies of lengths at
least $b_*\ge0$ we have
\begin{equation}\label{high}
 \|\cT(t,s)\|_{\HH\to\HH}
 \le C_1\exp\{(C_0 L-c_0 b_*^2)(t-s)\},\qquad t\ge s,
\end{equation}
with $C_1,C_0,c_0>0$ independent of $L,\alpha$ and $b_*$.
For $\cT^0$ the estimate holds with $C_0$ in place of $C_0L$.
For each fixed $\Delta>0$,
\begin{equation}\label{e:smooth}
 \sup_{s\ge0}\|\cT(s+\Delta,s)\|_{\HH\to\XX}\le C_{L,\Delta},
 \quad
 \|\cT(t_n,t_i)\|_{\XX\to\XX}
     \le C_{L,\Delta}e^{C_0L(t_n-t_i)}\quad(n\ge i).
\end{equation}
On a fixed finite interval a bounded $\HH$ source with zero
initial value gives a continuous $\XX$ solution bounded by
$C_{L,\Delta}$ times the supremum of the source norm, where
$\Delta$ is the length of the interval.
\end{lemma}
\begin{proof}
For the linear problem let
$\cV_0=(H^1\cap L^2_0)\times H^1_\Gamma\times\cV$.
Multiply the oxygen energy by a large constant $B$ and put
$E=\|a\|_2^2+B\|b\|_2^2+\|\vv\|_2^2$. The density flux is
estimated by
\[
 |\langle\alpha a\na\Theta+N\na b,\na a\rangle|
 \le \tfrac12\|\na a\|_2^2+C\|a\|_2^2+C\|\na b\|_2^2 .
\]
The last term is absorbed by taking $B\delta$ large.
All remaining terms are bounded in absolute value by
$C(1+L)E$. Hence, for suitable $c,C>0$,
\[
       E'+c(\|\na a\|_2^2+\|\na b\|_2^2+\|\na\vv\|_2^2)
                          \le C(1+L)E .
\]
On the indicated frequencies the sum of the gradient norms
squared is at least $b_*^2 E/\max\{1,B\}$ by Parseval.
This proves \eqref{high} and also its version for $\cT^0$.

For completeness project on the first eigenfunctions of the
three diagonal operators, choosing them within horizontal
modes. The preceding estimate bounds the solutions on a finite
interval in $L^\infty_t\HH\cap L^2_t\cV_0$. The equations give
a bound for the time derivatives in $L^2_t\cV_0^*$, since the
diagonal projections are contractions in their form norms.
Weak convergence in the two time integral spaces suffices to
pass in every linear term. Integration against time tests gives
the prescribed initial value. For this pair of spaces,
$\md\|X\|_\HH^2/\md t=2\Real\langle X_t,X\rangle$ and
$X\in C_t\HH$, as follows by time regularization and passage
in the duality integral (cf.\ \cite{lions&magenes}). Applying the estimate to differences
gives uniqueness. On $\XX$ the first variation constructed
above has the same weak equation by the scalar and Stokes
energy bounds, and hence agrees with this evolution.

Over an interval of length $\Delta$, the sources of oxygen
and velocity are bounded in $L^2$ by \eqref{high}. On the
second half of the interval the spectral bound $Cv^{-\gamma}$
gives uniform bounds in their fractional domains of all orders
$\gamma<1$. For oxygen take $\gamma>7/8$. The mixed eigenfunction
expansion gives the embedding into $H^{2\gamma}$, hence into
$W^{1,4}$ in dimension three. The density flux is now bounded
in $L^2$ on the second half. Applying \eqref{e:heatpath} to
the density over this half interval proves the first bound in
\eqref{e:smooth}. Using this bound on the last step and
\eqref{high} on the preceding steps proves the second.
For a bounded source the diagonal convolution from zero data
is continuous into $\XX$ by the integrable bounds
$C(v^{-7/8}+v^{-1/4})$ for $v\le1$. The linear integral with
$\XX$ input has norm $C_L\tau^{1/8}$ on a short interval of
length $\tau$, as in Lemma~\ref{l:local}. Absorbing it and
iterating proves the last assertion.
\end{proof}

\subsection{The leading operator at a fixed time}
Let $\xi\in\Lambda\setminus\{0\}$ with $\Lambda$ as in
\eqref{e:lattice}. On a single mode we take $L^2$ inner
products of the Fourier coefficients over $(0,1)$. Put
$\kappa=|\xi|$ and $w=v_3$.
Incompressibility gives $v_\parallel=iw'/\kappa$. Thus the
longitudinal velocity space is identified with $H^1_0(0,1)$
with norm
\begin{equation}\label{e:long}
       \|\vv\|_2^2=\|w\|_2^2+\kappa^{-2}\|w'\|_2^2 .
\end{equation}
The identification on the $L^2$ closure follows by approximation
of $w$ by compactly supported smooth functions. The transverse
component satisfies a separate heat equation in \eqref{lin}.
Let $\JJ$ take a solenoidal velocity to $w$ and $\JJ^*$ be
its Hilbert space adjoint. On this mode the part of the linear
operator multiplied by $L$ is
\begin{equation}\label{e:frozen}
 \cB_\kappa(t)(a,b,\vv)=(F'\JJ\vv,\Theta'\JJ\vv,\JJ^*a).
\end{equation}
At frequency zero we take $\cB_0=0$, since $v_3=0$ and
$\PP(a(y)e_3)=0$. We use $\HH_\kappa$ for a modal space,
identifying wave vectors of the same length by rotation
of their horizontal velocity coordinates.

\begin{lemma}\label{l:freeze}
Let $\Delta=h/L$ with $h$ in a compact subinterval of $(0,\infty)$.
For any fixed finite collection of frequencies, uniformly in
$i\ge0$ and $0<\alpha\le\abar$, we have
\begin{equation}\label{freeze}
 T_{i,\kappa}=e^{h\cB_\kappa(t_i)}
       +\cT^0_\kappa(t_{i+1},t_i)-I+o(1)
      \quad\mbox{in }\mathcal L(\HH_\kappa)\quad(L\to\infty),
\end{equation}
where the subscript on an evolution denotes restriction to the
indicated mode.
\end{lemma}
\begin{proof}
Write $D(t,s)=\cT^0_\kappa(t,s)$. For a fixed vector $Z$ in the
form domain subtract the constant function $Z$ from $D(t,s)Z$.
In the resulting equation the source is bounded in the form
dual by $C\|Z\|_{\cV_0}$. Testing the difference as in
Lemma~\ref{l:high} and using Young's inequality gives
$\|(D(t,s)-I)Z\|_\HH\le C\sqrt{t-s}\|Z\|_{\cV_0}$ for $t-s\le1$.
For the adjoint use the transposed forms in reversed time with
the large energy weight now on the density. The same estimate
holds. By density, both $D$ and its adjoint tend strongly to
the identity, uniformly in $s,\alpha$ on each compact set of
vectors.

By \eqref{e:long}, $\JJ$ is compact into $L^2$. Thus
$\cB_\kappa(t)$ and its adjoint are compact, and belong to
norm precompact families by Lemma~\ref{layer}. It follows that
\[
 \|(D(t,s)-I)\cB_\kappa(r)\|+
 \|\cB_\kappa(r)(D(t,s)-I)\|=o(1)\quad(t-s\downarrow0)
\]
uniformly in $r\ge1$. For the first term apply strong convergence
on the union of the images of the unit ball, whose closure
is compact by a finite operator norm approximation. For the
second pass to adjoints.

Iterating variation of constants, the term with $j\ge1$
insertions has the form
\[
 L^j\!\!\int_{t_i<r_1<\cdots<r_j<t_{i+1}}\!\!\!
 D(t_{i+1},r_j)\cB_\kappa(r_j)D(r_j,r_{j-1})\cdots
              \cB_\kappa(r_1)D(r_1,t_i)\dd r_1\cdots\dd r_j ,
\]
with the intervening factors omitted for $j=1$. Its norm
is at most $C^{j+1}h^j/j!$. For each fixed $j$, replace
the profiles by their values at $t_i$ using Lemma~\ref{layer},
and then remove the factors $D$ next to the compact operators
by the preceding estimates. The result is
$h^j\cB_\kappa(t_i)^j/j!+o(1)$. The term without an insertion
is exactly $D(t_{i+1},t_i)$. Summation proves \eqref{freeze}.
In particular, no operator norm continuity of the parabolic
evolution at time zero has been used.
\end{proof}

\subsection{The positive eigenvalues}
Let $q(y,t)=F'(y,t)$ and put
\begin{equation}\label{e:freqscale}
 \mathfrak b(t)=\frac1\pi\int_0^1\sqrt{q(y,t)_+}\dd y,\qquad
 \mu_*(t)=\sqrt{\max_y q(y,t)} .
\end{equation}
Both have positive lower bounds for $t\ge1$ by \eqref{strip}.
We use \eqref{e:long} and \eqref{e:frozen} for every real
$\kappa>0$, including lengths not attained by the lattice.
Denote the positive eigenvalues of the compact self-adjoint
operator $\JJ^*q\JJ$ in decreasing order by $\lambda_{\kappa,j}^2$.

\begin{lemma}\label{weyl}
For $\kappa>0$ the positive eigenvalues of $\cB_\kappa$ are
the numbers $\lambda_{\kappa,j}$, $j\ge1$, and each is simple.
For fixed $j$, $\lambda_{\kappa,j}$ is strictly increasing in
$\kappa$ and $\lambda_{\kappa,j}/\kappa$ is strictly decreasing.
Moreover
\begin{align}
 \lambda_{\kappa,j}(t)&\longrightarrow\mu_*(t)
            &&(\kappa\to\infty,\ j\ \mbox{fixed}),\label{horiz}\\
 \lambda_{\kappa,\lfloor D\kappa\rfloor+i}(t)
   &=\frac{\mathfrak b(t)}{D}(1+o(1))
            &&(D\to\infty,\ i=0,1,\ \kappa\ge\kappa_{\min}).\label{vert}
\end{align}
The limits are uniform on the compact closure of the profiles
for $t\ge1$ and $0<\alpha\le\abar$. For finitely many positive
frequencies and finitely many indices the eigenvalues and
the distances between successive ones have positive lower bounds.
\end{lemma}
\begin{proof}
\smallskip
\noindent\emph{Step 1. Reduction to a Dirichlet problem.}
Eliminating $a,b$ from the eigenvalue equation with
$\lambda\ne0$ gives $\JJ^*q\JJ V=\lambda^2 V$. By
\eqref{e:long} the quotient on longitudinal fields is
\begin{equation}\label{e:quotient}
       \frac{\kappa^2\int_0^1 q|w|^2\dd y}
             {\int_0^1(|w'|^2+\kappa^2|w|^2)\dd y}.
\end{equation}
Testing on spaces of arbitrary finite dimension supported in
the strip \eqref{strip} gives infinitely many positive eigenvalues.
The scalar equation is
\[
      -w''+\kappa^2w=\kappa^2\lambda^{-2}qw,\qquad w(0)=w(1)=0 .
\]
The solution with $w(0)=0$ is determined by $w'(0)$, so each
positive eigenspace is one-dimensional. For $\|V\|_2=1$,
$w=\JJ V$, the right and left eigenvectors of $\cB_\kappa$
for $\lambda>0$ can be taken to be
\[
       (qw/\lambda,\Theta'w/\lambda,V),\qquad
                           (w/(2\lambda),0,V/2).
\]
Their inner product is one since $\int q|w|^2=\lambda^2$.
This excludes a generalized eigenvector of length two and
proves simplicity. All other nonzero spectral values are
negative square roots or purely imaginary roots, by compactness
and the self-adjoint reduction. Continuity of the positive
eigenvalues in $q$ follows from the variational formula.
Compactness and \eqref{strip} now give the assertion on gaps.

\smallskip
\noindent\emph{Step 2. Variation of the horizontal frequency.}
If $\kappa_2>\kappa_1$, the quotient \eqref{e:quotient}
strictly increases on every nonzero vector of the span of the
first $j$ positive eigenfunctions for $\kappa_1$, since its
numerator integral is positive there. Compactness of the unit
sphere in this span makes the improvement of the minimum strict.
For the quotient divided by $\kappa^2$ use the first $j$
eigenfunctions at $\kappa_2$ and compare in the opposite
direction. This proves the two monotonicity assertions.
For \eqref{horiz} take $j$ independent test functions supported
where $q>\max q-\epsilon$. On their span $\|w'\|_2/\|w\|_2$
is bounded. The same space works with $2\epsilon$ for all
profiles in a neighborhood. Taking a finite cover and using
$\lambda_{\kappa,j}\le\mu_*$ gives the limit.

\smallskip
\noindent\emph{Step 3. Variation of the vertical index.}
We give the counting argument since $q$ is allowed to change
sign. For $x>0$ the number $\mathcal N_\kappa(x)$ of positive
eigenvalues $\lambda_{\kappa,j}>x$ is the largest dimension
on which
\[
       \int_0^1(q-x^2)|w|^2\dd y
                -\frac{x^2}{\kappa^2}\int_0^1|w'|^2\dd y
\]
is positive definite on $H^1_0(0,1)$. Divide $(0,1)$ into
$m$ equal intervals and denote the infimum and supremum of
$q$ on each by $q_\nu^-$ and $q_\nu^+$. For a lower bound
impose a Dirichlet condition at each division point. For an
upper bound allow independent $H^1$ functions on the intervals.
The Dirichlet and Neumann eigenvalues on a piece are
$(\pi mj)^2$ with $j\ge1$ and $j\ge0$, respectively. Therefore
\[
 \frac{\kappa}{\pi x m}\sum_{\nu=1}^m\sqrt{(q_\nu^--x^2)_+}-m
 \ \le\ \mathcal N_\kappa(x)\ \le\
 \frac{\kappa}{\pi x m}\sum_{\nu=1}^m\sqrt{(q_\nu^+-x^2)_+}+m .
\]
Multiply by $x/\kappa$. First take $m$ large by uniform
equicontinuity of $q$ and then let $x\downarrow0$ using
$\kappa\ge\kappa_{\min}$. We obtain $x\mathcal N_\kappa(x)/\kappa=\mathfrak b(t)+o(1)$
uniformly. At $x=(1\pm\epsilon)\mathfrak b(t)/D$ the counts divided by
$D\kappa$ tend to $(1\pm\epsilon)^{-1}$. Since $D\kappa_{\min}\to\infty$,
the two counts bracket both indices in \eqref{vert}. This
proves the lemma.
\end{proof}

\section{Estimates using the two ends of a time interval}\label{s:weights}

The initial density in Theorem~\ref{disk} has only finitely
many horizontal frequencies. The nonlinear terms in
\eqref{quad} generate other frequencies, some of which may
grow faster than those present initially. We first choose
a rate between two consecutive eigenvalues on each of a
finite number of modes. At higher frequencies it suffices
to use \eqref{high}. In order to estimate the nonlinear terms
we need a relation between the rates at different frequencies.

\subsection{Choice of the rates}
\begin{lemma}\label{weight}
Let $K\ge2\kappa_{\min}$ and $a(t)=\mathfrak b(t)/D$, with $\mathfrak b(t)$ as in
\eqref{e:freqscale}. There is a lower bound on $D$, independent
of $K$, above which one can choose positive radial functions $r_\xi(t)$ on
$\Lambda$, uniformly continuous in $t\ge1$, satisfying
\begin{align}
 r_\xi&\ge0.95a,\qquad r_\xi\le1.05a
                         \quad\mbox{if }|\xi|\le2K,\label{e:wrange}\\
 r_{\xi+\nu}&\le r_\xi+r_\nu\qquad(\xi,\nu\in\Lambda),\label{e:wsum}\\
 |r_{\xi+\nu}-r_\xi|&\le0.2a
                         \qquad(|\nu|\le K).\label{e:winc}
\end{align}
The lower bound in \eqref{e:wrange} holds for every $\xi$.
Outside a fixed finite disk $r_\xi=C_*>C_0+1$.
For each nonzero frequency inside the disk, the rate is
either strictly above $\lambda_{|\xi|,1}$ or strictly
between two consecutive positive eigenvalues with fixed
indices. At zero it is above the spectrum. All these gaps
have positive lower bounds uniform in $t\ge1$ and
$0<\alpha\le\abar$ for fixed $K,D$.
\end{lemma}

\begin{proof}
Set $P=100K$, $m_*=\lfloor DP\rfloor$ and, omitting the
time argument in the proof, put
\[
     g(s)=\tfrac12(\lambda_{s,m_*}+\lambda_{s,m_*+1})
                           \quad(s>0),\qquad g(0)=0 .
\]
By Lemma~\ref{weyl}, $g$ is increasing and $g(s)/s$ is
decreasing. Thus for $s,t>0$,
\[
       g(s+t)=s\frac{g(s+t)}{s+t}+t\frac{g(s+t)}{s+t}
                         \le g(s)+g(t).
\]
For a lattice length $\kappa=|\xi|$ define
\begin{equation}\label{e:weightform}
 r_\xi=
 \begin{cases}
 a,&\kappa=0,\\
 (\lambda_{\kappa,m}+\lambda_{\kappa,m+1})/2,\quad
                   m=\lfloor D\kappa\rfloor,&0<\kappa\le P,\\
 g(\kappa),&P<\kappa\le Q,\\
 \min\{C_*,\,\mu_*+2\gamma+(\gamma/Q)(\kappa-Q)\},&\kappa>Q .
 \end{cases}
\end{equation}
We specify $Q,\gamma,C_*$ below. By \eqref{vert} the values
with $0<\kappa\le P$ lie between $0.98a$ and $1.02a$ when
$D$ is sufficiently large, uniformly in $K$ because
$\kappa\ge\kappa_{\min}$. This also holds for $g(P)$. The first two
lines dominate $g(\kappa)$ since $m\le m_*$. We increase
$D$ so that $1.02a\le\mu_*$ and $a\le1$.
Set $\gamma=\inf_{\alpha,t} a(t)/100>0$ on the indicated
parameter range. For fixed $K,D$ choose $Q>4P$ by
\eqref{horiz} so that $g(Q/2)\ge\mu_*-\gamma$, and choose
$C_*>\max\{C_0+1,\sup_{\alpha,t}\mu_*+3\}$. The lower bound
in \eqref{e:wrange} follows from monotonicity of $g$ and the
choices at the two ends. All values for $\kappa\le Q$ are
at most $\mu_*$.

We verify \eqref{e:wsum}. For an output of length at most $P$
use $1.02<2(0.95)$. For length in $(P,Q]$ use the triangle
inequality and subadditivity of $g$, since $r_\xi\ge g(|\xi|)$
also above $Q$. Suppose now that the output length is greater
than $Q$. If both input lengths are at most $Q$, one is larger
than $Q/2$. The sum of the input rates is at least
$\mu_*-\gamma+0.95a\ge\mu_*+3\gamma$. The output has length
at most $2Q$, so this suffices. If only one length exceeds $Q$,
its rate can increase by at most $\gamma$ upon adding the other
input. If both exceed $Q$, the affine function on the last
line of \eqref{e:weightform} has positive intercept and is
subadditive. Taking the minimum with $C_*$ preserves the
inequality, since if either input reaches $C_*$ there is
nothing to prove.

For \eqref{e:winc} the two lengths differ by at most $K$.
Within the first region the range is at most $0.04a$.
If $s\ge P$ and $0\le t\le K$, the decrease of $g(s)/s$
gives
\[
           g(s+t)-g(s)\le t\,g(s)/s\le K g(P)/P\le0.0102a .
\]
This also controls an increment across $P$ after allowing
$0.04a$ for the first region. The values within $K$ of $Q$
lie between $\mu_*-\gamma$ and $\mu_*+3\gamma$. Beyond the
join the slope is bounded by $\gamma/Q$. These estimates
prove \eqref{e:winc}. The cap $C_*$ is reached at a uniformly
finite length. Spectral separation and uniform continuity
now follow from Lemmas~\ref{layer} and \ref{weyl}, since
there are only finitely many other modes.
\end{proof}

\subsection{The linear equations on a finite interval}
Group the frequencies up to a fixed large length individually
and put the remaining ones in a single group denoted by
$\infty$. We take this length so large that the last group
has rate $C_*$. In the following sums the index $\xi$ runs
over the individual modes and this last group. Write
$Z_\xi$ for the corresponding projection, retaining the
horizontal exponential when using the norm on $\Om$.
The sum of the group norms is equivalent to the original
norm in both $\HH$ and $\XX$. Indeed the individual projections
are bounded by horizontal averaging and commute with the
Stokes operator, and the last projection is the identity
minus a finite sum.

Let $\Delta=h/L$ and set, for $0\le i\le n$,
\begin{equation}\label{e:weights}
 W_{\xi,i}^n=\exp\left(h\sum_{j=i}^{n-1}r_\xi(t_j)\right),
 \qquad |Z|_{i,n}=\sum_\xi W_{\xi,i}^n\|Z_\xi\|_\XX .
\end{equation}
In particular $W_{\xi,n}^n=1$. On one of the individual
frequencies write $r=r_\xi$ and let $P_i$ denote the spectral
projection of $\cB_{|\xi|}(t_i)$ onto the positive eigenvalues
larger than $r(t_i)$. Set $Q_i=I-P_i$. For the zero mode and
the last group we put $P_i=0$. The same argument below applies
to any finite collection of single frequencies with uniformly
continuous positive rates in fixed gaps, bounded away from
zero and separated uniformly from the spectrum. For this
linear estimate we do not need \eqref{e:wsum} or \eqref{e:winc}.

\begin{lemma}\label{bvp}
Let $h$ be sufficiently large and then $L$ sufficiently large.
For $Z_{i+1}=T_i Z_i+Y_i$, $0\le i<n$, we have
\begin{equation}\label{bnd}
 \max_{0\le i\le n}|Z_i|_{i,n}
 \le C\left(|Z_0|_{0,n}+\|Z_n\|_\XX+
                         \max_{i<n}|Y_i|_{i+1,n}\right),
\end{equation}
where $C$ is independent of $n$. On an individual frequency
put $\varpi_i=\exp(h\sum_{j<i}r(t_j))$. There is a bounded map
$\LL:\HH_{|\xi|}\to\ran P_0$ which equals the identity on
$\ran P_0$ and satisfies
\begin{align}
 \LL Z_0=0\quad&\Longleftrightarrow\quad
       \sup_{i\ge0}\varpi_i^{-1}\|\cT(t_i,1)Z_0\|_\HH<\infty,\label{kernel}\\
 \|\LL Z_0\|_\HH&\le C\left(\varpi_n^{-1}\|Z_n\|_\HH
                     +\max_{i<n}\varpi_{i+1}^{-1}\|Y_i\|_\HH\right).
                                                    \label{det}
\end{align}
The last estimate applies to inhomogeneous sequences.
The lower bounds on $h,L$ and the estimates for the normalized
equations in $\HH$ are uniform in $0<\alpha\le\abar$.
After increasing the lower bound on $L$, one may replace $h$
everywhere by any one number in $[h,2h]$.
\end{lemma}

\begin{proof}
\smallskip
\noindent\emph{Step 1. Estimates on a single time step.}
Work first in $\HH$ on one frequency. Put
$M_i=e^{-h r(t_i)}T_i$, suppressing the frequency in $T_i$.
We claim that for any prescribed small $\theta>0$ we can
choose $h$ and then $L$ so that
\begin{equation}\label{e:blocks}
 \|Q_{i+1}M_i\|+\|P_{i+1}M_iQ_i\|\le\theta,\qquad
 \|(P_{i+1}M_i|_{\ran P_i})^{-1}\|\le\theta .
\end{equation}
Empty blocks are omitted. To prove this, write
$B=\cB_{|\xi|}(t_i)$, $r_i=r(t_i)$. On $\ran Q_i$ the
spectrum of $B-r_i I$ lies to the left of a fixed line
$\Real z=-2g$ with $g>0$. By the resolvent formula for the spectral projections
\cite{kato1995}, the projections are uniformly bounded and
continuous in the profiles. For detail,
in a neighborhood of a fixed profile the same contour
separates these parts. The resolvents there are bounded
by a Neumann series. Finitely many such neighborhoods suffice
by compactness. Integration of $e^{hz}(z-B+r_i I)^{-1}Q_i$
around a rectangle enclosing the left part, with right edge
$\Real z=-g$, gives
$\|e^{h(B-r_i I)}Q_i\|\le Ce^{-gh}$.
On $\ran P_i$ the inverse of the exponential has the same
bound by the finite simple eigenvalue expansion.

By \eqref{freeze} the difference between $M_i$ and the
normalized exponential is bounded by
$(1+C_1 e^{C_0\Delta})e^{-h\inf r}+o(1)$ as $L\to\infty$
for fixed $h$. Also $\|P_{i+1}-P_i\|=o(1)$ by the uniform
time continuity of the profiles. The exponential is bounded
for fixed $h$ on the whole space. Thus projecting at $i+1$
instead of $i$ introduces an $o(1)$ error. The restriction
$P_{i+1}|_{\ran P_i}$ is an isomorphism onto
$\ran P_{i+1}$ for sufficiently large $L$, with inverse
norm at most two. Composition with this isomorphism and
a Neumann series for the perturbation prove \eqref{e:blocks}.
For the last group use
$\|M_i\|\le C_1 e^{-h(C_*-C_0)}$ by \eqref{high}. These
arguments are uniform if the step in the variable $Lt$
is taken in $[h,2h]$, since this is a compact interval
once $h$ has been fixed.

\smallskip
\noindent\emph{Step 2. One condition at each end.}
For $x_{i+1}=M_i x_i+y_i$ put
$p_i=P_i x_i$, $q_i=Q_i x_i$ and
$A_i=P_{i+1}M_i|_{\ran P_i}$. The equations become
\begin{equation}\label{e:both}
 \begin{aligned}
 q_{i+1}&=Q_{i+1}(M_i(p_i+q_i)+y_i),\\
 p_i&=A_i^{-1}(p_{i+1}-P_{i+1}M_i q_i-P_{i+1}y_i).
 \end{aligned}
\end{equation}
Prescribe $q_0$ and $p_n$. With the maximum of the two
supremum norms the right sides have Lipschitz constant
at most $\max\{2\theta,\theta(1+\theta)\}$ in the remaining
unknowns. Thus they define a contraction. Its fixed point
satisfies
\[
 \max_{0\le i\le n}\|x_i\|_\HH\le C\big(\|q_0\|_\HH+
                  \|p_n\|_\HH+\max_{i<n}\|y_i\|_\HH\big).
\]
Use $x_i=W_{\xi,i}^n Z_{i,\xi}$ and
$y_i=W_{\xi,i+1}^nY_{i,\xi}$. The ratio of the two consecutive
weights is $e^{-h r_\xi(t_i)}$ in forward time.
Summing over the finite list of groups proves the analogue
of \eqref{bnd} in $\HH$. For $i\ge1$ use
\[
 W_{\xi,i}^n\|Z_{i,\xi}\|_\XX
 \le C_{L,\Delta}W_{\xi,i-1}^n\|Z_{i-1,\xi}\|_\HH+
                          W_{\xi,i}^n\|Y_{i-1,\xi}\|_\XX
\]
by \eqref{e:smooth}. The embedding $\XX\hookrightarrow\HH$
and the given estimate of the initial value prove \eqref{bnd}.

\smallskip
\noindent\emph{Step 3. The initial component determined by the future.}
On the half-line starting at any $i$, prescribe $q_i$ and
use \eqref{e:both} with $y_j=0$ in the space of bounded
sequences. No terminal value is prescribed. The same
contraction gives a unique bounded solution. Its first
component has the form $p_i=J_iq_i$, where
$J_i:\ran Q_i\to\ran P_i$ is linear. The backward equation
in \eqref{e:both} gives $\sup\|p_j\|\le
\theta\sup\|p_j\|+\theta^2\sup\|q_j\|$, and hence
$\|J_i\|\le C\theta^2$. These graphs are invariant under
$M_i$, since the tail of a bounded solution is bounded.
They are also invariant under $T_i$ by linearity.

Write $F_i=P_i-J_iQ_i$. We have
\begin{equation}\label{e:intertwine}
       F_{i+1}M_i=\widehat G_i F_i,\qquad
       \widehat G_i=F_{i+1}M_i|_{\ran P_i},\qquad
       \|\widehat G_i^{-1}\|\le2\theta .
\end{equation}
Indeed $x-F_i x$ belongs to the graph, and
$\|\widehat G_i-A_i\|\le C\theta^3$ by \eqref{e:blocks}.
The inverse bound follows by a Neumann series. Set $\LL=F_0$.
For $x_i=\varpi_i^{-1}Z_i$, $y_i=\varpi_{i+1}^{-1}Y_i$, we have
$F_{i+1}x_{i+1}=\widehat G_i F_i x_i+F_{i+1}y_i$.
Iteration backwards with $2\theta<1$ proves \eqref{det}
by summation of a geometric series. In the homogeneous case
boundedness is equivalent to starting on the graph, which
proves \eqref{kernel}. The construction gives the bound by
$C\|Z_0\|_\HH$ for the supremum in \eqref{kernel} when it
is finite.
\end{proof}

\section{A sufficient condition for nonlinear instability}\label{sec:nonlin}

We now return to the nonlinear equation. Our purpose is to
test a disturbance of the density at time zero, whereas the
positive lower bound \eqref{strip} is available from time one.
We first evolve the disturbance up to time one. We then show
that a solution remaining small for a sufficiently long time
must satisfy two restrictions on its initial density. Only
the first two variations of the solution enter these restrictions.

\subsection{Two rates for the nonlinear estimates}
In this section fix $K\ge2\kappa_{\min}$ and a nonzero input frequency
$\xi_0\in\Lambda$ with $p=|\xi_0|\le K$. We shall examine the
second variation at $2\xi_0$, of length $\kappa=2p$.
At this frequency we use only the longitudinal subspace.
The scalar and vertical components $(a,b,v_3)$ give real
coordinates on this space, with complex linear extension for
Fourier coefficients. The horizontal longitudinal velocity is
$i v_3'/\kappa$.

Fix $J=51$. The reason for this choice, independent of all
the parameters, will be given in Section~\ref{sec:rank}.
Let
\[
 r^\#(t)=\tfrac12(\lambda_{\kappa,J}(t)+\lambda_{\kappa,J+1}(t)).
\]
By Lemma~\ref{weyl} it has a positive lower bound, uniform
also for $p\ge\kappa_{\min}$ by comparison with $2\kappa_{\min}$. Choose $D_2$ large
enough for Lemma~\ref{weight}, and put
\[
 D_1=1000D_2,\qquad a_\nu(t)=\mathfrak b(t)/D_\nu,\qquad
 A_{\nu,i}=h\sum_{j=0}^{i-1}a_\nu(t_j)\qquad(\nu=1,2).
\]
Let $a^-=\inf_{\alpha,t}a_1(t)>0$, $a^+=\sup_{\alpha,t}a_2(t)$
for $0<\alpha\le\abar$, $t\ge1$. We choose $D_2$ so large
that $\inf_{\alpha,t}r^\#(t)\ge40a^+$. The two families of
rates provided by Lemma~\ref{weight} for $D_1,D_2$ will be
used in the two cases of the nonlinear argument. On the
initial disk alone take an intermediate rate $r^{\rm test}_\xi$ given
by the same lemma with $D=50D_2$. Then
\begin{equation}\label{choices}
    19a_1\le r^{\rm test}_\xi\le0.022a_2\qquad(|\xi|\le K).
\end{equation}
We shall test the linear variation at this intermediate
rate. The first inequality will make the terminal value in
\eqref{det} negligible compared with the initial amplitude.
The second leaves room for a product of two first variations
in the estimate at the larger rate.

Apply Lemma~\ref{bvp} to all these choices, first fixing $h$
sufficiently large and then increasing the lower bound on $L$.
We also require $C_0/L<0.45a^-$ with $C_0$ from \eqref{high}.
The choice of $D_2$ is independent of $K$, whereas the bounds
on $h,L$ may depend on $K$. They can be imposed simultaneously
for the finitely many input and output frequencies under
consideration.

At the output frequency use $P_i,Q_i,J_i,F_i$ from the
proof of Lemma~\ref{bvp} with rate $r^\#$. Put
\begin{equation}\label{e:Pi}
 G_i=F_{i+1}T_{i,2\xi_0}|_{\ran P_i},\qquad
 \Pi_0=F_0,\qquad \Pi_i=G_0^{-1}\cdots G_{i-1}^{-1}F_i
                         \quad(i\ge1).
\end{equation}
Here and below a subscript given by a wave vector refers to
its own horizontal component. By \eqref{e:intertwine},
$\|G_i^{-1}\|\le2\theta e^{-h r^\#(t_i)}$. Hence
\begin{equation}\label{manyrows}
 \Pi_{i+1}T_{i,2\xi_0}=\Pi_i,\qquad
 \|\Pi_i\|\le C e^{-20 A_{2,i}},\qquad
                   \dim\ran\Pi_0=J .
\end{equation}
The maps take values in $\ran P_0$. They will be applied
to longitudinal components, with the transverse velocity
discarded.

\subsection{The first and second variations of the density data}
Write
\[
 \varrho=\ep/\alpha,\qquad e_f=(f,0,0),\qquad
          U_i=\cT(t_i,0)e_f .
\]
Thus $X(0)=\varrho e_f$ and $X_0=X(1)$ has the expansion
\begin{equation}\label{e:startmap}
 X_0=\varrho U_0+\varrho^2 V_0(f)+O_f(|\varrho|^3)
                                     \quad\mbox{in }\XX .
\end{equation}
For every $|\xi|\le K$ take the map $\LL_\xi$ of
Lemma~\ref{bvp} for $r^{\rm test}_\xi$. Define
\begin{equation}\label{e:Lmap}
          \LL f=(\LL_\xi(U_0)_\xi)_{|\xi|\le K}.
\end{equation}
If $\LL f=0$, \eqref{kernel} bounds $U_i$ at the
intermediate rates. We need a quadratic form which is defined
also for $\LL f\ne0$. For this reason we extend the bounded
part of the first variation as follows.

On each of these modes choose a right inverse $H_\xi$ of
$\LL_\xi$ on its range with values in smooth functions
belonging to $\XX$. This is possible since the range is
finite dimensional and such functions are dense in the
modal $\HH$ space. More precisely choose finitely many smooth
vectors whose images form a basis and invert the matrix on
their span. For longitudinal data use longitudinal vectors,
real in the coordinates described above, with conjugate choices
at opposite frequencies. The decoupled transverse component
is in the kernel by \eqref{kernel}. Put
\[
 (\widetilde U_0)_\xi=(U_0)_\xi-H_\xi\LL_\xi(U_0)_\xi,\qquad
           \widetilde U_i=\cT(t_i,1)\widetilde U_0 .
\]
All modes outside the initial disk are set to zero. We have
$\widetilde U_i=U_i$ when $\LL f=0$. By \eqref{kernel},
\eqref{choices} and \eqref{e:smooth} on the last step,
\begin{equation}\label{slow}
           \|\widetilde U_i\|_\XX
                    \le C e^{0.022 A_{2,i}}\|f\|_\infty .
\end{equation}
For $i=0$ use the smooth right inverse directly. In
particular no boundary trace for an eigenvector of
\eqref{e:frozen} is needed here.

Define a vector-valued quadratic form of $f$ by
\begin{equation}\label{Q}
 \cQ(f)=\Pi_0(V_0(f))_{2\xi_0}
       +\sum_{i=0}^\infty\Pi_{i+1}
                  \big(B_{2,i}[\widetilde U_i,\widetilde U_i]\big)_{2\xi_0}.
\end{equation}
The sum converges in quadratic form norm by \eqref{analytic},
\eqref{manyrows} and \eqref{slow}, since
$A_{2,i+1}-A_{2,i}\ge h\inf a_2>0$. Only pairs of initial
frequencies adding to $2\xi_0$ contribute, by the frequency
property of Lemma~\ref{l:local} and our modewise correction.
When $\LL f=0$, the expression is the accumulated second
variation at the output, transported by \eqref{manyrows}
to the space at time one.

\begin{prop}\label{escapecrit}
Let $K\ge2\kappa_{\min}$ and take $L$ sufficiently large, with a lower
bound independent of $0<\alpha\le\abar$. Suppose $f\in\cD_K$
satisfies
\begin{equation}\label{criterion}
       \LL f\ne0,\qquad\hbox{or}\qquad
                   \LL f=0\quad\hbox{and}\quad\cQ(f)\ne0 .
\end{equation}
Then $B_\alpha$ is nonlinearly Rayleigh--Taylor unstable in
the direction $f$ in the sense of Definition~\ref{rt}. For
each $0<\eta<\eta_0$ one can choose $\ep_\eta$ so that
\eqref{exit}, \eqref{am1} and \eqref{time} hold for every
$0<|\ep|<\ep_\eta$. The constants $c_1,c_2$ in \eqref{time}
depend only on $A_1,A_2,\Da,\delta,\Sc,\abar$ and $K$.
\end{prop}

\begin{proof}
All limits in this proof are taken as $|\varrho|\to0$ with
the parameters and $f$ fixed. Without a subscript the norm
will denote the $\XX$ norm. Let $\rho>0$ be small enough
for \eqref{analytic}. Consider steps up to the first index
$n$ at which $\|X_n\|\ge\rho$, including the step ending at
this index. Before this happens the solution can be continued
by the uniform local construction. At the first such index
$\|X_n\|\le C\rho$. The same upper bound holds on all
intervening paths, and on $[0,1]$ the bound is $C_f|\varrho|$.

Set $\ell_\varrho=\log(1/|\varrho|)$ and let $N_*$ be the
first index for which
\begin{equation}\label{e:horizon}
       A_{\nu,N_*}\ge\theta_\nu\ell_\varrho,\qquad
 (\nu,\theta_\nu)=
 \begin{cases}
     (1,3/4),&\LL f\ne0,\\
     (2,3/2),&\LL f=0,\quad\cQ(f)\ne0 .
 \end{cases}
\end{equation}
Thus $A_{\nu,N_*}=\theta_\nu\ell_\varrho+O(1)$, since
the increments are bounded above and below by positive
constants. We shall show that the first exit index is at
most $N_*$.

\smallskip
\noindent\emph{Step 1. Products in the weighted norms.}
Choose the rates for $D_\nu$ in the corresponding case.
For a fixed endpoint $n\le N_*$ and $i<n$,
\eqref{e:wsum} and positivity give
\[
 W_{\xi_1+\cdots+\xi_j,i+1}^n\le
                   W_{\xi_1,i}^n\cdots W_{\xi_j,i}^n .
\]
Consequently
\begin{equation}\label{e:multilinear}
 |B_{j,i}[Z^1,\ldots,Z^j]|_{i+1,n}
         \le C^{j+1}\prod_{l=1}^j |Z^l|_{i,n}.
\end{equation}
Indeed decompose each input into the groups of
Section~\ref{s:weights} and project the output onto each
possible group. For any nonzero term choose a contributing
tuple of characters. The weights are constant within a
group, so the displayed weight inequality applies to that
whole term. The unweighted bound follows from \eqref{analytic}
and boundedness of the group projections. The number of
group choices grows at most geometrically in $j$. This proves
\eqref{e:multilinear} for horizontal polynomials. Horizontal
Fej\'er sums converge in $\XX$ by continuity of translations,
which commute with $\AAc^{1/4}$. Passing to the limit proves
the assertion. The same estimate holds for the map on $[0,1]$
using weights at index zero on both sides.

\smallskip
\noindent\emph{Step 2. An estimate backwards from the endpoint.}
For $0\le i\le n$ put
\[
 Z_i=
 \begin{cases}
      X_i,&\nu=1,\\
      X_i-\varrho U_i,&\nu=2 ,
 \end{cases}
 \qquad
 M_n=\max_{0\le i\le n}|Z_i|_{i,n}.
\]
Here the subscript on $Z_i$ is a discrete index. We consider
only endpoints up to and including the first exit, always
with $n\le N_*$. We claim that
\begin{equation}\label{boot}
             M_n\le C\big(\rho+o(1)+M_n^2\big)
\end{equation}
provided $M_n$ is within a fixed small radius. The $o(1)$
is uniform in these endpoints.

If $\nu=1$, the weighted norm of the initial disturbance at
time zero with the weights $W_{\xi,0}^n$ is at most
$C_f|\varrho|e^{1.05 A_{1,n}}=o(1)$, since $1.05(3/4)<1$.
Expanding the map to time one gives $|Z_0|_{0,n}=o(1)$ by
Step 1. The nonlinear terms of \eqref{analytic} are bounded
in the output norm by $CM_n^2$. The terminal norm is at
most $C\rho$. Estimate \eqref{bnd} proves \eqref{boot}.

Let $\nu=2$. Now $U_i=\widetilde U_i$ and
$\sup_{i\le N_*}\|\varrho U_i\|=o(1)$ by \eqref{slow}.
Write $A_i=A_{2,i}$ for this case. For a sum of $j$ initial
frequencies, \eqref{e:wrange} and \eqref{e:winc} give
\[
           r_{\xi_1+\cdots+\xi_j}
                          \le (1.05+0.2(j-1))a_2 .
\]
For $j\ge2$, a term containing only $\varrho U_i$ is bounded
in the output norm by
\begin{equation}\label{products}
 C_f^j|\varrho|^j
 \exp\{(1.05+0.2(j-1))(A_n-A_i)+0.022j A_i\}.
\end{equation}
Indeed $U_i$ has its frequencies in the initial disk, and
we have used \eqref{slow} for each input. Since $A_n\le
(3/2)\ell_\varrho+O(1)$ and $0.022j<0.85+0.2j$, the last
bound is at most $(C_f')^j|\varrho|^{0.7j-1.275}$.
The exponent is at least $0.125$ and increases by $0.7$
at each further order. Summing gives $o(1)$. The terms of
order at least two in the map to time one obey the same
bound with $i=0$, so $|Z_0|_{0,n}=o(1)$.

For a term with both kinds of inputs, combine the frequencies
of the $Z_i$ inputs first by \eqref{e:wsum}. Each further
frequency from $\varrho U_i$ increases the weight by at most
$e^{0.2(A_n-A_i)}$. Together with its norm the extra factor is
\[
 C_f|\varrho|\exp\{0.2(A_n-A_i)+0.022A_i\}
                           \le C'_f|\varrho|^{0.7}.
\]
Hence the sum of mixed terms is $o(1)M_n$ for small $M_n$,
including the at most $2^j$ choices of inputs at order $j$.
The terms involving $Z_i$ alone cost $CM_n^2$ by Step 1.
The terminal norm is bounded by $C\rho+o(1)$. Applying
\eqref{bnd} to $Z_{i+1}-T_iZ_i$ and absorbing the mixed term
proves \eqref{boot} also in this case.

\smallskip
\noindent\emph{Step 3. Continuation of the estimate.}
We justify the smallness used in Step 2. Take $C\ge1$ in
\eqref{boot}. For each earlier $i$ we have
$W_{\xi,i}^{n+1}/W_{\xi,i}^n\le e^{h C_*}$. If
$M_n\le4C\rho$, this inequality and the unweighted bound
at $n+1$ give $M_{n+1}\le C'\rho$ for sufficiently small
$|\varrho|$, as long as the next endpoint is admitted.
Choose $\rho$ so that $C'\rho$ lies within the radius of
Step 2 and $(C'\rho)^2\le\rho$. Now \eqref{boot} gives
$M_{n+1}\le4C\rho$. Starting at $n=0$ proves the assertion
by induction. Using the lower bound in \eqref{e:wrange}
we have established
\begin{equation}\label{past}
 \|Z_i\|\le C\rho\exp\{-0.95(A_{\nu,n}-A_{\nu,i})\},
                          \qquad 0\le i\le n\le N_* ,
\end{equation}
up to and including the first exit. The constants multiplying
$\rho$ here can be fixed before its final choice.

\smallskip
\noindent\emph{Step 4. The solution must leave the ball.}
Suppose to the contrary that for a sequence $|\varrho|\to0$
there is no exit through $N_*$. In the first case apply
\eqref{det} to $X_i$ at each frequency of the initial disk,
with rate $r^{\rm test}_\xi$. By \eqref{choices} the terminal term
is at most $C\rho e^{-19 A_{1,N_*}}$. By \eqref{past} and
\eqref{analytic} the other term on the right is bounded by
\[
 C\rho^2\max_{i<N_*}
 \exp\{-19 A_{1,i}-1.9(A_{1,N_*}-A_{1,i})\}
       \le C\rho^2 e^{-1.9 A_{1,N_*}}.
\]
Both bounds are $o(|\varrho|)$ by \eqref{e:horizon}.
Apply \eqref{e:startmap} on the left of \eqref{det}, divide
by $|\varrho|$ and pass to the limit. This gives $\LL f=0$,
a contradiction.

In the second case write $A_i=A_{2,i}$ as before. Subtracting
the homogeneous equation for $\varrho U_i$, we have
\[
 \begin{aligned}
 Z_0&=\varrho^2 V_0(f)+O_f(|\varrho|^3),\\
 Z_{i+1}&=T_iZ_i+\varrho^2 B_{2,i}[U_i,U_i]+E_i,\\
 \|E_i\|&\le C_f\big(|\varrho|^3e^{0.066 A_i}
       +|\varrho|e^{0.022 A_i}\|Z_i\|+\|Z_i\|^2\big).
 \end{aligned}
\]
Here the pure terms of order at least three are bounded by a
constant times $\|\varrho U_i\|^3$ since this norm is small.
Take the component at $2\xi_0$, apply $\Pi_{i+1}$ and sum.
By \eqref{manyrows} the left side telescopes and we obtain
\begin{align*}
 \Pi_{N_*}(Z_{N_*})_{2\xi_0}
   ={}&\varrho^2\cQ(f)+O_f(|\varrho|^3)
               +\sum_{i<N_*}\Pi_{i+1}(E_i)_{2\xi_0}\\
    &-\varrho^2\sum_{i\ge N_*}\Pi_{i+1}
                      (B_{2,i}[U_i,U_i])_{2\xi_0}.
\end{align*}
The left side is $O(\rho e^{-20 A_{N_*}})$, and the last
line is $o(\varrho^2)$ by convergence of \eqref{Q}. By
\eqref{past}, the sum of the error norms after applying
$\Pi_{i+1}$ is at most
\[
 C_f\big(|\varrho|^3+
    |\varrho|\rho e^{-0.95 A_{N_*}}+\rho^2 e^{-1.9 A_{N_*}}\big).
\]
For example the second term contains a sum of
$e^{-(20-0.022-0.95)A_i}$, bounded by a geometric series.
Since $A_{N_*}\ge(3/2)\ell_\varrho$, every error is
$o(\varrho^2)$. Division by $\varrho^2$ gives $\cQ(f)=0$,
again a contradiction. Thus for all sufficiently small
$|\varrho|>0$ there is a first exit index $n\le N_*$.

\smallskip
\noindent\emph{Step 5. Downward transport before exit.}
The index $n$ tends to infinity as $|\varrho|\to0$, by
continuous dependence on any fixed finite interval. We claim
that $\max_{0\le t\le t_n}\WW(t)$ is bounded below by a
fixed positive number. Suppose that this maximum is at most
$\eta$. Since $\uu(0)=0$, \eqref{work} and the bottom
Poincar\'e inequality imply
\[
 \frac{\md}{\md t}\|\uu\|_2^2+2\Sc\,c_P\|\uu\|_2^2\le 2\Sc\,\Ra\eta,
 \qquad
 \sup_{t\le t_n}\|\vv(t)\|_2
      =L^{-1}\sup_{t\le t_n}\|\uu(t)\|_2\le C\sqrt{\eta/\alpha}.
\]

Let $j_0>1$ be an integer with $j_0<n$. We estimate the
scalar components on $[t_{n-j_0},t_{n-1}]$. Denote their
projection by $\pi_s$. They are independent of the velocity
under $\cT^0$. On the $i$th step put $Y(t)=\cT(t,t_i)X_i$.
The estimate on intervening paths in \eqref{analytic} gives
$\|Y(t)-X(t)\|_\HH\le C_L\rho^2$. In particular the vertical
velocity component of $Y(t)$ in scaled variables is bounded
in $L^2$ by $C\sqrt{\eta/\alpha}+C_L\rho^2$. For the two
scalar equations of $Y$ use $\cT^0$ and regard $L F'Y_{v,3}$
and $L\Theta'Y_{v,3}$ as sources, where $Y_{v,3}$ denotes
that component. Variation of constants and the quadratic
remainder at the endpoint give
\[
 \pi_s X_{i+1}=\pi_s\cT^0(t_{i+1},t_i)X_i+e_i,\qquad
          \|e_i\|_2\le C_L(\sqrt{\eta/\alpha}+\rho^2).
\]
Here and below the fixed step length is included in the
constant. Iterating and using the estimate for $\cT^0$ in
Lemma~\ref{l:high} and the velocity bound at $t_{n-1}$ gives
\[
 \|X_{n-1}\|_\HH\le C_1 e^{C_0 j_0\Delta}\|X_{n-j_0}\|_\HH
                         +C_{j_0,L}(\sqrt{\eta/\alpha}+\rho^2).
\]
Use \eqref{e:smooth} on the last step and add its nonlinear
remainder. By \eqref{past},
\begin{equation}\label{e:worklower}
 \rho\le\|X_n\|_\XX
 \le C_L e^{C_0 j_0\Delta}
       \big(C\rho e^{-0.95 h j_0 a^-}+o(1)\big)
                  +C'_{j_0,L}(\sqrt{\eta/\alpha}+\rho^2).
\end{equation}
The $o(1)$ allows for $\varrho U_{n-j_0}$ in the second case.
Since $C_0\Delta<0.45ha^-$, we may first fix $j_0$ so large
that the term proportional to $\rho$ on the right is at most
$\rho/4$. Next fix $\rho$ small enough for Steps~1--4 and
for $C'_{j_0,L}\rho^2\le\rho/4$. We can now choose
$\eta_0=\eta_0(\alpha,\Ra,f)>0$ so that
$C'_{j_0,L}\sqrt{\eta_0/\alpha}\le\rho/4$. For sufficiently
small $|\varrho|>0$ we have $n>j_0$ and the remaining term
is strictly less than $\rho/4$. This contradicts
\eqref{e:worklower} whenever $0<\eta\le\eta_0$.

Since $N^\perp=0$ and $\XX$ embeds continuously into $\HH$,
\eqref{work} and the Cauchy--Schwarz inequality give
\[
 |\WW(t)|\le\|m^\perp(t)\|_2\|u_3(t)\|_2
 \le\|m(t)-N(t)\|_2\|\uu(t)\|_2
 \le C_\Om\|Z_b(t)\|_{\XX}^2 .
\]
Decrease $\eta_0$ if necessary so that $C_\Om\eta_0\le1$,
and fix $0<\eta<\eta_0$. By continuity and $\WW(0)=0$,
there is a finite first passage time $\Tep\le t_n$ with
$\WW(\Tep)=\eta$. Hence
\[
       \|Z_b(\Tep)\|_{\XX}\ge\sqrt{\eta/C_\Om}\ge\eta,
\]
which proves \eqref{am1}. By \eqref{scaling} and the bounds
on the paths up to $t_n$, both $\|m^\perp\|_2$ and $\|u_3\|_2$
are bounded there by a constant $M_{\alpha,\Ra,f}>0$
independent of $\ep$. At $\Tep$ their product is at least
$\eta$, so \eqref{exit} holds with
$c_\eta=\eta/M_{\alpha,\Ra,f}$.

\smallskip
\noindent\emph{Step 6. Estimates of the first passage time.}
By the minimality of $N_*$ in \eqref{e:horizon} and
$a_\nu\ge a^-$ we have
$h a^-(N_*-1)\le A_{\nu,N_*-1}<\theta_\nu\ell_\varrho$.
Since $\Delta=h/L$ and $\theta_\nu\le3/2$, Steps~4 and~5 give
\[
 \Tep\le t_n\le t_{N_*}
      \le 1+\frac{h}{L}+\frac{3\ell_\varrho}{2La^-}.
\]
For the lower bound use variation of constants in
\eqref{analytic} and \eqref{e:smooth}. As long as the earlier
states are small,
\[
 \|X_i\|\le C_{L,f}|\varrho|e^{C_0hi}
       +C_L\sum_{j<i}e^{C_0h(i-j-1)}\|X_j\|^2 .
\]
Put $d_i=2C_{L,f}|\varrho|e^{(C_0+1)hi}$. Substitution of
$\|X_j\|\le d_j$ for $j<i$ bounds the sum including $C_L$
by $C'_L d_i^2$, since
$\sum_{m\ge1}e^{C_0h(m-1)-2(C_0+1)hm}<\infty$.
Induction therefore gives $\|X_i\|\le d_i$ while
$d_i\le(2C'_L)^{-1}$ and $d_i$ lies within the local radius.
Set $s_\varrho=\ell_\varrho/(2(C_0+1)L)$. Since $hi=L(t_i-1)$,
we have $d_i\le2C_{L,f}|\varrho|^{1/2}$ for $t_i\le s_\varrho$.
Thus for sufficiently small $|\varrho|$ the induction applies
throughout this interval.
The path estimate in \eqref{analytic}, together with the bound
on $[0,1]$, gives
\[
      \sup_{0\le t\le s_\varrho}\|X(t)\|_{\XX}
             \le C_{L,f}|\varrho|^{1/2}.
\]
By \eqref{scaling} we have
$\WW=\alpha L\int_\Om a^\perp v_3$. Hence
$\sup_{0\le t\le s_\varrho}|\WW(t)|\le C_{\alpha,\Ra,f}|\varrho|$.
For the fixed $\eta>0$ chosen in Step~5 this is less than
$\eta$ once $|\varrho|$ is sufficiently small. It follows that
$\Tep>s_\varrho$.

Put $s=\log(1/|\ep|)$. Since $\varrho=\ep/\alpha$, we have
$\ell_\varrho=s+\log\alpha$. With $\alpha,\Ra$ fixed, we may
take $|\ep|$ so small that
\[
        \tfrac12 s\le\ell_\varrho\le2s,\qquad
        a^-(L+h)\le s .
\]
Substitution in the two bounds for $\Tep$ yields
\[
 \frac{1}{4(C_0+1)}\,\frac{s}{L}
 \le\Tep\le\frac{4}{a^-}\,\frac{s}{L}.
\]
Thus \eqref{time} holds with $c_1=1/(4(C_0+1))$ and
$c_2=4/a^-$. The constant $C_0$ in \eqref{high} and the
lower bound $a^-$ were fixed before the choice of $f$ and
$\eta$ and are uniform in $\alpha,\Ra$. Finally, take $\ep_\eta$
to be the minimum of $(1+\|f\|_\infty)^{-1}$ and the bounds
on $|\ep|$ required in Steps~1--6. Then for every
$0<|\ep|<\ep_\eta$
the initial density is nonnegative and \eqref{exit},
\eqref{am1} and \eqref{time} hold simultaneously.
\end{proof}

\section{The second variation at the time of mixing}\label{sec:test}

It remains to choose $f$ in Proposition~\ref{escapecrit}.
Consider a fixed pair $\alpha,\Ra$ in the range of that proposition.
For a single horizontal input $\xi_0$ we write
\begin{equation}\label{e:qdef}
 q(g)=\cQ(e^{i\xi_0\cdot x}g(y)),\qquad
                 p=|\xi_0|,\qquad\kappa=2p .
\end{equation}
Here $\cQ$ is extended by complex bilinearity of its
polarization. In Sections~\ref{sec:test}--\ref{sec:selection}
$q$ denotes this quadratic map. It is real on real profiles
in the longitudinal coordinates. We shall show that one can
find three real linear functionals on $\ran P_0$ for which
every nontrivial real linear combination of the resulting
quadratic forms has infinite rank. The rank of a quadratic
form means the rank of the associated symmetric bilinear form.

There are two terms in \eqref{Q}. For the tests used below
the linearized solution at time one is smaller than any
negative power of the vertical frequency. Consequently the
infinite sum in \eqref{Q} will have this same property.
The first term, however, contains an interaction between
the two linearized solutions at times close to zero.
We compute this interaction in the present section.

\subsection{The adjoint equation}
For the computation only, put
\begin{equation}\label{e:localscale}
 L_0=\sqrt{\Sc\,\Ra},\qquad (a,b,\vv)=(m-N,c-\Theta,-\uu/L_0).
\end{equation}
This change from \eqref{scaling} is given by
$D_\alpha=\diag(\alpha,1,\sqrt\alpha)$. We use the same
letters for the new components in this section and the next.
The linear equations become
\begin{equation}\label{localLin}
\left\{\begin{aligned}
 a_t+D_Na&=-\alpha\divg_0(a\na\Theta+N\na b)+L_0N'v_3,\\
 b_t+\delta D_\Gamma b&=-\delta\Da(\Theta a+Nb)+L_0\Theta'v_3,\\
 \vv_t+\Sc\AAc\vv&=L_0\PP(ae_3).
\end{aligned}\right.
\end{equation}
We shall use $D_0=\delta\Da$. The advantage of
\eqref{e:localscale} is that the first variation of the
physical density is used as input. In particular the local
coefficients below have no negative powers of $\alpha$.

Let $\lambda$ be a real linear functional on $\ran P_0$ at
the frequency $2\xi_0$ in \eqref{e:Pi}. We call
$\lambda\Pi_i$ a row of $\Pi_i$. In real longitudinal
coordinates we identify a row with its representing vector
$\mathfrak l$. We write $\mathfrak l[Y]=(Y,\mathfrak l)_{\HH_\kappa}$
for its complex-linear action on $Y$. The same notation denotes
the duality pairing when $Y$ belongs to the form dual and
$\mathfrak l$ to the form domain. Transport the row
$\lambda\Pi_i D_\alpha^{-1}$ from $t_i$ backwards by the
adjoint of \eqref{localLin}. By \eqref{manyrows}, the answer
at $t\le t_i$ does not depend on which such $i$ is used.
Write it as
\[
                 \mathfrak l(t)=(A(t),B(t),V(t)),\qquad W=\JJ V .
\]
With $D_{N,\kappa},D_{\Gamma,\kappa}$ the two scalar operators
on this mode and $\cS_\kappa$ the longitudinal Stokes operator,
the equations are
\begin{equation}\label{e:adj}
\left\{\begin{aligned}
 -A_t+D_{N,\kappa} A&=\alpha\Theta'A'-D_0\Theta B+L_0 W,\\
 -B_t+\delta D_{\Gamma,\kappa} B
    &=\alpha\{-(NA')'+\kappa^2NA\}-D_0 NB,\\
 -V_t+\Sc\cS_\kappa V&=L_0\JJ^*(N'A+\Theta'B).
\end{aligned}\right.
\end{equation}
For example, the second-order expression in the second equation
pairs with a scalar test $b$ as
$\int_0^1 N(A'\ov{b'}+\kappa^2 A\ov b)\dd y$.
It has no boundary term when $A$ belongs to the Neumann
operator domain. The weak equations follow by transposing
the form equations of Lemma~\ref{l:high}.

\begin{lemma}\label{l:adj}
For fixed positive parameters the rows are bounded in the
form norms on $[0,1]$. Moreover, the map
\[
                  \lambda\longmapsto (A(0),B(0),W(0))
\]
is injective. Thus the real space of these triples has
dimension $J$.
\end{lemma}

\begin{proof}
\smallskip
\noindent\emph{Step 1. Regularity up to time zero.}
From \eqref{manyrows} and \eqref{high} over one step,
$\mathfrak l$ is bounded in $\HH$ on $[0,2]$ for fixed
parameters and fixed row. We may start at time two and
use reversed time $s=2-t$. Testing the reversed form
equations with a sufficiently large constant weight on $A$
gives the integral of the squared form norms over $0<s<2$.
Indeed the term $\alpha\int N A'\ov{B'}$ is absorbed by
half of the oxygen gradient term and part of the weighted
density gradient term. The other terms are of lower order.
In particular one may start in the first quarter of this
interval at a point of bounded form norm.

The first and third equations have $L^2$ sources in space
and time, using $A'\in L^2_sL^2_y$. Testing these equations
by $D_{N,\kappa} A$ and $\cS_\kappa V$, respectively,
gives bounded form norms and square integrable operator norms
on the remaining interval. Now
\[
 \|-(NA')'+\kappa^2NA\|_2
       \le \|N\|_\infty\|D_{N,\kappa}A\|_2+\|N'\|_\infty\|A'\|_2
\]
is square integrable in time. Testing the second equation
by $D_{\Gamma,\kappa} B$ proves the same estimates for $B$.
These assertions follow first on diagonal Galerkin projections
or by the scalar energy estimate of Lemma~\ref{l:unique}.
Thus on $0\le t\le1$ each component is continuous in its
form domain and its time derivative and operator applied to
it are in $L^2_tL^2_y$. The continuity follows also by testing
the spectral tails by the corresponding operator and using
square integrability of the source.

\smallskip
\noindent\emph{Step 2. Backward uniqueness.}
We give the logarithmic convexity argument of Agmon and
Nirenberg \cite{agmon-nirenberg1963} in the variables needed
here. To lower the order of the second equation set
\[
 Z=(A,D_{\Gamma,\kappa}^{-1/2}B,V),\qquad
 D=\diag(D_{N,\kappa},\delta D_{\Gamma,\kappa},\Sc\cS_\kappa).
\]
On $1\le s\le2$ we have $Z_s+DZ=G$, where
\[
                 \|G\|\le C(\|D^{1/2}Z\|+\|Z\|).
\]
Indeed the negative half power takes the divergence term of
the second equation into $L^2$ with norm at most $C\|A\|_{H^1}$
by its form definition, and $\|B\|_2$ is controlled by the
form norm of the second component of $Z$.
While $Z\ne0$ put $Q=\|D^{1/2}Z\|^2/\|Z\|^2$. We have
\begin{align*}
 \frac{\md Q}{\md s}
 &=\frac{-2\|(D-Q)Z\|^2+2\Real((D-Q)Z,G)}{\|Z\|^2}
                                          \le C(1+Q),\\
 \frac{\md}{\md s}\log\|Z\|^2
 &\ge-2Q-C(1+\sqrt Q).
\end{align*}
These identities and inequalities are justified by
$Z_s,DZ\in L^2$ in time, or by truncation in the spectral
basis and passage in the two integral norms. The first
inequality bounds $Q$ up to any proposed first zero. The
second then gives a positive lower bound for $\|Z\|$ up to
that time. For $\lambda\ne0$ the row at time one is nonzero
because $\Pi_0$ maps onto $\ran P_0$ and $D_\alpha$ is
invertible. Hence the row remains nonzero at time zero.
The longitudinal velocity is determined by $W$ by
\eqref{e:long}. This proves the lemma.
\end{proof}

\subsection{Two density inputs at the same horizontal frequency}
Use coordinates parallel to $\xi_0$ and vertical, omitting
the transverse coordinate. Let $(a_j,b_j,\vv_j)$ solve
\eqref{localLin} on the input frequency with data
$(g_j,0,0)$, $j=1,2$, and let $\na_p=(ip,\de_y)$.
The coefficient of the product of the two amplitudes in
the nonlinear forcing at frequency $2\xi_0$ is
\begin{equation}\label{forces}
\begin{aligned}
 Y_a={}&\divg_{0,\kappa}\{L_0(a_1\vv_2+a_2\vv_1)
                 -\alpha(a_1\na_p b_2+a_2\na_p b_1)\},\\
 Y_b={}&L_0(\vv_1\cdot\na_p b_2+\vv_2\cdot\na_p b_1)
                              -D_0(a_1b_2+a_2b_1),\\
 Y_v={}&L_0\PP_\kappa\divg_{0,\kappa}
                    (\vv_1\otimes\vv_2+\vv_2\otimes\vv_1).
\end{aligned}
\end{equation}
The subscript $\kappa$ in the divergence means that the
horizontal derivative is $i\kappa$ at the output.
Let $q_\lambda=\lambda q$. We use the cross term
$q_\lambda(g_1+g_2)-q_\lambda(g_1)-q_\lambda(g_2)$, without
a factor $1/2$. Its contribution from the first term in
\eqref{Q} equals
\begin{equation}\label{cp}
           \alpha^2\int_0^1
                  \mathfrak l(t)[Y(t)]\dd t .
\end{equation}
To see the factor, the change of variables $D_\alpha$ sends
an input $(g,0,0)$ in \eqref{scaling} to $(\alpha g,0,0)$
in \eqref{e:localscale}. The output transformation is already
included in $\mathfrak l$. Thus each of the two inputs in
\eqref{forces} supplies a factor $\alpha$.

Formula \eqref{cp} follows by differentiating \eqref{e:mild}
in the two amplitudes and testing the equation for the mixed
derivative with \eqref{e:adj}. The mixed derivative has zero
initial value, so only the time integral of the forcing
remains. For justification, on each fixed frequency
$D(\AAc^{1/4})\hookrightarrow H^{1/2}(0,1)^3\hookrightarrow L^4(0,1)^3$.
Each flux or source is therefore bounded in $L^2$ by a constant
times the product of the two $\XX$ norms. Lemma~\ref{l:adj}
bounds the test in the form domains. The identity follows
by passage from the finite form projections, or by integration
by parts in the form duality.

\subsection{The coefficients in the interior at short times}
The initial oxygen does not satisfy the compatibility condition
obtained by differentiating its value at the top in time.
For this reason we make the following local observation before
using higher-order expansions. In the interior the spatially
constant solution of the equations with no boundary present
is $N=1$, $\Theta=e^{-D_0t}$.
Put $D_\kappa=\kappa^2-\de_y^2$ as a differential expression
on the open interval.

\begin{lemma}\label{l:interior}
On each closed subinterval $I\subset(0,1)$ and for all
integers $j,m\ge0$,
\begin{equation}\label{e:flat}
 \|N(t)-1\|_{C^j(I)}+
 \|\Theta(t)-e^{-D_0t}\|_{C^j(I)}\le C_{I,j,m}t^m
                                  \qquad(0<t\le1).
\end{equation}
The functions $A,B,D_\kappa W$ in \eqref{e:adj} are bounded
in all local spatial $C^j$ norms up to time zero. The triple
$(D_\kappa A,D_\kappa B,D_\kappa W)$ admits time expansions
to any finite order at zero in those norms. The coefficients
are those of
\begin{equation}\label{e:jets}
\begin{aligned}
 \dot U_1&=D_\kappa U_1+D_0e^{-D_0t}U_2-L_0U_3,\\
 \dot U_2&=-\alpha D_\kappa U_1+(\delta D_\kappa+D_0)U_2,\\
 \dot U_3&=\Sc\,D_\kappa U_3
\end{aligned}
\end{equation}
with the indicated triple as initial value at zero.
Here a dot denotes differentiation with respect to the
dimensionless time $t$.
\end{lemma}

\begin{proof}
\smallskip
\noindent\emph{Step 1. The vertical profiles.}
For $I_1\Subset I_2\Subset(0,1)$ multiply the equations for
$N-1,\Theta-e^{-D_0t}$ by a cutoff supported in $I_2$ and
equal to one near $I_1$. The initial differences are zero.
The commutators contain only bounded functions and first
derivatives, by Lemma~\ref{layer}. They are supported a
positive distance from $I_1$. The heat kernel at this distance,
with any fixed number of derivatives, is bounded by $C_m t^m$
for each $m$. In the remaining terms use
$\|N\Theta'\|_\infty\le C\|\Theta'\|_\infty$ and
$N\Theta-e^{-D_0t}=(N-1)\Theta+\Theta-e^{-D_0t}$ locally.
With
$H_I(t)=\|N-1\|_{C(I)}+\|\Theta-e^{-D_0t}\|_{C^1(I)}$
the localized heat formulas give
\[
 H_{I_1}(t)\le C_m t^m+C\int_0^t(t-s)^{-1/2} H_{I_2}(s)\dd s .
\]
A bound $O(t^\gamma)$ on the larger interval gives
$O(t^{\gamma+1/2})$ on the smaller one, taking $m$ large.
Starting with the uniform bounds and nesting finitely many
intervals gives arbitrary powers of $t$.

We give the higher derivative estimate used to interpolate this
bound. On a slightly larger interval $I_2$ let $\psi$ be a
smooth cutoff, equal to one on $I_1$. Differentiate the
equations $j$ times in space and test by $\psi^2\de_y^j N$
and $B_*\psi^2\de_y^j\Theta$, with $B_*$ large. Write
\[
 \de_y^j(N\Theta')=N\de_y^{j+1}\Theta+
        \sum_{r=1}^j \binom jr\de_y^rN\,\de_y^{j+1-r}\Theta.
\]
The first term is absorbed by the two gradient terms using
Young's inequality and the choice of $B_*$. For $j\ge1$
the sum is bounded in $L^2(I_2)$ by
$C_j(\|N\|_{H^j(I_2)}+\|\Theta\|_{H^j(I_2)})$.
For $j=1$ use the bounded first derivatives. For $j>1$
apply the one-dimensional interpolation inequality to
$N'$ and $\Theta'$ between $L^\infty$ and $H^{j-1}$,
taking reciprocal exponents $(r-1)/(2(j-1))$ and
$(j-r)/(2(j-1))$. H\"older's and Young's inequalities give
the asserted bound. The product $N\Theta$ has the same
bound with an additional constant. Derivatives falling on
the cutoff cost terms of order at most $j$ after absorption.
With $U=(N,\Theta)$ this gives
\[
 \sup_{0\le t\le1}\|\de_y^j U(t)\|_{L^2(I_1)}^2+
 \int_0^1\|\de_y^{j+1} U\|_{L^2(I_1)}^2\dd t
 \le C_j\left(1+\int_0^1\|U\|_{H^j(I_2)}^2\dd t\right).
\]
One justifies the tests by interior difference quotients on
successively smaller intervals. The quotient of a product
is the sum of the corresponding products with one factor
translated, so the estimates hold uniformly for sufficiently
small increments. All initial differences of positive order
vanish on the enlarged interval. Starting with
\eqref{e:basebounds} and using the integral estimate at the
preceding order proves the bound by induction. Spatial
interpolation between the arbitrary small time powers and
these higher norms proves \eqref{e:flat}.

\smallskip
\noindent\emph{Step 2. Removal of the pressure in the adjoint.}
For a compactly supported smooth test $\phi$ let
$\cV_\kappa\phi=(i\phi'/\kappa,\phi)$ in longitudinal and
vertical coordinates. We have
$\cS_\kappa\cV_\kappa\phi=\cV_\kappa D_\kappa\phi$,
since the Laplacian of this compactly supported lift is
solenoidal and satisfies the normal condition.
Furthermore $\langle V,\cV_\kappa\phi\rangle=
\kappa^{-2}\langle D_\kappa W,\phi\rangle$. Testing the
last equation of \eqref{e:adj} by this lift gives in the
interior
\begin{equation}\label{e:curl}
  (D_\kappa W)_t
       = \Sc\,D_\kappa(D_\kappa W)-L_0\kappa^2(N'A+\Theta'B).
\end{equation}
The form bound for $V$ gives $W\in H^2$ since
$V_\parallel=iW'/\kappa$. Thus $D_\kappa W$ is bounded in
$L^2$. The scalar equations and \eqref{e:curl} in reversed
time form a parabolic system for $A,B,D_\kappa W$ in the
interior, with the additional lower-order term $W$ in the
first equation. The identity $W''=\kappa^2 W-D_\kappa W$
bounds the local $H^{j+2}$ norm of $W$ by the $H^j$ norm
of $D_\kappa W$ on a larger interval and the $L^2$ norm of $W$.
This follows first for $j=0$ by the interior first derivative
estimate and then by differentiation.

For clarity, localizing \eqref{e:curl} and testing in reversed
time gives the integral of $|\de_y D_\kappa W|^2$ on a
smaller interval. This test can be made after interior
convolution since the principal coefficient is constant and
the source is in $L^2$. Starting with this estimate and
Lemma~\ref{l:adj}, apply the differentiated energy argument
of Step 1 to the three equations with the larger constant
weight now on $A$. It absorbs the highest derivative from
$-(NA')'$ in the equation for $B$. All differentiated
coefficients are bounded on the larger interval by Step 1.
At each order use a time cutoff zero near the initial end
of the reversed interval and equal to one on a shorter
interval ending at $t=0$. Its derivative costs
only the time integral of the spatial norm already obtained
at the preceding order. This proves uniform local bounds of
every spatial order up to $t=0$. The equations
then give continuity there in every fixed lower spatial norm.

\smallskip
\noindent\emph{Step 3. Time expansions.}
Apply $D_\kappa$ to the first two equations of \eqref{e:adj}.
Use \eqref{e:flat} and \eqref{e:curl}. For
$U=(D_\kappa A,D_\kappa B,D_\kappa W)$ we obtain
\eqref{e:jets} with an error $O(t^m)$ in any fixed local
$C^j$ norm for arbitrary $m$. Integrate from zero to $t$ and
substitute the resulting formula for $U$ on the right
repeatedly. After $m$ substitutions the last iterated integral
is bounded by $C t^m$ using the spatial bounds through order
$j+2m$. Taylor expansion of the scalar $e^{-D_0t}$ in the
other integrals proves the assertion. This procedure avoids
time differentiation of the harmonic part of the pressure.
\end{proof}

\subsection{Rapidly oscillating initial densities}
For $\gamma>0$ write
\[
 F_\gamma(\tau)=\int_0^\tau e^{-\gamma(\tau-s)}e^{-s}\dd s
     =\begin{cases}
        (e^{-\tau}-e^{-\gamma\tau})/(\gamma-1),&\gamma\ne1,\\
        \tau e^{-\tau},&\gamma=1 .
      \end{cases}
\]
In this and the next section, $\tau=n^2t$ denotes rescaled
time, where $n$ is a large positive integer. We write
$O_*(n^{-j})$ for a bound $C n^{-j}e^{-c\tau}$ on an
amplitude after removing $e^{\pm iny}$, with its first spatial
derivative. The constant $c>0$ may be decreased to absorb
any fixed polynomial in $\tau$.

\begin{lemma}\label{vertosc}
Let $\sigma=1$ or $-1$ and $g\in C_c^\infty(0,1)$. On the
frequency $p$ take initial data $(e^{i\sigma ny}g,0,0)$
in \eqref{localLin}. For every integer $M_0>0$ there are
finite expansions in $1/n$, multiplied by $e^{i\sigma ny}$,
which approximate the solution with error $O(n^{-M_0})$
in $C([0,1];\XX)$. Each coefficient is supported in $\supp g$
and is a finite sum of spatial functions times polynomials
in $\tau$ times decaying exponentials. The expansions begin
with
\begin{equation}\label{e:expansion}
\begin{aligned}
 a^{\rm app}&=e^{i\sigma ny}
 \left(e^{-\tau}g+\frac{2i\sigma}{n}\tau e^{-\tau}g'
                                  +O_*(n^{-2})\right),\\
 b^{\rm app}&=-D_0n^{-2}e^{i\sigma ny}
 \left(F_\delta(\tau)g+\frac{2i\sigma}{n}
     (F_\delta(\tau)-\tau F_\delta'(\tau))g'+O_*(n^{-2})\right),\\
 v_3^{\rm app}&=e^{i\sigma ny}O_*(n^{-4}),\qquad
 v_\parallel^{\rm app}=e^{i\sigma ny}O_*(n^{-3}).
\end{aligned}
\end{equation}
In particular the first variation at time one is $O(n^{-M_0})$
in $\XX$ for every $M_0$.
\end{lemma}

\begin{proof}
Put $\epsilon=1/n$ in this proof. Write $D_p=p^2-\de_y^2$
and let $D_{D,p}$ denote its Dirichlet realization at both
ends. For the lift $\cV_p w=(iw'/p,w)$ the identities
\begin{equation}\label{e:lift}
 \PP_p(ae_3)=\cV_p p^2 D_{D,p}^{-1}a,\qquad
 \cS_p\cV_p w=\cV_pD_p w\quad(w\in C_c^\infty(0,1))
\end{equation}
follow from \eqref{e:long} and integration by parts. Indeed,
the first identity tested by $\cV_p\phi$ reduces to the
Dirichlet form equation for the vertical component. In the
second identity the compact support ensures both tangential
conditions.

After conjugation by $e^{i\sigma ny}$ the operator
$\epsilon^2D_p$ is $I-K_\epsilon$, where
$K_\epsilon=2i\sigma\epsilon\de_y-\epsilon^2D_p$.
For a compactly supported amplitude $g_1$ approximate the
Dirichlet inverse on $e^{i\sigma ny}g_1$ by
\begin{equation}\label{e:inv}
      \epsilon^2e^{i\sigma ny}\sum_{j=0}^{m}K_\epsilon^j g_1 .
\end{equation}
Applying $D_p$ gives $e^{i\sigma ny}(I-K_\epsilon^{m+1})g_1$.
Thus the error after applying $D_p$ is bounded in $L^2$
by $C_m\epsilon^{m+1}$ times the $H^{2m+2}$ norm of $g_1$.
The exact inverse followed by $\cV_p$ is bounded from $L^2$
to the velocity space. This estimates the error made in the
projection as well, including its possible effect away from
the support of $g_1$.

In the interior replace $N,\Theta$ by $1,e^{-D_0t}$.
With the common oscillation removed, the equations for the
three amplitudes $\widetilde a,\widetilde b,\widetilde w$ in
the variable $\tau$ become, to any prescribed finite order,
\begin{equation}\label{e:recin}
\begin{aligned}
 (\de_\tau+1)\widetilde a
  &=K_\epsilon\widetilde a+
                   \alpha(I-K_\epsilon)\widetilde b,\\
 (\de_\tau+\delta)\widetilde b
  &=\delta K_\epsilon\widetilde b-D_0\epsilon^2
         (e^{-D_0\epsilon^2\tau}\widetilde a+\widetilde b),\\
 (\de_\tau+\Sc)\widetilde w
  &=\Sc\,K_\epsilon\widetilde w+
             L_0p^2\epsilon^4\sum_{j=0}^m K_\epsilon^j\widetilde a .
\end{aligned}
\end{equation}
Use the exact solenoidal lift of $e^{i\sigma ny}\widetilde w$
for the velocity. Equate powers of $\epsilon$ after expanding
$e^{-D_0\epsilon^2\tau}$. At each order solve first for
$\widetilde b$, then for $\widetilde a$ and $\widetilde w$.
The only term of the same order on a right hand side is
$\alpha\widetilde b$ in the first equation. All initial
coefficients vanish except the order zero value $g$ for the
density. Convolution with $e^{-\delta\tau},e^{-\tau}$ and
$e^{-\Sc\tau}$ proves by induction the stated form of the
coefficients even if some of the three rates coincide.
For the coefficient of $\epsilon^3$ in $\widetilde b$ use
\[
 \int_0^\tau\{\delta(\tau-s)+s\}
                  e^{-\delta(\tau-s)}e^{-s}\dd s
             = F_\delta(\tau)-\tau F_\delta'(\tau).
\]
This identity follows by differentiating
$\int_0^\tau e^{-\lambda\delta(\tau-s)-\lambda s}\dd s
=\lambda^{-1}F_\delta(\lambda\tau)$ at $\lambda=1$.
This gives \eqref{e:expansion}.

We verify the error on the whole interval $[0,1]$.
Take the order of the inverse and of all truncated series
larger than $M_0+6$. Before returning to $t$, each omitted
term of the local equations has at least the next power of
$\epsilon$ times a polynomial in $\tau$ times $e^{-c\tau}$.
This holds also for the exponential Taylor remainder since
$0\le\epsilon^2\tau\le1$. Returning to $t$ costs
$\epsilon^{-2}$, and the lift costs at most $\epsilon^{-1}$.
The error from the Dirichlet inverse was estimated in
\eqref{e:inv}. On the common compact support the discarded
coefficient differences are $O((\epsilon^2\tau)^j)$ by
\eqref{e:flat} for every $j$. Taking $j$ large absorbs all
spatial derivatives of the oscillations. The approximating
solutions satisfy the boundary conditions identically near
both ends and have the exact initial values. Their residual
in \eqref{localLin} is consequently bounded by $C_{M_0}n^{-M_0}$
in $\HH$ uniformly for $0\le t\le1$. Lemma~\ref{l:high}
for a zero-data solution, conjugated by $D_\alpha$ at fixed
parameters, gives the error in $\XX$. At $t=1$ each finite
expansion is exponentially small in $n^2$ up to polynomial
factors. This proves the lemma.
\end{proof}

\subsection{Localization of the cross term}
Take
\begin{equation}\label{e:tests}
 g_1=e^{iny}\phi(y),\qquad
 g_2=e^{-iny}D_\kappa\psi(y),\qquad
                    \phi,\psi\in C_c^\infty(0,1;\R).
\end{equation}
We shall use either disjoint supports or $\phi=1$ near
$\supp\psi$. There is no condition on the vertical integral
of these profiles since the horizontal frequency is nonzero.

By Lemma~\ref{vertosc}, both first variations at time one
are $O(n^{-M_0})$ in $\XX$ for every $M_0$. The bounded
correction at time one defining $\widetilde U_0$ preserves
this estimate. Starting \eqref{slow} with that corrected
norm instead of $\|f\|_\infty$ gives
$C_{M_0}n^{-M_0}e^{0.022 A_{2,i}}$ for each subsequent
corrected variation. It follows from \eqref{manyrows}
that the entire cross term in the sum of \eqref{Q} is
$O(n^{-M_0})$. In \eqref{cp} we can replace the two
solutions by their finite approximations with any such
accuracy. Indeed their $\XX$ norms are uniformly bounded
by the linear integral estimates and the error is controlled
by the form pairing following \eqref{cp}.
For disjoint supports every product of the approximations
in \eqref{forces} vanishes before projection. In this case
the full cross term is $O(n^{-M_0})$ for every $M_0$.

Suppose now that $\phi=1$ near $\supp\psi$. Derivatives of
$\phi$ make no contribution. We describe explicitly the
polynomial differential operators giving the remaining
coefficients. On the second amplitude write $z$ for
$-i\de_y$, so that after integration by parts $z$ represents
$i\de_y$ on the row. The common factor $D_\kappa$ on $\psi$
can be moved onto the row since the local operators have
constant spatial coefficients. For a vertical wave number
$m$ put $h_m=p^2+m^2$. Substituting the Fourier variable in
\eqref{e:recin} is equivalent to expanding the equations
\begin{equation}\label{symbolinput}
 \dot a=-h_m a+\alpha h_m b,\qquad
 \dot b=-\delta h_m b-D_0(e^{-D_0t}a+b),\qquad
 \dot w=-\Sc\,h_m w+L_0p^2 h_m^{-1}a
\end{equation}
with initial values $(1,0,0)$. The horizontal velocity is
$-mw/p$. Initially the two wave numbers are $n,-n+z$.
For $H_z=\kappa^2+z^2$, the matrix acting on the initial
row triple after extracting $D_\kappa$ is obtained from
\eqref{e:jets} by replacing $D_\kappa$ by $H_z$. For later
use denote its three components by $A,B,W$ in the following
ordinary differential equations
\begin{equation}\label{jetsmatrix}
 \dot A=H_z A+D_0e^{-D_0t}B-L_0 W,\qquad
 \dot B=-\alpha H_z A+(\delta H_z+D_0)B,\qquad
 \dot W=\Sc\,H_z W .
\end{equation}
Only Taylor coefficients of \eqref{jetsmatrix} at $t=0$
are needed.

It is convenient to center the two wave numbers, writing
\[
              m_+=n+z/2,\qquad m_-=-n+z/2 .
\]
To recover the original convention one replaces $n$ in this
centered calculation by $n-z/2$ and expands again. Indeed for
a fixed real $z$ both descriptions give the same expressions
in the original time variable with this substitution. At
order $n^{-j}$ the coefficient changes only by a sum of
constant-coefficient derivatives of earlier coefficients,
by the binomial formula. The first nonzero coefficient, if
any, is therefore unchanged as a distribution. This reasoning
uses only identities of polynomials in $z$ at each finite order.

Let $a_\pm,b_\pm,w_\pm$ be given by \eqref{symbolinput} at
these centered wave numbers. Pairing \eqref{forces} with the
three entries of the row gives the following multipliers
\begin{equation}\label{symbols}
\begin{aligned}
 Y_A={}&\alpha\{(H_z/2-zn)a_+b_-+(H_z/2+zn)a_-b_+\}
                +2iL_0n(a_+w_--a_-w_+),\\
 Y_B={}&-D_0(a_+b_-+a_-b_+)+2iL_0n(b_+w_--b_-w_+),\\
 Y_W={}&2iL_0zn^2 w_+w_-/p^2 .
\end{aligned}
\end{equation}
For example $(2p,z)\cdot(p,m_\pm)=H_z/2\pm zn$ and
$(2p,z)\cdot(-m_\pm/p,1)=\mp2n$. The tensor divergence in
the velocity equation has horizontal entry
$-4iL_0 n^2w_+w_-/p$ and vertical entry zero. In the pairing
the conjugate horizontal component of the real row is
$-iW'/\kappa$. Transferring the derivative to the output
amplitude gives the factor $-z/(2p)$, yielding $Y_W$.
The projection may be omitted in this pairing since the row
is solenoidal.

Suppress for the moment the nonzero common factor $\alpha^2$
in \eqref{cp}. In
\[
                 \int_0^1 (A Y_A+B Y_B+W Y_W)\dd t
\]
put $t=\tau/n^2$, expand in $1/n$ and integrate each coefficient
in $\tau$ from zero to infinity. Denote the polynomial row
at order $n^{-j}$ acting on the three initial values by
$M_j(z,L_0)$. In the centered convention the corresponding
distribution paired with $\psi$ is
\begin{equation}\label{distribution}
 M_j(i\de_y,L_0)D_\kappa(A(0),B(0),W(0))^{\mathsf T}.
\end{equation}
In \eqref{distribution} the functions are the actual adjoint
components of \eqref{e:adj}. To justify the calculation,
truncate \eqref{e:recin} beyond the desired order and use
Lemma~\ref{l:interior} on a neighborhood of $\supp\psi$.
An error $O(t^m)$ from the row contributes at most
$C n^{-2m-2}\int_0^\infty(1+\tau)^C e^{-c\tau}\dd\tau$
before any fixed powers of $n$ from differentiation. We can
choose $m$ arbitrarily large. The coefficients are integrable
by Lemma~\ref{vertosc} and extending the upper limit $n^2$
to infinity changes them by exponentially small terms.
This also justifies the change of the large parameter above
at every fixed real $z$. No large time behavior of solutions
of \eqref{jetsmatrix} is being assumed.

\section{Independence of the quadratic forms}\label{sec:rank}

We now show that the short-time calculation gives sufficiently
many independent conditions on the initial density. A possible
difficulty is that the first coefficient which detects the
velocity component of the adjoint may vanish for a particular
Schmidt number. We give the next coefficient needed in this
case. In particular the number of adjoint solutions used in
Section~\ref{sec:nonlin} can be fixed in advance.

\subsection{Three coefficients of the second variation}
\begin{lemma}\label{symbolrank}
For each $\Sc>0$ there is $m\in\{8,10\}$ such that for fixed
$p>0$ and all sufficiently large $L_0$ the matrix
\[
             \cM(z,L_0)=
              \begin{pmatrix} M_4(z,L_0)\\ M_6(z,L_0)\\
                                      M_m(z,L_0)\end{pmatrix}
\]
has determinant a nonzero polynomial in $z$ of degree at
most $14$. The lower bound on $L_0$ is uniform for
$0<\alpha\le\abar$.
\end{lemma}

\begin{proof}
\smallskip
\noindent\emph{Step 1. Powers of $L_0$ and $n^{-1}$.}
In \eqref{symbolinput} the functions $a,b$ are independent
of $L_0$ and $w$ is proportional to $L_0$. In \eqref{jetsmatrix}
the initial $W$ influences the first two entries through
one factor $L_0$. Thus the first two columns of every $M_j$
have degree at most two in $L_0$ and the last column has
degree at most three.

For fixed $z$, the quantities $a_\pm,b_\pm,w_\pm$ start at
orders $1,n^{-2},L_0 n^{-4}$, respectively, with the same
leading coefficients for the two signs. A difference of the
two interchanged products therefore gains one power of $n^{-1}$.
In the first line of \eqref{symbols} the term with $zn$
multiplies such a difference. Including the time factor
$n^{-2}$, the chemical terms in the first two lines start
at order $n^{-4}$ and their advective terms at
$L_0^2n^{-6}$ and $L_0^2n^{-8}$, respectively. The last line
starts at $L_0^3n^{-8}$. In \eqref{jetsmatrix} the transfer
from initial $W$ to $A$ begins at $L_0 n^{-2}$ and that to
$B$ at $L_0 n^{-4}$. The transfer from initial $B$ to $A$
begins at $n^{-2}$. Hence the matrix has the following form,
where each asterisk denotes a polynomial independent of $L_0$,
possibly different at different occurrences,
\begin{equation}\label{e:ranktable}
\begin{array}{c|ccc}
       & A(0)&B(0)&W(0)\\ \hline
 M_4   & * & c_b &0\\
 M_6   & *+L_0^2 u(z)& * & L_0 *\\
 M_m   & *+L_0^2 * & *+L_0^2 * & L_0 *+L_0^3 v_m(z).
\end{array}
\qquad
 c_b=2D_0^2\int_0^\infty e^{-\tau}F_\delta(\tau)\dd\tau>0 .
\end{equation}
Indeed the entry $c_b$ comes from $-D_0(a_+b_-+a_-b_+)$
using \eqref{e:expansion}. Interchanging the two integrations
gives $c_b=D_0^2/(1+\delta)$. We have to verify that $u$
and one of $v_8,v_{10}$ are nonzero polynomials.

\smallskip
\noindent\emph{Step 2. The highest powers of $z$.}
To collect the powers of $z$ put
\[
 r=\frac{z}{2n},\qquad a=(1+r)^2,\qquad b=(1-r)^2 .
\]
In the integral formulas in this proof $a,b$ without subscripts
denote these two numbers. In scaled time the two input
multipliers $h_{m_\pm}/n^2$ are $a+p^2/n^2$ and $b+p^2/n^2$,
and $H_z/n^2=4r^2+\kappa^2/n^2$. First keep $r$ as an
independent variable near zero and expand in $n^{-2}$.
If $c$ denotes $a$ or $b$, the leading density and vertical
velocity are
\[
           e^{-c\tau},\qquad L_0p^2n^{-4}\Psi_c(\tau),
 \qquad \Psi_c(\tau)=c^{-2}F_{\Sc}(c\tau).
\]
Indeed the latter follows by convolution of
$c^{-1}e^{-c\tau}$ with $e^{-\Sc\,c\tau}$. The oxygen starts
at order $n^{-2}$. Put
\[
       \Phi(\tau)=e^{-a\tau}\Psi_b(\tau)-e^{-b\tau}\Psi_a(\tau).
\]
For initial $A=1$, $B=W=0$, the first component of the row
at leading order in $n^{-2}$ is $e^{4r^2\tau}$. Thus the
leading term of the coefficient of $L_0^2$ in the first
column is
\begin{equation}\label{leadingA}
              2ip^2 n^{-5}\int_0^\infty e^{4r^2\tau}\Phi(\tau)\dd\tau .
\end{equation}
For initial $W=1$, $A=B=0$ we have at leading order
$W=e^{4\Sc\,r^2\tau}$ and
\[
       A=-L_0 n^{-2}\int_0^\tau e^{4r^2(\tau-v)+4\Sc\,r^2 v}\dd v .
\]
It follows from the first and last lines of \eqref{symbols}
that the corresponding coefficient of $L_0^3$ in the last
column begins with
\begin{equation}\label{leadingW}
\begin{aligned}
 &2ip^2 n^{-7}\cG(r),\\
 &\cG(r)=\int_0^\infty\left\{
      2r e^{4\Sc\,r^2\tau}\Psi_a\Psi_b
        -\Phi\int_0^\tau e^{4r^2(\tau-v)+4\Sc\,r^2v}\dd v\right\}\dd\tau .
\end{aligned}
\end{equation}
The second term is due to $-L_0 W$ in \eqref{jetsmatrix}.
For both \eqref{leadingA} and \eqref{leadingW}, the contribution
of the $B$ component to the power of $L_0$ in question carries
an additional $n^{-2}$ from the oxygen in the advective term.

We justify the extraction of coefficients in this order.
In the scaled input equations for $a_\pm,n^2 b_\pm,n^4w_\pm$
the coefficients involve only nonnegative powers of $n^{-2}$
and analytic functions of $r$ near zero, after expanding the
inverse of $c+p^2/n^2$. The same holds for the row equations,
with a factor $n^{-2}$ for the transfer from $W$ to the
other components. At each finite order the time integrals
may be differentiated in $r$ near zero. In fact at leading
order the input decay rates are $c,\delta c,\Sc\,c$ and the
possible growth rates of the row are $4r^2,4\delta r^2,4\Sc\,r^2$.
For $|r|$ sufficiently small the products decay exponentially.
Higher coefficients and any fixed number of derivatives
introduce at most additional polynomial factors in $\tau$
after a decrease of the decay rate, by the same convolution
argument as in \eqref{e:recin}. Thus the Taylor coefficients
are the finite expansions already justified in
Section~\ref{sec:test}. Substituting $r=z/(2n)$, a term with
an extra $n^{-2}$ cannot contribute to $z^j$ at order
$n^{-5-j}$ in \eqref{leadingA} or $n^{-7-j}$ in
\eqref{leadingW}.

This argument also gives a bound for the degrees of the
polynomials in \eqref{distribution}. With $r$ held fixed
the largest prefactor in any of the integrated terms is
$n^{-2}$, since the factor of order $n^2$ in the chemical
part of $Y_A$ is multiplied by $b_\pm=O(n^{-2})$.
Every power of $z$ supplied by $r$ costs one further power
of $n^{-1}$. Hence $\deg_z M_j\le j-2$, where the degree
of a row is the maximum over its entries. In particular
$\deg_z\det\cM\le2+4+8=14$.

\smallskip
\noindent\emph{Step 3. Computation of the two leading terms.}
Set $U=a+b$ and define, for $r,s$ near zero,
\[
 \cP(r,s)=\int_0^\infty e^{s\tau}\Phi(\tau)\dd\tau,\qquad
 \cI(r,s)=\int_0^\infty e^{s\tau}\Psi_a(\tau)\Psi_b(\tau)\dd\tau .
\]
We have
\begin{equation}\label{e:integrals}
\begin{aligned}
 \cP(r,s)&=\frac{4r(\Sc\,U-s)}{ab(U-s)(a+\Sc\,b-s)(\Sc\,a+b-s)},\\
 \cI(r,s)&=\frac{(1+\Sc)U-2s}
       {ab(U-s)(a+\Sc\,b-s)(\Sc\,a+b-s)(\Sc\,U-s)} .
\end{aligned}
\end{equation}
Indeed $\Psi_c'+\Sc\,c\Psi_c=c^{-1}e^{-c\tau}$, $\Psi_c(0)=0$.
It follows by integration that
\[
 I_{ab}:=\int_0^\infty e^{s\tau}e^{-a\tau}\Psi_b\dd\tau
             =\frac{1}{b(U-s)(a+\Sc\,b-s)} .
\]
Subtracting $I_{ba}$ gives $\cP$ since $a-b=4r$.
Differentiating $\Psi_a\Psi_b$ and integrating gives
$(\Sc\,U-s)\cI=a^{-1}I_{ab}+b^{-1}I_{ba}$, proving the second
identity. These formulas apply also for $\Sc=1$.
The coefficient of $r$ in $\cP(r,4r^2)$ is $4\Sc/(1+\Sc)^2$.
By \eqref{leadingA} this gives
$u(z)=4ip^2 \Sc z/(1+\Sc)^2\ne0$ as a polynomial.

For $\Sc\ne1$, integration in $v$ in \eqref{leadingW} gives
\begin{equation}\label{e:Gform}
 \cG(r)=2r\cI(r,4\Sc\,r^2)-
       \frac{\cP(r,4r^2)-\cP(r,4\Sc\,r^2)}{4(1-\Sc)r^2}.
\end{equation}
The quotient has its continuous value for $\Sc=1$ or $r=0$.
To see which coefficients can vanish put $x=r^2$,
$D=1+\Sc$, and write
\[
     E_1=D^2-(3-\Sc)^2x,\qquad E_2=D^2-(1-3\Sc)^2x,
                         \qquad E_3=1+(1-2\Sc)x .
\]
Since $ab=(1-x)^2$ and $U=2(1+x)$, \eqref{e:integrals} yields
\begin{align*}
 \frac{\cP(r,4r^2)}{4r}
   &=\frac{\Sc+(\Sc-2)x}{(1-x)^4 E_1},&
 \frac{\cP(r,4\Sc\,r^2)}{4r}
   &=\frac{\Sc}{(1-x)^2 E_2 E_3},\\
 2\cI(r,4\Sc\,r^2)&=\frac{D+(1-3\Sc)x}{\Sc(1-x)^4E_2E_3}.
\end{align*}
Multiplying \eqref{e:Gform} divided by $r$ by the common
denominator $\Sc(1-x)^4 E_1 E_2 E_3$, the numerator is
\[
 (D+(1-3\Sc)x)E_1
 -\Sc\frac{(\Sc+(\Sc-2)x)E_2 E_3-\Sc(1-x)^2 E_1}{(1-\Sc)x}.
\]
Expanding the products gives
\begin{equation}\label{e:Gnum}
 \frac{\cG(r)}r=
       \frac{N_0+N_1x+N_2x^2}{\Sc(1-x)^4 E_1E_2E_3},
\end{equation}
where
\begin{align*}
 P(\Sc)&=1+4\Sc-7\Sc^2-2\Sc^3,\qquad N_0=(1+\Sc)P(\Sc),\\
 N_1&=-8-4\Sc+32\Sc^2-20\Sc^3+16\Sc^4,\\
 N_2&=-9+31\Sc-13\Sc^2-35\Sc^3+18\Sc^4 .
\end{align*}
Thus the apparent singularity at $\Sc=1$ has disappeared.
If $P(\Sc)\ne0$, the coefficient of $r$ in $\cG$ is
$P(\Sc)/(\Sc(1+\Sc)^3)\ne0$. If $P(\Sc)=0$, use
\[
 N_1=(38-8\Sc)P(\Sc)+2(165\Sc^2-74\Sc-23).
\]
The only possible rational zeros of $P$ are $\pm1$ and
$\pm1/2$. Direct substitution excludes all four. Since $P$
is cubic, it is irreducible over the rationals and has no
common zero with the quadratic on the right. Thus $P(\Sc)=0$
implies $N_1\ne0$. In this case the coefficient of $r^3$
in $\cG$ equals $N_1/(\Sc(1+\Sc)^4)$ and is nonzero.

By \eqref{leadingW}, in the first case $v_8$ has a nonzero
coefficient of $z$, and in the second case $v_{10}$ has
a nonzero coefficient of $z^3$. Choose $m=8$ and $m=10$,
respectively. From \eqref{e:ranktable} the coefficient of
$L_0^5$ in $\det\cM$ is $-c_b u(z)v_m(z)$. This is a nonzero
polynomial independent of $\alpha$. Indeed the other terms
in the determinant have degree at most three in $L_0$.
For fixed $p$ all coefficients of the lower powers are
bounded uniformly in $0<\alpha\le\abar$, since
\eqref{symbolinput}--\eqref{symbols} at fixed order involve only
nonnegative powers of $\alpha$ and integrals of exponentially
decaying coefficients. Taking one nonzero coefficient in $z$
of the leading polynomial proves the assertion for all
sufficiently large $L_0$.
\end{proof}

\subsection{From the coefficients to the rank}
\begin{prop}\label{rankthree}
For $J=51$ and $L$ sufficiently large there are three real
linear functionals $\lambda_1,\lambda_2,\lambda_3$ on
$\ran P_0$ such that every nonzero real linear combination
of the forms $\lambda_j q$ has infinite rank on
$C_c^\infty(0,1;\R)$. For fixed $K$ the lower bound on $L$
may be taken uniformly for $0<\alpha\le\abar$ and all
$0<|\xi_0|\le K$.
\end{prop}
\begin{proof}
There are only finitely many input lengths $p$ for fixed $K$.
Since $L_0=L/\sqrt\alpha\ge L/\sqrt{\abar}$, one lower bound
on $L$ suffices in Lemma~\ref{symbolrank} for all these lengths.

For a real row $\lambda$ consider its list of distributions
\eqref{distribution} through order $m$ of Lemma~\ref{symbolrank}.
If they all vanish, then
\[
 \cM(i\de_y,L_0)D_\kappa(A(0),B(0),W(0))^{\mathsf T}=0
                            \quad\mbox{on }(0,1).
\]
Multiplication by the polynomial adjugate is permissible
since the entries are constant-coefficient differential
operators. Thus each component solves the same scalar
ordinary differential equation
\[
           (\det\cM)(i\de_y,L_0)(\kappa^2-\de_y^2)u=0 .
\]
The equation is nonzero and has order at most $16$.
Its smooth solution space on the open interval has complex
dimension at most $16$, by uniqueness of the initial value
problem at an interior point. Real linearly independent real
triples remain independent over $\C$. By Lemma~\ref{l:adj}
the map from rows to triples is injective. The space of
rows annihilating the entire list has real dimension at most
$3\cdot16=48$. The row space has dimension $51$. We can
therefore select three rows with linearly independent images
in the space of lists, considered over $\R$.

Fix any nonzero real combination of these rows. It has a
first nonvanishing distribution, say of order $j\le m$.
This is also its first nonvanishing coefficient in the
uncentered convention of \eqref{e:tests}. By Lemma~\ref{l:interior}
it is a smooth function on $(0,1)$ and is different from zero
on some open subinterval. Given any integer $D\ge1$ choose
$D$ smaller open intervals there with disjoint closures.
In the $l$th interval choose real $\psi_l$ with nonzero
pairing against this function and a real cutoff $\phi_l$
equal to one near $\supp\psi_l$, both supported in the
interval. A nonzero real or imaginary part of the function
suffices for the choice of $\psi_l$.

Form the $D$ by $D$ matrix of the cross terms between
$e^{iny}\phi_l$ and $e^{-iny}D_\kappa\psi_r$.
By \eqref{cp} and \eqref{distribution} the diagonal entries
are $n^{-j}(c_l+o(1))$ with $c_l\ne0$, including the factor
$\alpha^2$. By disjointness of the supports every off-diagonal
entry is $O(n^{-M_0})$ for every $M_0$. The matrix multiplied
by $n^j$ therefore tends to an invertible diagonal matrix.
A real bilinear form of finite rank retains that rank on
complexification. Since $D$ is arbitrary the real rank is
infinite.
\end{proof}

\section{Choice of a common initial disturbance}\label{sec:selection}

We return to the variables \eqref{scaling}. For a single
pair $(\alpha,\Ra)$ Proposition~\ref{rankthree} already gives
a nonzero quadratic form. In order to choose a disturbance
before either parameter is fixed we need to control the
dependence of this form on both parameters. The main point
is that the definition of $\cQ$ uses the vertical solution
on an infinite time interval. Its dependence on $\alpha$
can grow with time.

\subsection{Dependence of the vertical solution on the sensitivity}
\begin{lemma}\label{l:depend}
There are $C,C_2>0$ such that for $0\le\alpha,\widetilde\alpha
\le\abar$ and $t\ge0$,
\begin{equation}\label{finiteparam}
 \|(F,N,\Theta)(t;\alpha)-(F,N,\Theta)(t;\widetilde\alpha)\|_{C^1}
               \le Ce^{C_2t}|\alpha-\widetilde\alpha| .
\end{equation}
The norm on a triple is the sum of the component norms.
\end{lemma}
\begin{proof}
Write $\mathfrak d$ for a difference at the two sensitivities.
With $H=N\Theta'$ and $G=N\Theta$ we have by Lemma~\ref{layer}
\[
 \|\mathfrak d H\|_\infty+\|\mathfrak d G\|_\infty
 \le C\big(|\mathfrak d\alpha|+\|\mathfrak d F\|_\infty+
                                      \|\mathfrak d\Theta\|_{C^1}\big).
\]
For $0\le v\le1$ put
$B_v(s)=\sup_{s\le t\le s+v}
(\|\mathfrak d F(t)\|_\infty+\|\mathfrak d\Theta(t)\|_{C^1})$.
The difference of \eqref{e:1dheat} gives
\[
             B_v(s)\le C B_0(s)+C\sqrt v\,
                                      (B_v(s)+|\mathfrak d\alpha|).
\]
For the initial terms use the boundedness of the reflected
heat semigroups on continuous functions and on the first
derivative of the mixed solution. Choosing $v$ small and
iterating from $B_0(0)=0$ gives \eqref{finiteparam} with
$C^0$ norms for $F,N$ and $C^1$ for $\Theta$.

It remains to estimate the derivative of the first component.
Apply the spatial and time estimates of Step 2 of
Lemma~\ref{layer} to the differences. In detail, use the
preceding bounds in the source terms over the last unit
interval shortened at zero. Integration of $C v^{-3/4}$
gives spatial $C^{1/2}$ bounds for $\mathfrak d F$ and
$\mathfrak d\Theta'$ with constant $Ce^{C_2t}|\mathfrak d\alpha|$.
The increment formula over $u\le1$ and the corresponding
Gaussian moment then give time $1/4$ H\"older bounds on
$[t,t+1]$ with constant $Ce^{C_2(t+1)}|\mathfrak d\alpha|$.
Products give the same time estimate for $\mathfrak d H$.
In the difference of \eqref{e:freezeH} the singular integral
is now bounded in $C^0$ using $\int_0^1v^{-3/4}\dd v<\infty$.
The initial derivative term is zero if $t<1$, and otherwise
uses unit time smoothing. This bounds $\mathfrak d F'$ and
proves the lemma since $N=1+\alpha F$.
\end{proof}

\subsection{Dependence of the quadratic form on two parameters}
We fix $K$ and the input frequency $\xi_0$ as in
Section~\ref{sec:nonlin}. The choice of $J$ in that section
is justified by Proposition~\ref{rankthree}. After $D_2,h$
have been chosen there, take a common lower bound $L_*$ for
all the large $L$ requirements so far. Increase it further so
that for each pair with $L>L_*$ one can choose a step length
$\Delta$ fixed on a neighborhood of that pair with
\begin{equation}\label{stepsens}
             h<L\Delta<2h,\qquad
        C_2\Delta<\min\{\log 2,ha^+/100\}.
\end{equation}
For instance at the center take $\Delta=3h/(2L)$.
The freedom to choose the step in Lemma~\ref{bvp} ensures
that all previous estimates hold with $L\Delta$ in place
of $h$ in the weights. Keeping $\Delta$ fixed is important
since the profiles at different parameters will then be
compared at the same times $t_i$.

\begin{lemma}\label{l:Lipq}
In a sufficiently small neighborhood of any
$\vartheta=(\alpha,\Ra)$ with $0<\alpha\le\abar$ and $L>L_*$,
the right inverses in Section~\ref{sec:nonlin} can be chosen
so that $q$ of \eqref{e:qdef} is locally Lipschitz in
$\vartheta$ in the norm of quadratic forms on $L^2(0,1)$
with values in the ambient longitudinal space $\HH_\kappa$.
The bound $L_*$ is independent of the parameter pair.
\end{lemma}

\begin{proof}
All local constants below may depend on the chosen neighborhood
and $\Delta$. We write $\Lip$ for a Lipschitz bound in
$\vartheta$, with the operator norms specified below. The
space of values of $q$ is viewed as a subspace of the fixed
modal space even though $\ran P_0$ changes with $\vartheta$.

\smallskip
\noindent\emph{Step 1. Estimates on individual steps.}
For a fixed nonzero frequency $\xi$ use the space
\[
 \YY_\xi=L^2(0,1)\times H^1_\Gamma(0,1)\times \cV_\xi ,
\]
where the oxygen has trace zero at one and $\cV_\xi$ is the
Stokes form space on the frequency in question. In the following
estimate use the input and output frequencies in the linear
maps, and two copies of the input frequency in the quadratic
map. Suppressing the subscripts, we claim that
\begin{equation}\label{stepdiff}
 \Lip_{\HH\to\HH}T_i+\Lip_{\HH\to\YY}T_i+
                 \Lip_{\YY\times\YY\to\YY} B_{2,i}
                        \le C_{\rm loc}e^{C_2 t_i}.
\end{equation}
The norms of the maps themselves are bounded locally uniformly
in $i$. The corresponding maps $g\mapsto U_0(g)$ and
$g\mapsto V_0(g)$ on a single frequency from time zero to one
satisfy these estimates from $L^2$ density data into $\YY$.

Indeed the diagonal operators on a fixed frequency do not
depend on $\vartheta$. In the linear integral the flux costs
$C v^{-1/2}$ from $L^2$ to $L^2$, and the sources of oxygen
and velocity cost $C v^{-1/2}$ from $L^2$ to their form norms
at a lag $v\le1$. The multipliers are bounded by
Lemma~\ref{layer} and have difference bounds by
\eqref{finiteparam}, since $L$ is locally Lipschitz for
positive $\alpha,\Ra$. For $\YY$ data one absorbs the integral
on a short interval in the supremum $\YY$ norm. For $\HH$
data use $\sup_{0<v\le\tau}\sqrt v\,\|X(t_i+v)\|_\YY$.
The integral has norm at most $C\pi\sqrt\tau$ in this space
because $\int_0^v(v-r)^{-1/2}r^{-1/2}\dd r=\pi$.
The free term is bounded in the same norm by the spectral
theorem. Evaluating at the end of a fixed positive step
gives both linear bounds. For the difference of two maps
one solves the same integral equation with an extra integrand
given by the difference of the coefficients times the second
solution. Thus the cost is at most $C_{\rm loc} e^{C_2t_i}$
times the parameter distance, using $t\le t_i+\Delta$.

For the quadratic term the density flux is in $L^1(0,1)$,
since $a,\de_y b\in L^2$ and $\cV_\xi\hookrightarrow L^\infty$.
The one-dimensional derivative heat kernel costs $Cv^{-3/4}$
from $L^1$ to $L^2$. The other products are $L^2$ sources,
using $H^1(0,1)\hookrightarrow L^\infty$ and the advective
form of the velocity term. Horizontal derivatives only
multiply by a fixed frequency. The equation for the quadratic
coefficient has zero data and this forcing formed from the
two first variations. Subtracting the two equations and
using the linear estimates proves the last bound in
\eqref{stepdiff} on a short interval. Iteration covers the
fixed step. The initial interval is identical since
$(g,0,0)\in\YY$ for $g\in L^2$. These are the same maps
as those constructed on $\XX$ for smooth initial profiles,
by uniqueness of the linear forced equations. Approximation
in $L^4$ identifies the two on bounded profiles and the
estimates extend the variations to $L^2$.

\smallskip
\noindent\emph{Step 2. The invariant graphs.}
For the input use $r^{\rm test}_{\xi_0}$ and for the output use $r^\#$.
The corresponding spectral projections satisfy
$\Lip P_i\le C_{\rm loc}e^{C_2t_i}$. In fact both select
fixed sets of indices. For nearby profiles the same contour
can be used in the resolvent formula, with bounded resolvents
as in the proof of Lemma~\ref{bvp}. The resolvent identity
and \eqref{finiteparam} give the bound. Compactness gives
a uniform size of the neighborhood in the space of profiles.
If the two profiles are farther apart, boundedness of the
projections gives the same conclusion by increasing the
constant. We do not need to differentiate $\mathfrak b(t)$ of
\eqref{e:freqscale} at a zero of $F'$.

Put $D_i^g=J_iQ_i$ as an operator on the ambient space.
For an ambient operator $B$ of norm at most one define
\[
 F(B)=P_{i+1}-P_{i+1}B Q_{i+1},\qquad
 \cR_i(B)=-\big(F(B)T_i|_{\ran P_i}\big)^{-1}F(B)T_iQ_i .
\]
By the graph invariance in \eqref{e:intertwine},
$D_i^g=\cR_i(D_{i+1}^g)$. Indeed $F(D_{i+1}^g)=F_{i+1}$
annihilates the image of every $q_i+J_iq_i$. The inverse
in the formula takes $\ran P_{i+1}$ into $\ran P_i$.
For the dependence on $B$ replace $T_i$ by its scalar multiple
$M_i$ of \eqref{e:blocks} in both factors. For these normalized
factors let $A(B)=F(B)M_i|_{\ran P_i}$, $H(B)=F(B)M_iQ_i$.
We have
\begin{align*}
 \|A(B)^{-1}\|&\le2\theta,\qquad \|H(B)\|\le C\theta,\\
 \|A(B)-A(\widetilde B)\|+\|H(B)-H(\widetilde B)\|
                       &\le C\theta\|B-\widetilde B\|.
\end{align*}
The inverse estimate follows by perturbation of
$P_{i+1}M_i|_{\ran P_i}$ using $\|Q_{i+1}M_i\|\le\theta$.
The inverse difference identity gives contraction constant
$C\theta^2$ for $\cR_i$, taken at most $1/4$ in choosing $h$.
The unit ball is invariant by the same bounds.

For the parameter difference at fixed $B$ use the unnormalized
formula with $T_i$. The just proved projection bounds and
\eqref{stepdiff} give a cost $C_{\rm loc}e^{C_2t_i}$.
To compare inverses on varying ranges identify two close
ranges by restricting the new projection to the old range.
The difference from the identity is at most the projection
difference, and the inverse has norm at most two when this
difference is below $1/2$, since the dimensions agree.
This reduces the inverse estimate to the usual inverse
difference identity. For projection differences at least
$1/2$ use the uniform bound divided by that lower bound.
If $\widetilde\vartheta$ is another parameter, we obtain
\[
 \|D_i^g(\vartheta)-D_i^g(\widetilde\vartheta)\|
 \le \tfrac14\|D_{i+1}^g(\vartheta)-D_{i+1}^g(\widetilde\vartheta)\|
        +C_{\rm loc}e^{C_2t_i}|\vartheta-\widetilde\vartheta| .
\]
The graphs are bounded, and
$\sum_{j\ge0}4^{-j}e^{C_2j\Delta}<\infty$ by \eqref{stepsens}.
Iteration yields
\begin{equation}\label{e:graphlip}
     \Lip D_i^g+\Lip F_i+\Lip(G_i^{-1}P_{i+1})
                                    \le C_{\rm loc}e^{C_2t_i},
\end{equation}
where the last factor is used at the output. For this factor
apply the same inverse argument to \eqref{e:Pi}.

\smallskip
\noindent\emph{Step 3. Convergence in the parameter-dependent norm.}
Write $b_*=ha^+$. Each unnormalized inverse
$G_i^{-1}P_{i+1}$ at the output has norm at most $e^{-39b_*}$,
using $r^\#\ge40a^+$, the bound on $\widehat G_i^{-1}$ in
\eqref{e:intertwine} and a sufficiently small $\theta$.
At the input the component $s_i=Q_i\widetilde U_i$
satisfies
\[
      s_{i+1}=Q_{i+1}T_i(Q_i+D_i^g)s_i,\qquad
                    \widetilde U_i=(Q_i+D_i^g)s_i .
\]
The norm of the first operator on the right is at most
$e^{0.05 b_*}$ by \eqref{e:blocks}, \eqref{choices} and
$L\Delta<2h$. All constants from the projections are bounded
before $\theta$ is chosen. The right inverses for $F_0$
at the input can be chosen locally Lipschitz into
$\YY\cap\XX$. Use fixed smooth vectors whose images at the
central pair form a basis of the range. Project this range
to nearby ranges as in Step 2 and invert the resulting finite
matrix. The norms of the inverse matrices are bounded on
a smaller neighborhood. This construction can be made on
each input frequency in the finite disk.

Subtracting the products in \eqref{e:Pi} one factor at a time
gives
\begin{equation}\label{e:lipprod}
\begin{aligned}
 \|\Pi_i\|+\Lip\Pi_i&\le C_{\rm loc}e^{-30b_* i},\\
 \|\widetilde U_i\|_{L^2\to\YY}
       +\Lip_{L^2\to\YY}\widetilde U_i
                         &\le C_{\rm loc}e^{0.2 b_*i}.
\end{aligned}
\end{equation}
Indeed the sum for the $i$ inverse factors is bounded by
$C_{\rm loc}i e^{C_2t_i}e^{-39 b_*(i-1)}$, in addition to
the difference of the last factor $F_i$. For the second
estimate the corresponding cost for the product defining
$s_i$ is at most $C_{\rm loc}i e^{C_2t_i}e^{0.05 b_*i}$.
Reconstruct $\widetilde U_{i-1}$ in $\HH$ and use
\eqref{stepdiff} on the last step to reach $\YY$.
The bounds at $i=0$ follow from the initial maps and the
right inverse. In both estimates we used
$C_2\Delta<b_*/100$.

By \eqref{stepdiff} and \eqref{e:lipprod}, the $i$th summand
of \eqref{Q} on the input in \eqref{e:qdef} has Lipschitz
norm on the $L^2$ unit ball at most
\[
 C_{\rm loc}e^{-30b_*(i+1)}e^{C_2t_i}e^{0.4b_*i}
                                 \le C'_{\rm loc}e^{-29 b_*i}.
\]
The initial term satisfies the required bound directly.
Summing proves the lemma.
\end{proof}

\subsection{A finite-dimensional lemma}
We use the following elementary fact to make the choice
simultaneously for a continuum of parameters.
\begin{lemma}\label{l:avoid}
Let $\mathcal K$ be a compact subset of $\R^2$. For
$\vartheta\in\mathcal K$ let
$P_1(v,\vartheta),P_2(v,\vartheta),P_3(v,\vartheta)$ be
three real polynomials of degree at most two in $v\in\R^M$
with Lipschitz coefficients in $\vartheta$. Assume that for
every $\vartheta$ and every $c\in\R^3$ with $|c|=1$, the
quadratic part of $\sum c_jP_j$ has rank at least five.
Then the set of $v$ for which the three polynomials vanish
simultaneously at some $\vartheta\in\mathcal K$ has Lebesgue
measure zero in $\R^M$.
\end{lemma}
\begin{proof}
Write $P=(P_1,P_2,P_3)$. At a zero with
$\operatorname{rank}D_vP=3$, select three coordinates of
$v$ giving an invertible minor $A$. Denote these coordinates
by $w$ and the others by $z$. The map
$w\mapsto w-A^{-1}P(w,z,\vartheta)$ has $w$ derivative zero
at the chosen point. On a sufficiently small ball the derivative
has norm less than $1/2$, uniformly for nearby $z,\vartheta$.
By continuity the map takes this ball into itself after
shrinking the parameter neighborhood. Subtracting two fixed
point equations gives Lipschitz dependence of $w$ on
$(z,\vartheta)$. Thus the projections of these zeros onto
$v$ are locally Lipschitz images of sets of dimension at
most $M-3+2=M-1$.

At all other zeros there is a unit vector $c\in\R^3$ with
$\sum c_j\na_v P_j=0$. These equations are affine in $v$.
Their linear part, the Hessian of the combination, has rank
at least five. Choose five equations and five coordinates
giving an invertible minor. Solving for these coordinates
expresses them as locally Lipschitz functions of the other
$M-5$ coordinates, of $\vartheta$, and of $c$ in a local
chart on the unit sphere. The dimension is at most
$M-5+2+2=M-1$. This larger set contains the singular zeros.

In both cases countably many neighborhoods suffice by second
countability. The image of a bounded subset of $\R^{M-1}$
under a Lipschitz map into $\R^M$ has measure zero. Indeed
cover it in the domain by $O(\rho^{1-M})$ cubes of side
$\rho$ and cover the images by balls of radius $C\rho$.
The total volume tends to zero with $\rho$. Exhaustion by
bounded sets proves the assertion.
\end{proof}

We apply the lemma locally in the parameter plane.
At the central pair choose three functionals as in
Proposition~\ref{rankthree} and extend them to fixed
continuous real functionals on the ambient output space.
For every unit combination of the corresponding quadratic
forms take finitely many smooth real interior profiles
which give a nonzero minor of order five of the polarized
form. Such profiles exist by infinite rank. The same minor
remains nonzero for nearby combinations. Compactness of the
unit sphere provides finitely many lists of profiles. Let
$E$ be their real span, a finite-dimensional subspace of
$C_c^\infty(0,1;\R)$. The maximum of the absolute values
of these finitely many minors has a positive minimum on
the unit sphere. By Lemma~\ref{l:Lipq} the rank condition
persists on $E$ for all pairs in a sufficiently small
closed parameter neighborhood. We always take neighborhoods
relative to $0<\alpha\le\abar$ and inside the allowed range
of $L$. We use the same fixed three functionals on each
such neighborhood.

\subsection{Completion of the proofs}
We first explain how to pass from a single parameter neighborhood
to the full parameter region in Theorem~\ref{disk} and in
Proposition~\ref{unstable}. For fixed
$K,\xi_0$ take $P>L_*^2/\Sc$. The region
$0<\alpha\le\abar$, $\alpha\Ra>P$ is exhausted by the compact sets
\begin{equation}\label{e:exhaust}
 \mathcal K_j(P)=\left\{(\alpha,\Ra):
   1/j\le\alpha\le\abar,\quad 0\le\Ra\le j,\quad
   \alpha\Ra\ge P+1/j\right\},\qquad j\ge1 .
\end{equation}
Each compact subset of the region is covered by the relative
interiors of finitely many compact neighborhoods just constructed.
On each neighborhood we fix the three functionals and choose
the right inverses as in Lemma~\ref{l:Lipq}. We write
$q_\vartheta$ for the resulting quadratic map. It suffices to
find, on each neighborhood, an open dense set of directions
for which $\cQ(f)\ne0$ throughout that neighborhood. Indeed,
a finite intersection gives an open dense set for the compact
subset. Taking the countable intersection for the sets in
\eqref{e:exhaust} gives a residual set for the whole region.
At each parameter pair, if $\LL f\ne0$ the first alternative
in \eqref{criterion} applies. Otherwise $\cQ(f)\ne0$ gives
the second. Proposition~\ref{escapecrit} therefore gives
\eqref{exit}, \eqref{am1} and \eqref{time} with the same
$c_1,c_2$ on all these neighborhoods. We intersect only the
sets of directions. The choices of $\eta_0$, $\ep_\eta$ and
$c_\eta$ are made after fixing both $f$ and the parameter pair.

\begin{proof}[Proof of Theorem~\ref{disk}]
Fix $K\ge2\kappa_{\min}$ and choose the lexicographically
greatest element $\xi_0$ of $\{\xi\in\Lambda:|\xi|\le K\}$.
With $L_*$ as in Lemma~\ref{l:Lipq} for this choice of $\xi_0$,
fix $P_K>L_*^2/\Sc$. Then \eqref{e:diskrange} implies $L>L_*$.
The frequency $\xi_0$ is nonzero. If $\xi+\nu=2\xi_0$ with
both frequencies in this disk, their first coordinates must
both equal the largest first coordinate in the disk. Among
points with this first coordinate, the same argument for the
second coordinates
gives $\xi=\nu=\xi_0$. By \eqref{Q} and \eqref{e:qdef}, for
$f\in\cD_K$ we consequently have
\[
               \cQ(f)=q_\vartheta(f_{\xi_0}).
\]
The coefficient $f_{\xi_0}$ may be complex.

Fix one compact neighborhood $\mathcal K$ as above and
$f\in\cD_K$. For $v$ in the real space $E$ constructed above,
replace $f$ by
\[
             f^v(x,y)=f(x,y)+2v(y)\cos(\xi_0\cdot x).
\]
This replaces $f_{\xi_0}$ by $f_{\xi_0}+v$ and adds its
conjugate variation at $-\xi_0$. It preserves both the total
and the horizontal means. The three real polynomials
\[
        P_j(v,\vartheta)=\Real\lambda_j
               q_\vartheta(f_{\xi_0}+v),\qquad j=1,2,3,
\]
where the functionals are extended complex linearly, have
Lipschitz coefficients in $\vartheta$ by Lemma~\ref{l:Lipq}.
Their quadratic parts are $\lambda_j q_\vartheta(v)$ since
$q_\vartheta$ is real on real profiles. Thus Lemma~\ref{l:avoid}
shows that outside a null set in $E$ they have no common
zero on $\mathcal K$. Such $v$ can be chosen arbitrarily
small in every prescribed neighborhood of zero in $E$.

In particular the set of directions satisfying
\[
         \min_{\vartheta\in\mathcal K}
                \|q_\vartheta(f_{\xi_0})\|_{\HH_\kappa}>0
\]
is dense. It is open by compactness, the uniform quadratic
form bound on $\mathcal K$ and the continuity of
$f\mapsto f_{\xi_0}$ from $\cD_K$ into $L^2(0,1)$.
Since $E$ is finite dimensional and consists of smooth
profiles, the same argument gives openness and density in
the smooth topology. It also applies within each subspace
with zero horizontal mean. The bounded spaces are closed
subspaces of $L^\infty(\Om;\R)$ and the smooth spaces are
closed in $C^\infty(\overline\Om;\R)$ with periodicity in
$x$. All four are therefore Baire spaces.

In each of these spaces, let $\mathcal U(\mathcal K)$ denote
the open dense set obtained by the finite intersection above
for a compact subset $\mathcal K$ of \eqref{e:diskrange}.
For the full parameter region take
\[
      \mathcal G_K=\bigcap_{j\ge1}\mathcal U(\mathcal K_j(P_K)),
\]
where $\mathcal K_j(P_K)$ is given by \eqref{e:exhaust} and
$\mathcal U(\varnothing)$ denotes the whole space. This
residual set is independent of the parameter pair. For any
$f\in\mathcal G_K$ and $(\alpha,\Ra)$ satisfying
\eqref{e:diskrange}, choose $j$
with $(\alpha,\Ra)\in\mathcal K_j(P_K)$. The preceding argument
then gives all three estimates for $0<|\ep|<\ep_\eta$, as
asserted.
\end{proof}

\begin{proof}[Proof of Proposition~\ref{unstable}]
We work directly in the space of vertical profiles
\[
 \mathcal E=\{g\in C^\infty([0,1];\R):g'(0)=g'(1)=0\}.
\]
It is a closed real subspace of the complete metrizable space
$C^\infty[0,1]$. Take $\xi_0=(2\pi/A_1,0)$,
$K=\max\{2\kappa_{\min},|\xi_0|\}$ and
$P_+>L_*^2/\Sc$ for this disk and input.
For $f(x,y)=g(y)\cos(\xi_0\cdot x)$ the only two nonzero
frequencies allowed are $\xi_0$ and $-\xi_0$, with coefficient
$g/2$ at each. Only the pair $(\xi_0,\xi_0)$ contributes to
$2\xi_0$, so that $\cQ(f)=q_\vartheta(g)/4$.

On one compact parameter neighborhood $\mathcal K$ fix
$g_0\in\mathcal E$. For $v\in E$ we have $g_0+v\in\mathcal E$
since $v$ is supported in the interior. As in the preceding
proof, the three polynomials $\lambda_j q_\vartheta(g_0+v)$
satisfy the hypotheses of Lemma~\ref{l:avoid}. We may thus
choose arbitrarily small $v\in E$ such that
$q_\vartheta(g_0+v)\ne0$ throughout $\mathcal K$. The condition
$\min_{\vartheta\in\mathcal K}\|q_\vartheta(g)\|_{\HH_\kappa}>0$
is open in $\mathcal E$ by Lemma~\ref{l:Lipq}. The construction
in \eqref{e:exhaust} with $P=P_+$ now gives a countable
intersection of open dense subsets of $\mathcal E$.

For every integer $j\ge0$ and every $\rho>0$, the open set
\[
 \{g\in\mathcal E:\|g-1\|_{C^j}<\rho,\quad
                        \|g-1\|_\infty<1/2\}
\]
contains the constant function $1$ and thus meets the dense
set given by Baire's theorem. For any $g$ in the intersection
we have $g>1/2$. Applying Proposition~\ref{escapecrit} as above
gives \eqref{exit}, \eqref{am1} and \eqref{time} for every
pair in \eqref{large}.
\end{proof}

\noindent \textbf{Acknowledgement}. This work is supported by the National Natural Science Foundation of China (No. 12471195) and Heilongjiang Provincial Natural Science Foundation of China (No. YQ2024A001).
~\\
\noindent \textbf{Declaration of competing interests}. There are no relevant financial or non-financial competing interests to report.
~\\
\noindent \textbf{Declaration of generative AI use}. During the preparation of the manuscript,
the author used ChatGPT and Codex (OpenAI) for assistance. The author takes full responsibility for the mathematical arguments and the final content of the paper.

\bibliographystyle{plain}
\bibliography{rf}

\begin{thebibliography}{10}

\bibitem{agmon-nirenberg1963}
S.~Agmon and L.~Nirenberg.
\newblock Properties of solutions of ordinary differential equations in
  {Banach} space.
\newblock {\em Comm. Pure Appl. Math.}, 16(2):121--239, 1963.

\bibitem{braukhoff-lankeit2019}
M.~Braukhoff and J.~Lankeit.
\newblock Stationary solutions to a chemotaxis-consumption model with realistic
  boundary conditions for the oxygen.
\newblock {\em Math. Models Methods Appl. Sci.}, 29:2033--2062, 2019.

\bibitem{cheng-lai-song2026}
X.~Cheng, X.~Lai, and X.~Song.
\newblock Nonlinear stability of nonconstant steady states in
  chemotaxis--consumption systems with general motility.
\newblock Preprint, arXiv:2609.34202 [math.AP], 2026.

\bibitem{chertock-fellner2012}
A.~Chertock, K.~Fellner, A.~Kurganov, A.~Lorz, and P.~A. Markowich.
\newblock Sinking, merging and stationary plumes in a coupled chemotaxis-fluid
  model: a high-resolution numerical approach.
\newblock {\em J. Fluid Mech.}, 694:155--190, 2012.

\bibitem{fujita-kato1964}
H.~Fujita and T.~Kato.
\newblock On the {N}avier-{S}tokes initial value problem. {I}.
\newblock {\em Arch. Rational Mech. Anal.}, 16:269--315, 1964.

\bibitem{hillesdon-pedley1996}
A.~J. Hillesdon and T.~J. Pedley.
\newblock Bioconvection in suspensions of oxytactic bacteria: linear theory.
\newblock {\em J. Fluid Mech.}, 324:223--259, 1996.

\bibitem{hillesdon-pedley-kessler1995}
A.~J. Hillesdon, T.~J. Pedley, and J.~O. Kessler.
\newblock The development of concentration gradients in a suspension of
  chemotactic bacteria.
\newblock {\em Bull. Math. Biol.}, 57:299--344, 1995.

\bibitem{hong-wang2021}
G.~Hong and Z.-A. Wang.
\newblock Asymptotic stability of exogenous chemotaxis systems with physical
  boundary conditions.
\newblock {\em Quart. Appl. Math.}, 79:717--743, 2021.

\bibitem{janosi1998}
I.~M. J{\'a}nosi, J.~O. Kessler, and V.~K. Horv{\'a}th.
\newblock Onset of bioconvection in suspensions of {Bacillus subtilis}.
\newblock {\em Phys. Rev. E}, 58:4793--4800, 1998.

\bibitem{jiang2016}
F.~Jiang.
\newblock An improved result on {Rayleigh}--{Taylor} instability of
  nonhomogeneous incompressible viscous flows.
\newblock {\em Commun. Math. Sci.}, 14:1269--1281, 2016.

\bibitem{jiang-jiang2014}
F.~Jiang and S.~Jiang.
\newblock On instability and stability of three-dimensional gravity driven
  viscous flows in a bounded domain.
\newblock {\em Adv. Math.}, 264:831--863, 2014.

\bibitem{jin-mixed2024}
C.~Jin.
\newblock Global classical solution to the chemotaxis-{Navier}--{Stokes} system
  with some realistic boundary conditions.
\newblock {\em Proc. Roy. Soc. Edinburgh Sect. A}, 154:445--482, 2024.

\bibitem{kato1995}
T.~Kato.
\newblock {\em Perturbation Theory for Linear Operators}.
\newblock Classics in Mathematics. Springer-Verlag, Berlin, 1995.
\newblock Reprint of the 1980 edition.

\bibitem{li-li2023}
X.~Li and J.~Li.
\newblock Stability of stationary solutions to a multidimensional
  parabolic-parabolic chemotaxis-consumption model.
\newblock {\em Math. Models Methods Appl. Sci.}, 33:2879--2904, 2023.

\bibitem{lions&magenes}
J.~L. Lions and E.~Magenes.
\newblock {\em Non-Homogeneous Boundary Value Problems and Applications. {Vol.
  I}}, volume 181 of {\em Grundlehren der mathematischen Wissenschaften}.
\newblock Springer-Verlag, Berlin, 1972.

\bibitem{liu-hou-kearns-wu2025}
S.~Liu, Q.~Hou, D.~B. Kearns, and Y.~Wu.
\newblock Self-organization of active plume lattice in bacterial bioconvection.
\newblock {\em Quant. Biol.}, 13:e80, 2025.

\bibitem{metcalfe-pedley1998}
A.~M. Metcalfe and T.~J. Pedley.
\newblock Bacterial bioconvection: weakly nonlinear theory for pattern
  selection.
\newblock {\em J. Fluid Mech.}, 370:249--270, 1998.

\bibitem{monniaux2006}
S.~Monniaux.
\newblock {Navier}--{Stokes} equations in arbitrary domains: the
  {Fujita}--{Kato} scheme.
\newblock {\em Math. Res. Lett.}, 13:455--461, 2006.

\bibitem{nie-bukac-trenchea2026}
J.~Nie, M.~Buka\v{c}, and C.~Trenchea.
\newblock Stability of geotactic bioconvection: analytical bounds and numerical
  thresholds.
\newblock {\em SIAM J. Life Sci.}, 1:365--387, 2026.

\bibitem{tuval2005}
I.~Tuval, L.~Cisneros, C.~Dombrowski, C.~W. Wolgemuth, J.~O. Kessler, and R.~E.
  Goldstein.
\newblock Bacterial swimming and oxygen transport near contact lines.
\newblock {\em Proc. Natl. Acad. Sci. USA}, 102:2277--2282, 2005.

\bibitem{yanaoka-inamura-suzuki2009}
H.~Yanaoka, T.~Inamura, and K.~Suzuki.
\newblock Numerical analysis of bioconvection generated by chemotactic
  bacteria.
\newblock {\em J. Fluid Sci. Technol.}, 4:536--545, 2009.

\bibitem{yanaoka-nishimura2022}
H.~Yanaoka and T.~Nishimura.
\newblock Pattern wavelengths and transport characteristics in
  three-dimensional bioconvection generated by chemotactic bacteria.
\newblock {\em J. Fluid Mech.}, 952:A13, 2022.

\bibitem{zeng2025}
Y.~Zeng.
\newblock Existence of nontrivial steady state of a chemotaxis fluid coupled
  system.
\newblock {\em J. Partial Differential Equations}, 38:155--170, 2025.

\end{thebibliography}
\end{document}